\documentclass[reqno]{amsart}
\usepackage[T1]{fontenc}
\usepackage[utf8]{inputenc}
\usepackage{amsmath,amssymb,cite}
\usepackage{graphicx}
\usepackage[mathscr]{euscript}
\usepackage[dvipsnames]{xcolor}
\usepackage[a4paper,margin=3cm]{geometry}
\usepackage{hyperref}
\usepackage[notcite,notref]{showkeys}

\definecolor{corr}{rgb}{0.93,0.11,0.55}

\theoremstyle{plain}
\newtheorem{theorem}{Theorem}[section]
\newtheorem{proposition}[theorem]{Proposition}
\newtheorem{lemma}[theorem]{Lemma}
\newtheorem{corollary}[theorem]{Corollary}

\theoremstyle{definition}

\theoremstyle{remark}
\newtheorem{remark}[theorem]{Remark}

\makeatletter
\@addtoreset{equation}{section}
\makeatother

\def\beq{\begin{equation}}
\def\deq{\end{equation}}
\def\dsp{\displaystyle}
\newcommand{\mc}[1]{{\mathcal #1}}
\newcommand{\mb}[1]{{\mathbf #1}}
\newcommand{\mf}[1]{{\mathfrak #1}}
\newcommand{\bs}[1]{{\boldsymbol #1}}
\newcommand{\bb}[1]{{\mathbb #1}}
\newcommand{\ms}[1]{{\mathscr #1}}
\newcommand{\mss}[1]{\textsf{#1}}
\newcommand{\mtt}[1]{{\mathtt #1}}

\newcounter{as}[section]

\newcommand{\<}{\langle}
\renewcommand{\>}{\rangle}

\newcommand{\cb}[1]{{\color{blue} #1}}

\title[Nonequilibrium free energy]{Nonequilibrium free energy for a reaction-diffusion
model with a localised reaction}

\author{C. Landim}
\address{Claudio Landim
  \hfill\break\indent IMPA \hfill\break\indent Estrada Dona Castorina
  110, \hfill\break\indent
J. Botanico, 22460 Rio de Janeiro, Brazil\hfill\break\indent
{\normalfont and} \hfill\break\indent
Univ. Rouen Normandie, \hfill\break\indent
CNRS Normandie Univ,  LMRS UMR 6085, \hfill\break\indent
F-76000 Rouen, France.}
\email{landim@impa.br}

\author{J. N. Shi}
\address{Jianan Shi
  \hfill\break\indent School of Mathematics and Statistics,
  \hfill\break\indent Henan Normal University,
  \hfill\break\indent Xinxiang, 453007, Henan Province, China.}
\email{jiananshi2022@126.com}

\begin{document}

\begin{abstract}
We consider the symmetric simple exclusion process on the
$d$-dimensional discrete torus with $N=n^d$ sites, $d\ge 1$,
accelerated by $n^2$ and superposed with a Glauber dynamics which
creates and annihilates particles at the origin only, at rates
multiplied by $n^b\,\upsilon_d(n)$, where $b<d$ and $\upsilon_d(n)=1$,
$1/\log n$ and $n^{2-d}$ for $d=1$, $d=2$ and $d\ge 3$,
respectively. This dynamics is in general not reversible. We prove a
static large deviations principle for the empirical measure under the
stationary state. The rate function of the empirical measure is the
nonequilibrium free energy of the macroscopic fluctuation theory. It
is explicit, and it is the sum of the equilibrium free energy of the
exclusion process, which is local, and of a function of the total mass
which, in general, is not affine. The nonequilibrium free energy is
thus non-local.
\end{abstract}

\noindent

%
%

\noindent


\maketitle
\thispagestyle{empty}

\setcounter{tocdepth}{1}
\tableofcontents

\section{Introduction}
\label{sec01}

The macroscopic fluctuation theory (MFT) \cite{bdgjl01, bdgjl02,
mft15} describes the fluctuations of driven diffusive systems in
nonequilibrium stationary states. Its central object is the
quasi-potential, which plays the role of the free energy out of
equilibrium. It is defined in terms of the dynamical large deviations
rate function, as the minimal cost to produce a density fluctuation
starting from the stationary profile, and it coincides with the static
large deviations rate function of the stationary state. For reversible
dynamics with local interactions, the quasi-potential is the
equilibrium free energy, a local functional of the density. Out of
equilibrium, it is in general non-local, a manifestation of the
long-range correlations of nonequilibrium stationary states
\cite{dls01, dls02, bdgjl02}. It solves a Hamilton--Jacobi equation,
but it can be computed explicitly only in very few cases, the first one
being the boundary driven symmetric simple exclusion process
\cite{dls01, dls02, bdgjl02, bdgjl03}.

Here, we continue the study---initiated in \cite{lv24}---of particle
systems in weak contact with boundary reservoirs, see also
\cite{bmns17}. In these models, two quantities evolve on different
time scales. While the empirical measure (the density profile) evolves
on a diffusive scale, the particles' density (or magnetisation) itself
evolves on a much slower scale. Consequently, starting from an
arbitrary density profile, the empirical measure first relaxes toward
equilibrium---following the hydrodynamic equation and keeping the
magnetisation fixed---until it reaches a stationary profile associated
with a fixed density. Subsequently, the density evolves over a much
longer time scale until it reaches the equilibrium density.

In \cite{lv24}, we proved the large deviations principles---both
dynamical and stationary---for the particles density. In the present
article, we complete this study by proving the static large deviation
principle for the empirical measure and explicitly calculating the
large deviations functional, known as the nonequilibrium free
energy. The free energy of a density profile consists of two parts:
the first measures the cost of observing the total density (the
integral of the density profile over space), while the second measures
the cost of observing the density profile given the total density.

Instead of considering the problem in terms of an exclusion process in
contact with reservoirs---motivated by \cite{dl25}---we consider an exclusion
process in which particles are created and annihilated at a given
site. The reader may verify that the same arguments apply to cases in
which particles are created or destroyed at a finite number of sites,
or to one-dimensional exclusion processes in weak contact with
reservoirs at the boundaries.

\smallskip\noindent{\bf Reaction-diffusion models.}
Reaction-diffusion processes are superpositions of a conservative
dynamics, here the symmetric simple exclusion process accelerated
diffusively, and of a non-conservative Glauber dynamics which creates
and annihilates particles. De Masi, Ferrari and Lebowitz \cite{dfl}
proved that, when the Glauber dynamics acts at every site, the density
of particles evolves according to the reaction-diffusion equation
$\partial_t \rho = \Delta \rho + F(\rho)$, where $F(\rho)$ is the rate
of creation minus the rate of annihilation of particles, averaged with
respect to the Bernoulli product measure with density $\rho$. The
dynamical large deviations of these models were examined in
\cite{jlv93, LandimTsunoda}, their hydrostatics in
\cite{LandimTsunoda}, and the static large deviations of their
stationary states in \cite{flt}, by adapting to an infinite-dimensional
setting the approach of Freidlin and Wentzell \cite{fw}. In this
generality, the quasi-potential is expressed through the costs of the
trajectories which connect the stationary solutions of the
hydrodynamic equation, which are not explicit. When the dynamics is not
reversible, the stationary state exhibits long-range correlations, and
an expansion of the quasi-potential around a constant stable stationary
solution was obtained in \cite{bjl04}.

In this article, the Glauber dynamics acts at a single site. We
consider the symmetric simple exclusion process on the $d$-dimensional
discrete torus $\bb T^d_n$ with $N=n^d$ sites, $d\ge 1$, accelerated
by $n^2$, superposed with a Glauber dynamics which flips the
occupation variable at the origin, at rates given by
$n^b\, \upsilon_d(n)$ times a positive local function of the
configuration. Here, $b<d$ and $\upsilon_d(n)$ is equal to $1$,
$1/\log n$ and $n^{2-d}$ in dimension $1$, $2$ and $d\ge 3$,
respectively. The factor $\upsilon_d(n)$ reflects the energy of a unit
flow on $\bb T^d_n$ from the origin to the uniform measure, which is
of order $g_d(n) = n$, $\log n$ and $1$ in dimension $1$, $2$ and
$d\ge 3$: the exclusion dynamics spreads over the torus the particles
and holes created at the origin by the reaction at a rate of order
$n^2/g_d(n) = N\upsilon_d(n)$, and the condition $b<d$ requires the
reaction to be slower than this rate (Remark~\ref{s02}). The
model has thus two time scales. On the diffusive one, the reaction
performs $o(N)$ flips, the number of particles is frozen at the large
deviations level, and the density profile relaxes to the constant
profile according to the heat equation. On the longer time scale
$N/(n^b\upsilon_d(n))$, the configuration around the origin is close
to the Bernoulli product measure whose density is the global density
of particles, and the density evolves according to the ordinary
differential equation $\dot\rho = F(\rho)$, where $F$ is defined as
above. In general, the dynamics is not reversible.

\smallskip\noindent{\bf Large deviations and nonequilibrium free
energy.} Our first results describe the large deviations of this
dynamics and identify its nonequilibrium free energy. In
Theorem~\ref{s01}, we prove a dynamical large deviations principle,
with speed $N$, for the density of particles on the time scale
$N/(n^b\upsilon_d(n))$. The rate function is the one of a birth and
death chain whose rates are the creation and annihilation rates at the
origin, $B(\rho)$ and $D(\rho)$, averaged with respect to the
Bernoulli product measure with the current density $\rho$, so that
$F = B - D$. As the macroscopic dynamics is one-dimensional,
the quasi-potential is explicit: it is the potential $W$ such that
$W'(\rho) = \log [D(\rho)/B(\rho)]$, which solves the
Hamilton--Jacobi equation $\mc H(\rho, W'(\rho)) = 0$, where $\mc H$ is
the Hamiltonian \eqref{04}. Moreover, the rate function satisfies
the time-reversal identity
$\mc I_T(x) - \mc I_T(\hat x) = W(x_T) - W(x_0)$, where
$\hat x_t = x_{T-t}$ (Section~\ref{sec03}). In the terminology of the
MFT, the adjoint dynamics of the density coincides with the dynamics
itself, and the optimal path to create a fluctuation is the time
reversal of a relaxation path. This Onsager--Machlup time-reversal
property holds although the microscopic dynamics is not reversible, a
phenomenon discussed in \cite{gjl96}. We prove in Theorem~\ref{s03}
that, under the stationary state $\nu^n_{\rm ss}$, the density of
particles satisfies a large deviations principle with speed $N$ and
rate function $\ms W = W - \min W$, in every dimension and for all
positive rates. In contrast with \cite{flt}, the costs of the
trajectories which connect the stationary points are explicit, and the
stationary state concentrates on the global minima of $W$
(Corollary~\ref{s04} and Remark~\ref{s42}).

Theorem~\ref{s07} provides the nonequilibrium free energy of the
model. Under $\nu^n_{\rm ss}$, the empirical measure satisfies a large
deviations principle with speed $N$ and rate function
\begin{equation*}
\ms S(\gamma) \,=\, \int_{\bb T^d} E\big(\gamma(\theta)\big)\, d\theta
\,+\, \ms W\big(m(\gamma)\big) \,-\, E\big(m(\gamma)\big)\,, \qquad m(\gamma) \,=\, \int_{\bb T^d}\gamma(\theta)\,
d\theta\,,
\end{equation*}
where $E(\rho) = \rho\log\rho + (1-\rho)\log(1-\rho) + \log 2$. The
first term is the free energy of the exclusion process with respect to
the uniform measure, a local functional of the density profile. The
second one depends on the profile only through its total mass, and it
is affine only if $\rho\, B(\rho)/[(1-\rho)\, D(\rho)]$ does
not depend on $\rho$. In general, the nonequilibrium free energy is
thus non-local (Remark~\ref{s09}). Since
$\int s(\gamma(\theta)|m)\, d\theta = \int E(\gamma(\theta))\, d\theta -
E(m)$, where $s(r|m)$ stands for the relative entropy of the Bernoulli
measure with parameter $r$ with respect to the one with parameter $m$,
$\ms S$ is the sum of the quasi-potential of the exclusion process at
fixed density, which is the relative entropy
$\int s(\gamma(\theta)|m)\, d\theta$ by the variational formula
\eqref{10}, and of the quasi-potential $\ms W$ of the density,
evaluated at the total mass. The non-locality is thus of
mean-field type, and it is produced by the separation of time scales:
at the exponential scale, the stationary state conditioned on the
number of particles behaves as the uniform measure on the
configurations with that number of particles, while the law of the
number of particles is governed by $\ms W$.

In the MFT, the second variation of the quasi-potential at the
stationary profile is the inverse of the covariance of the Gaussian
fluctuations of the stationary state. Expanding $\ms S$ around a
constant profile $\rho_*$, where $\rho_*$ is a global minimum of $W$
such that $W''(\rho_*)>0$, suggests that, under $\nu^n_{\rm ss}$, the
density fluctuation field tested against functions of mean zero is a
white noise with variance $\chi(\rho_*) = \rho_*(1-\rho_*)$, as under
the Bernoulli product measure, while the total mass has variance
$1/W''(\rho_*)$ instead of $\chi(\rho_*)$: any two sites are
correlated, at order $1/N$, independently of their distance.

The proof of Theorem~\ref{s01} follows the classical strategy of
\cite[Chapter 10]{kl}. Since the Glauber dynamics acts at a single
site, its main step is a super-exponential replacement lemma,
Proposition~\ref{s25}, in which local functions at the origin
are replaced by functions of the global density of particles, and not
of the density in a mesoscopic box. It relies on an integration by
parts along a flow from the origin to the uniform measure on the torus,
constructed by Jara and Menezes \cite{jm18b}, whose energy is of order
$g_d(n)$ (Lemmata~\ref{s54} and \ref{s24}). This is
where the condition $b<d$ enters. The proof of Theorem~\ref{s03}
follows the strategy of \cite[Section 6]{flt}, based on a
representation of the stationary state through the invariant measure
of a Markov chain which records the successive visits of the process
to small neighbourhoods of the zeros of $F$. To prove
Theorem~\ref{s07}, we combine Theorem~\ref{s03} with the dynamical
large deviations principle of the exclusion process \cite{kov} and with
the computation of its quasi-potential at fixed density, along the
lines of \cite{bdgjl03, bel}.

\section{Notation and Results}
\label{sec02}

Let $\cb{\bb T^d_n}$, $d\ge 1$, $n\in \bb N$, be the $d$-dimensional
discrete torus with $\cb{N} := n^d$ points, and $\cb{\Omega_n} =
\{0,1\}^{\bb T^d_n}$ the state space. Elements of $\Omega_n$ are
represented by the Greek letters $\eta = (\eta_x : x \in \bb T^d_n)$
and $\xi$, with $\eta_x =1$ if the configuration $\eta$ is occupied at
site $x$ and $\eta_x =0$ otherwise. Here and below, sums of sites are
understood modulo $n$.

Denote by $L_n^{\rm ex}$ the generator of the symmetric simple exclusion
process on $\bb T^d_n$ given by
\begin{equation*}
\cb{(L_n^{\rm ex}f)\, (\eta)} \; :=\; \sum_{j=1}^d \sum_{x\in \bb T^d_n}
\, \big\{\, f(T_{x,x+e_j} \eta)-f(\eta)\, \big\}
\end{equation*}
for all $f\colon \Omega_n \to \bb R$. In this formula,
$\cb{ \{e_1, \dots, e_d\}}$ represents the canonical basis of
$\bb R^d$, and $T_{x,y}\eta$ the configuration obtained from $\eta$ by
exchanging the occupation variables $\eta_x$ and $\eta_y$:
\begin{equation*}
\cb{(T_{x,y}\eta)_{z}} \;:=\;
\begin{cases}
\eta_{z}  \,, & z\not = x \,,\, y\;,\\
\eta_{y} \,, & z=x\;, \\
\eta_{x} \,, & z=y\;.
\end{cases}
\end{equation*}
Denote by $\cb{\nu^n_\rho}$, $0\le \rho\le 1$, the Bernoulli product
measure on $\Omega_n$ with density $\rho$. These measures satisfy the
detailed balance conditions for the exclusion dynamics, and are thus
stationary for it.

The Glauber dynamics flips the occupation variable at the origin
only. Fix a cylinder function
$c\colon \{0,1\}^{\bb Z^d}\to (0,\infty)$, and a finite set
$\cb{\Lambda_c}\subset \bb Z^d$ containing the origin such that
$c(\eta)$ depends on $\eta$ only through the variables $\eta_x$,
$x\in\Lambda_c$. Let $\cb{c_{\min}} := \min c >0$,
$\cb{\|c\|_\infty}:=\sup_{\eta\in\{0,1\}^{\bb
Z^d}}c(\eta)<\infty$.
We always assume that $n\ge 4$ and $n> 2\, {\rm diam}(\Lambda_c)$, where
$\cb{ {\rm diam (\Lambda)}}$, $\Lambda \subset \bb Z^d$, represents
the smallest integer $k\ge 1$ such that
$\Lambda \subset x+ \{0, \dots, k-1\}^d$ for some $x\in \bb
Z^d$. Thus, $c$ can be regarded as a function on $\Omega_n$.

Denote by $L^G_n$ the
generator of the local Glauber dynamics given by
\begin{equation*}
\cb{(L^G_n f)(\eta) } \; :=\; c (\eta)
\,\big[\,  f(T_0 \eta) \,-\, f(\eta)\, \big]
\end{equation*}
for all $f\colon \Omega_n \to \bb R$, where $T_x\eta$ is the
configuration obtained from $\eta$ by flipping the value of $\eta_x$:
\begin{equation*}
\cb{(T_x \eta)_{y}} \;:=\;
\begin{cases}
\eta_{y}\;, & y\not =x\;,\\
1\,-\, \eta_{x}\;, & y=x\;.
\end{cases}
\end{equation*}

\subsection*{Dynamical large deviations for the density of particles}
\label{ss01}

Fix a real number
$\cb{b<d}$, and denote by $L_n$ the generator given by
\begin{equation}
\label{00}
\cb{L_n} \,:=\, n^2\, L^{\rm ex}_n \,+\, n^b\, \upsilon_d(n)\,
L^G_n \, \qquad \text{where} \;\;
\cb{\upsilon_d(n)} \, :=\,
\left\{
\begin{array}{c@{\;,\quad}l}
1 & d=1\\
1/\log n & d=2\\
n^{2-d} & d \geq 3\; .
\end{array}
\right.
\,.
\end{equation}

For $0\le\rho\le 1$,  let
\begin{equation}
\label{01}
\cb{B(\rho)} \,:=\, E_{\nu^n_\rho}\big[\, (1-\eta_0)\,
c(\eta)\,\big] \,, \qquad
\cb{D(\rho)} \,:=\, E_{\nu^n_\rho}\big[\, \eta_0\,
c(\eta)\,\big]\,,
\qquad
\cb{F (\rho)} := B (\rho)\,- D (\rho)\,.
\end{equation}
The functions $B$, $D$ are polynomials in $\rho$. As
$c_{\min}\le c\le \Vert c\Vert_\infty$, for $0\le\rho\le 1$,
\begin{equation}
\label{02}
B(\rho) \,\ge\, c_{\min}\, (1-\rho)\,, \qquad D(\rho) \,\ge\,
c_{\min}\, \rho\,, \qquad c_{\min} \,\le\, B(\rho) + D(\rho) \,=\,
E_{\nu^n_\rho}[c] \,\le\, \Vert c\Vert_\infty\,.
\end{equation}
Denote by
$\cb{K_0}$ a common Lipschitz constant of $B$ and $D$ on
$[0,1]$, so that $F$ is $2K_0$-Lipschitz.

On the time scale $N/(n^b\upsilon_d(n))$, the number of particles
changes by an amount of order $N$. Denote by $\cb{\xi^n(t)}$ the
Markov chain generated by the operator $L_n$ introduced in \eqref{00},
and let $\cb{\zeta^n(t)} := \xi^n(tN/(n^b\upsilon_d(n)))$, $t\ge
0$. Its generator is
\begin{equation}
\label{03}
\cb{\mf L_n} \,:=\, \frac{N}{n^b\, \upsilon_d(n)}\, L_n \,=\,
\frac{N^2\, g_d(n)}{n^b}\, L^{\rm ex}_n \,+\,  N\, L^G_n\,,
\qquad \text{where}\quad
\cb{g_d(n)} \,:=\,
\left\{
\begin{array}{c@{\;,\quad}l}
n & d=1\\
\log n & d=2\\
1 & d \geq 3\,.
\end{array}
\right.
\end{equation}
Denote by $\cb{\mb P^n_\eta}$ the law of $\zeta^n$ starting from
$\eta\in\Omega_n$, and by $\cb{\mb E^n_\eta}$ the corresponding
expectation.
Let $\cb{\mf N} := \sum_{x}\eta_x$ be the number of particles in configuration $\eta$.
Let $\cb{\rho^n(\eta)} := \mf N(\eta)/N$ be the density
of particles and $\cb{\rho^n_t} := \rho^n(\zeta^n(t))$. The exclusion
dynamics does not change $\rho^n$, and a flip at the origin changes it
by $(1-2\eta_0)/N$. Let $\cb{c^+(\eta)} := (1-\eta_0)\, c(\eta)$ and
$\cb{c^-(\eta)} := \eta_0\, c(\eta)$ be the rates at which $\mf N$
increases, resp.\ decreases, so that, by \eqref{01},
$E_{\nu^n_\rho}[c^+] = B(\rho)$ and
$E_{\nu^n_\rho}[c^-] = D(\rho)$.

For $T>0$, let $\cb{D_T} := D([0,T], [0,1])$, endowed with the Skorohod
topology. Let $ \mc H\colon [0,1]\times \bb R\to \bb R$,
$ \mc L\colon [0,1]\times \bb R\to \bb R$ be the Hamiltonian,
Lagrangian given by
\begin{equation}
\label{04}
\cb{\mc H(\rho,p)} \,:=\,  B(\rho)\, (e^{p}-1) \,+\,
D(\rho)\, (e^{-p}-1)\,, \qquad \cb{\mc L(\rho,v)} \,:=\,
\sup_{p\in\bb R}\, \big\{\, p\, v \,-\, \mc H(\rho,p)\,\big\}\,.
\end{equation}
Denote by $\cb{D^{\rm ac}_T}$ the absolutely continuous trajectories
of $D_T$.  For $x\in D_T$, $z\in[0,1]$, let $\mc I_T$,
$\mc I_T (\cdot |z) \colon D_T \to \bb R_+ \cup \{+\infty\}$ be the
action functionals given by
\begin{align}
\label{05}
\cb{\mc I_T(x)} :=
\left\{
\begin{aligned}
& \int_0^T \mc L(x_t,\dot x_t)\,
dt \quad \text{ if $x\in D^{\rm ac}_T$}\,,
\\
& +\, \infty \quad \text{otherwise}\,,
\end{aligned}
\right.
\qquad
\cb{\mc I_T(x|z)} :=
\left\{
\begin{aligned}
& \mc I_T(x) \quad \text{ if $x_0=z$}\,,
\\
& +\, \infty \quad \text{otherwise}\,.
\end{aligned}
\right.
\end{align}
Denote by
$\cb{ \mb Q^n}$ the probability measure on $D_T$ induced by the
trajectory $(\rho^n_t : 0\le t\le T)$ under $\cb{\mb P^n_{\eta^n}}$.

The first main theorem of this article establishes a dynamical large
deviations principle for the density of particles. It reads as follows.

\begin{theorem}
\label{s01}
Fix $T>0$, $z\in[0,1]$ and a sequence $(\eta^n : n\ge 1)$,
$\eta^n\in\Omega_n$, such that $\rho^n(\eta^n)\to z$. For every closed
subset $\mc K$ and open subset $\mc U$ of $D_T$,
\begin{gather*}
\limsup_{n} \frac{1}{N} \log \mb Q^n(\mc K) \,\le\,  - \,
\inf_{x\in\mc K} \mc I_T(x|z) \,,
\\
\liminf_{n} \frac{1}{N}\log \mb Q^n(\mc U) \,\ge\, - \,
\inf_{x\in\mc U}  \mc I_T(x|z)\,.
\end{gather*}
\end{theorem}

\begin{remark}
\label{s02}
The exponent $b$ enters the proof of Theorem~\ref{s01} only through
the super-exponential replacement lemma,
Proposition~\ref{s25}. The proof of this result is based on
an energy estimate, presented in Lemma~\ref{s24}, which
yields an error term of order $n^b/N$.  The condition $b<d$ is the one
under which this error vanishes. In particular, the proof applies
without modification if $n^b$ is replaced by any sequence
$(w_n : n\ge 1)$ of positive numbers such that $w_n/N\to 0$.

Recall the notation $\Delta_n$, $\mf p_t$, $\ms G_n$, introduced
before Lemma~\ref{s55}, and that $\xi^n(t)$ is the Markov chain with
generator $L_n$. Denote by $\cb{\bb E^\xi_\eta}$ the expectation with
respect to its law when it starts from $\eta$. Fix $\eta\in\Omega_n$
and, for $t\ge 0$ and $x\in\bb T^d_n$, let
\begin{equation*}
\cb{u_t(x)} \,:=\, \bb E^\xi_\eta\big[\,\xi^n_x(t)\,\big]\,, \qquad
\cb{\bar u_t} \,:=\, \frac{1}{N}\sum_{y\in\bb T^d_n} u_t(y)\,, \qquad
\cb{F_n(t)} \,:=\, \bb E^\xi_\eta\big[\, c^+(\xi^n(t)) \,-\,
c^-(\xi^n(t))\,\big]\,.
\end{equation*}
Thus, $\bar u_t$ is the expected density of particles, and
$\cb{v_t(x)} := u_t(x) - \bar u_t$ is the deviation of the density at
$x$ from the global one.

As $L^{\rm ex}_n\eta_x = (\Delta_n\eta)(x)$ and
$L^G_n\eta_x = \delta_0(x)\, [\,c^+(\eta) - c^-(\eta)\,]$,
\begin{equation*}
\partial_t u_t(x) \,=\, n^2\, (\Delta_n u_t)(x) \,+\, n^b\,
\upsilon_d(n)\, F_n(t)\, \delta_0(x)\,.
\end{equation*}
Averaging over $x$ gives
$\partial_t\bar u_t = N^{-1}\, n^b\, \upsilon_d(n)\, F_n(t)$, so that
\begin{equation*}
\partial_t v_t(x) \,=\, n^2\, (\Delta_n v_t)(x) \,+\, n^b\,
\upsilon_d(n)\, F_n(t)\, \Big\{\,\delta_0(x) \,-\,
\frac{1}{N}\,\Big\}\,.
\end{equation*}
By Duhamel's formula,
\begin{equation}
\label{60}
v_t(x) \,=\, \sum_{y\in\bb T^d_n} \mf p_{n^2t}(x,y)\, v_0(y) \,+\,
n^b\, \upsilon_d(n) \int_0^t \Big\{\, \mf p_{n^2(t-s)}(x,0) \,-\,
\frac{1}{N}\,\Big\}\, F_n(s)\, ds\,.
\end{equation}
The first term is the contribution of the initial configuration. It
does not involve the reaction, and it decays exponentially fast in $t$,
uniformly in $n$, because the spectral gap of $n^2\Delta_n$ is bounded
below by a positive constant. The second term is the perturbation
created by the reaction. Expanding $\mf p_t(\cdot,0)$
in the basis of eigenfunctions of $\Delta_n$ yields that
$|\,\mf p_t(x,0)-N^{-1}\,|\le \mf p_t(0,0)-N^{-1}$. Hence, as
$|F_n(s)|\le\Vert c\Vert_\infty$, the second term is bounded in
absolute value, uniformly in $t$, $x$ and $\eta$, by
\begin{equation}
\label{61}
\begin{aligned}
& \Vert c\Vert_\infty\, n^b\, \upsilon_d(n) \int_0^\infty \Big\{\, \mf
p_{n^2s}(0,0) \,-\, \frac{1}{N}\,\Big\}\, ds \,=\, \Vert
c\Vert_\infty\, \frac{n^b\, \upsilon_d(n)}{n^2}\, \ms G_n(0) \\
&\qquad \le\, c_d\, \Vert c\Vert_\infty\, \frac{n^b\, \upsilon_d(n)\,
g_d(n)}{n^2} \,=\, c_d\, \Vert c\Vert_\infty\, \frac{n^b}{N}\,\cdot
\end{aligned}
\end{equation}
The inequality follows from \eqref{51} and \eqref{53}, and the last
identity holds because, by \eqref{00} and \eqref{03},
$\upsilon_d(n)\, g_d(n) = n^{2-d} = n^2/N$ in every dimension.
Thus, if we wish $v_t(x)$ to vanish, that this the density profile to
be almost constant at any time, we need to impose that $n^b/N\to 0$.

The next heuristic argument indicates that this bound has the correct
order. Assume that $b<d$, let $\rho = \rho^n(\eta)$, and consider a
time $t$ such that $\log n \ll t \ll N/(n^b\, \upsilon_d(n))$. Up to
time $t$, the reaction performs $o(N)$ flips, so that the density of
particles remains close to $\rho$, while the exclusion dynamics brings
the distribution of the configuration around the origin close to the
Bernoulli product measure with density $\rho$. Hence,
$F_n(s)\approx F(\rho)$ for $1\ll s\le t$. As
$\mf p_{n^2s}(x,0)-N^{-1}$ decays exponentially fast in $s$, uniformly
in $n$, only the times $s$ at a distance of order $1$ from $t$
contribute to the integral in \eqref{60}, while the first term in
\eqref{60} is negligible because $t\gg\log n$. Therefore,
\begin{equation*}
v_t(x) \,\approx\, \frac{n^b\, \upsilon_d(n)}{n^2}\, F(\rho)\, \ms
G_n(x)\,.
\end{equation*}
By \eqref{52}, the right-hand side is the solution with mean zero of
the stationary equation
$n^2\Delta_n v + n^b\, \upsilon_d(n)\, F(\rho)\, \{\delta_0 -
N^{-1}\} = 0$. At the origin, by \eqref{51} and \eqref{53}, it is of
order $n^b\, \upsilon_d(n)\, g_d(n)/n^2 = n^b/N$ if $F(\rho)\neq 0$.
\end{remark}

\subsection*{Static large deviations for the density of particles}

Let $W\colon [0,1]\to \bb R$ be given by $W(0) = 0$,
\begin{equation}
\label{06}
\cb{W'(\rho) } \,:=\, \log \frac{D(\rho)}{B(\rho)}\,, \qquad
0<\rho<1\,.
\end{equation}
By \eqref{02},
$|W'(\rho)|\le \log(\Vert c\Vert_\infty/c_{\min}) + |\log\rho| +
|\log(1-\rho)|$. Hence, $W$ is well defined, continuous on $[0,1]$
and smooth on $(0,1)$.
Since $F$ is a polynomial, $F(0) = B (0) >0$ and
$F(1) = - D(1) <0$, the function $F$ has a finite number of zeros
in $[0,1]$, all of them in $(0,1)$. Denote them by
$\cb{r_1<\dots<r_\ell}$, $\ell\ge 1$, and let
\begin{equation*}
\cb{d_0} \,:=\, \min\big\{\, r_1\,,\, 1-r_\ell\,,\, r_{i+1} - r_i\,,\;
1\le i<\ell\,\big\} \,>\, 0\,.
\end{equation*}
By \eqref{06}, $W'$ vanishes exactly at the points $r_i$, and the
sign of $W'$ and $-F$ coincide. Hence, $W$ is strictly decreasing on
$[0,r_1]$, strictly increasing on $[r_\ell,1]$, and strictly monotone
on each interval $[r_i,r_{i+1}]$, $1\le i<\ell$. In particular,
$\min_{[0,1]} W = \min_i W(r_i)$, and every minimiser of $W$ is a zero
of $F$ at which $F$ changes sign from positive to negative, that is, a
stable equilibrium of the equation $\dot\rho =  F(\rho)$. Let
\begin{equation}
\label{07}
\cb{\ms W(\rho)} \,:=\, W(\rho) \,-\, \min_{[0,1]} W\,, \qquad 0\le
\rho\le 1\,.
\end{equation}

Denote by $\cb{\nu^n_{\rm ss}}$ the stationary state of the process
$\zeta^n(\cdot)$.

\begin{theorem}
\label{s03}
Fix $d\ge 1$ and $b<d$. The law of $\mf N/N$ under $\nu^n_{\rm ss}$
satisfies a large deviations principle with speed $N$ and rate
function $\ms W$: for every closed subset $\mc K$ and every open
subset $\mc O$ of $[0,1]$,
\begin{equation*}
\begin{gathered}
\limsup_{n\to\infty} \frac{1}{N}\, \log \nu^n_{\rm ss}\big(\, \mf
N/N \in \mc K\,\big) \,\le\, -\, \inf_{\rho\in\mc K} \ms W(\rho)\,,
\\
\liminf_{n\to\infty} \frac{1}{N}\, \log \nu^n_{\rm ss}\big(\, \mf
N/N \in \mc O\,\big) \,\ge\, -\, \inf_{\rho\in\mc O} \ms W(\rho)\,.
\end{gathered}
\end{equation*}
\end{theorem}

\begin{corollary}
\label{s04}
Let $\cb{\ms M} := \{\rho\in[0,1] : W(\rho) = \min_{[0,1]} W\}$. For
every $\delta>0$, there exist $c_\delta>0$ and $n_0$ such that
\begin{equation*}
\nu^n_{\rm ss}\big(\, {\rm dist}(\mf N/N, \ms M)\ge \delta\,\big)
\,\le\, e^{-c_\delta N} \quad\text{for all } n\ge n_0\,.
\end{equation*}
\end{corollary}

\begin{remark}
\label{s05}
The proof applies, with straightforward modifications, to rates $c_n$
which depend on $n$, provided that they depend on the configuration
only through the variables $\eta_x$, $x\in\Lambda_c$, for a fixed
finite set $\Lambda_c$, that $\inf_n \min c_n>0$, and that $c_n$
converges uniformly to some function $c$. The rate function is then
the one associated to the limiting rates $c$.
\end{remark}

\subsection*{Static large deviations for the empirical measure}
\label{ss02}

Let $\cb{\mc M_+}$ be the set of non-negative measures on $\bb T^d$
with total mass bounded by $1$, endowed with the weak topology, a
compact metrisable space. For a measure $\mu$ and a continuous
function $G$, denote by $\<\mu,G\>$ the integral of $G$ with respect
to $\mu$.  Let $\cb{\mss d}$ be the bounded-Lipschitz distance on
$\mc M_+$:
\begin{equation*}
\cb{\mss d(\mu,\mu')} \,:=\, \sup\big\{\, |\<\mu,G\> - \<\mu',G\>| \,:\,
\Vert G\Vert_\infty\le 1\,,\; |G(\theta)-G(\theta')|\le|\theta-\theta'|
\;\; \forall\, \theta,\theta'\in\bb T^d\,\big\}\,.
\end{equation*}
It metrises the weak topology of $\mc M_+$, and it is bounded by the
total variation distance:
$\mss d(\mu,\mu')\le\cb{\Vert\mu-\mu'\Vert_{\rm TV}} := |\mu-\mu'|(\bb
T^d)$. Let $\cb{\mc M_{\rm ac}}$ be the closed subset of $\mc M_+$
formed by the measures $\gamma(\theta)\, d\theta$ such that
$0\le\gamma\le1$ almost everywhere. Hereafter, we identify a measure in
$\mc M_{\rm ac}$ with its density, and we denote by
\begin{equation*}
\cb{m(\gamma)} := \int_{\bb T^d}\gamma(\theta)\, d\theta
\end{equation*}
its total mass. The empirical measure
$\cb{\pi^n}\colon\Omega_n\to\mc M_+$ is given by
\begin{equation*}
\cb{\pi^n(\eta)} \,:=\, \frac{1}{N}\sum_{x\in\bb T^d_n}\eta_x\,
\delta_{x/n}\,,
\end{equation*}
so that $\<\pi^n(\eta),1\> = \mf N(\eta)/N$. As
$\<\pi^n(\eta),G\>\le N^{-1}\sum_xG(x/n)$ for every non-negative
continuous function $G$, the limit points of sequences
$(\pi^n(\eta^n) : n\ge1)$ belong to $\mc M_{\rm ac}$.

For $0\le m\le1$ and $0\le r\le1$, let
\begin{equation*}
\cb{s(r|m)} \,:=\, r\log\frac{r}{m} \,+\, (1-r)\log\frac{1-r}{1-m}\,,
\end{equation*}
with the conventions $0\log(0/a) = 0$ for $a\ge0$ and $r\log(r/0) =
+\infty$ for $r>0$, so that $s(r|m)$ is the relative entropy of the
Bernoulli measure with parameter $r$ with respect to the one with
parameter $m$. For $0\le m\le1$, let
\begin{equation}
\label{08}
\cb{\ms F_m(\gamma)} \,:=\, \int_{\bb T^d}s(\gamma(\theta)|m)\,
d\theta\,, \qquad \gamma\in\mc M_{\rm ac}\,,
\end{equation}
and $\cb{\ms F_m(\pi)} := +\infty$ for $\pi\in\mc M_+\setminus\mc M_{\rm ac}$.
Note that, for $m\in\{0,1\}$, the only element $\gamma$ of
$\mc M_{\rm ac}$ such that $m(\gamma) = m$ is the constant $m$, and
that $\ms F_m(m) = 0$.

Let $\cb{\ms S}\colon\mc M_+\to[0,\infty]$ be given by
\begin{equation*}
\cb{\ms S(\gamma)} \,:=\, \ms F_{m(\gamma)}(\gamma) \,+\, \ms
W(m(\gamma))\,, \quad \gamma\in\mc M_{\rm ac}\,, \qquad \cb{\ms S(\pi)}
\,:=\, +\infty\,, \quad \pi\in\mc M_+\setminus\mc M_{\rm ac}\,.
\end{equation*}

\begin{proposition}
\label{s06}
The function $\ms S$ is lower semicontinuous and vanishes
exactly at the constant profiles $m\in\ms M$, where $\ms M$
is the set of minimisers of $\ms W$ introduced in
Corollary~\ref{s04}.
\end{proposition}

\begin{theorem}
\label{s07}
Fix $d\ge1$ and $b<d$. The law of $\pi^n$ under $\nu^n_{\rm ss}$
satisfies a large deviations principle with speed $N$ and rate
function $\ms S$: for every closed subset $\mc K$ and every open subset
$\mc O$ of $\mc M_+$,
\begin{equation*}
\begin{gathered}
\limsup_{n\to\infty}\frac{1}{N}\log\nu^n_{\rm ss}\big(\,\pi^n\in\mc
K\,\big) \,\le\, -\inf_{\pi\in\mc K}\ms S(\pi)\,, \\
\liminf_{n\to\infty}\frac{1}{N}\log\nu^n_{\rm ss}\big(\,\pi^n\in\mc
O\,\big) \,\ge\, -\inf_{\pi\in\mc O}\ms S(\pi)\,.
\end{gathered}
\end{equation*}
\end{theorem}

As $\mc M_+$ is compact and $\ms S$ is lower semicontinuous, $\ms S$
is a good rate function. Since $\pi\mapsto\<\pi,1\>$ is continuous, and
since $\ms F_m\ge 0$ and $\ms F_m(m) = 0$, so that
$\inf\{\ms S(\gamma) : m(\gamma) = m\} = \ms W(m)$, the contraction
principle applied to Theorem~\ref{s07} yields Theorem~\ref{s03}.

\begin{corollary}
\label{s08}
For every $\delta>0$, there exist $c_\delta>0$ and $n_0$ such that
\begin{equation*}
\nu^n_{\rm ss}\big(\, \mss d(\pi^n, \{m\, d\theta : m\in\ms
M\})\ge\delta\,\big) \,\le\, e^{-c_\delta N} \quad\text{for all }
n\ge n_0\,,
\end{equation*}
where $\ms M$ is the set of minimisers of $\ms W$ introduced in
Corollary~\ref{s04}.
\end{corollary}

\begin{remark}
The same argument applies to interacting particle systems in very weak
contact with boundary reservoirs \cite{fgn23, lv24, bd26},
\end{remark}

\begin{remark}
\label{s09}
The functional $\ms F_m$ is the rate function of the empirical measure
under the canonical measures concentrated on configurations with $k$
particles, $k/N\to m$. Hence, at the exponential scale, conditioned on
the number of particles, the stationary state behaves as the canonical
measure, while, by Theorem~\ref{s03}, the law of the number of
particles is governed by $\ms W$.

Let $\cb{E(\rho)} := \rho\log\rho + (1-\rho)\log(1-\rho) + \log 2$,
$0\le \rho\le 1$. As
$\ms F_m(\gamma) = \int E(\gamma(\theta))\, d\theta - E(m)$ if
$m(\gamma) = m$,
\begin{equation}
\label{09}
\ms S(\gamma) \,=\, \int_{\bb T^d} E\big(\gamma(\theta)\big)\, d\theta
\,+\, G\big(m(\gamma)\big)\,, \qquad \cb{G} \,:=\, \ms W - E\,, \qquad
\gamma\in\mc M_{\rm ac}\,.
\end{equation}
The first term is the free energy of the exclusion process with respect
to the uniform measure, a local functional of the density, while the
second one depends on $\gamma$ only through its total mass. The
functional $\ms S$ is local, that is, of the form
$\int f(\gamma(\theta))\, d\theta$ for some function
$f\colon [0,1]\to\bb R$, if and only if $G$ is affine.

Indeed, on the one hand, if $G$ is affine,
$G (m(\gamma)) = \int_{\bb T^d} G (\gamma(\theta)) \, d\theta$ and
$\ms S$ is local with $f = E + G$.  On the other hand, if $\ms S$ is
local, say $S(\gamma) = \int f(\gamma(\theta))\, d\theta$, evaluating
$\ms S$ at the constant profiles yields $f = E + G$. Thus,
\begin{equation*}
\int_{\bb T^d} E\big(\gamma(\theta)\big)\, d\theta \,+\,
G\big(m(\gamma)\big) \,=\, \ms S(\gamma) \,=\,
\int_{\bb T^d} \big\{\, E\big(\gamma(\theta)\big)
+ G\big(\gamma(\theta)\big) \,\big\} \, d\theta \,.
\end{equation*}
so that $G(\int\gamma\, d\theta) = \int G(\gamma(\theta))\, d\theta$
for every $\gamma\in \mc M_{\rm ac}$, which forces $G$ to be
affine, as claimed.

By \eqref{06}, \eqref{09},
$G'(\rho) = \log \{(1-\rho)\, D(\rho)/[\rho\, B(\rho)]\}$.  Hence,
$\ms S$ is local (equivalently, $G$ is affine) if, and only if, the
ratio $\rho\, B(\rho)/[(1-\rho)\, D(\rho)]$ does not depend on $\rho$.
This is the case if the flip rates at the origin do not depend on the
other occupation variables,
$c(\eta) = \alpha\, (1-\eta_0) + \beta\, \eta_0$ for some $\alpha$,
$\beta>0$. The dynamics is then reversible with respect to the
Bernoulli product measure with density
$\rho_* = \alpha/(\alpha+\beta)$, and
$\ms S(\gamma) = \int s(\gamma(\theta)|\rho_*)\, d\theta$, as in
equilibrium.
\end{remark}

\begin{remark}
\label{s10}
Denote by $\cb{\gamma_m}$ the constant profile equal to $m$. For every
$\pi\in\mc M_{\rm ac}$ satisfying $m(\pi)=m$, the functional $\ms F_m$
admits the variational representation
\begin{equation}
\label{10}
\ms F_m(\pi)
=\inf_{T>0}\inf_{\substack{u\in C([0,T],\mc M_{\rm ac}):
\\ u_0=\gamma_m,\;u_T=\pi}} I^{\rm ex}_{[0,T]}(u\mid\gamma_m),
\end{equation}
where the infimum is taken over all $T>0$ and all admissible
trajectories $u$ connecting $\gamma_m$ to $\pi$, and
$I^{\rm ex}_{[0,T]}( \cdot \mid\gamma_m)$ is the rate functional of
the dynamical large deviations principle for the empirical measure for
the exclusion dynamics, introduced in Section~\ref{sec07}, see
\cite{bdgjl03}. This representation is not used in the proofs. For
$0<m<1$, Lemma~\ref{s48} below implies that $\ms F_m(\pi)$ is
bounded above by the right-hand side of \eqref{10} (a path can be
prolonged at no cost by keeping it equal to $\gamma_m$ during an
initial time interval, by Proposition~\ref{s45}(a) and (c)),
and Lemma~\ref{s49} yields the reverse inequality if $\pi$ is
smooth and bounded away from $0$ and $1$.
\end{remark}

\begin{remark}
\label{s11}
Besides Theorem~\ref{s03}, the proof of Theorem~\ref{s07} uses
the rates only through the bound $\Vert c\Vert_\infty$ on the flip
rates. It thus applies to the rates which depend on $n$ considered in
Remark~\ref{s05}.
\end{remark}

\section{The rate function of the dynamical large deviations principle}
\label{sec03}

In this section, we collect some properties of the rate function
$\mc I_T(\,\cdot\,|z)$, introduced in \eqref{05}, needed in the proof
of the dynamical large deviations principle for the density of
particles.  The main result reads as follows.

\begin{proposition}
\label{s12}
The functional $\mc I_T(\,\cdot\,|z)$ is non-negative, lower
semicontinuous and has compact level sets. Moreover, $\mc I_T(x|z) =0$
if and only if $x_t$ solves the ODE $\dot x_t = F(x_t)$, $x_0=z$.
\end{proposition}

The next result provides an explicit formula for the rate function
$\mc I_T (x)$ on trajectories which do not touch the boundary of
$[0,1]$ at positive times.

\begin{lemma}
\label{s13}
Let $x\in D_T$ be such that $\mc I_T(x) <\infty$ and $0<x_t<1$ for all
$0<t\le T$. Then, there exists a measurable function
$\cb{p}\colon [0,T]\to\bb R$, unique up to a set of measure zero, such
that
\begin{equation}
\label{11}
\dot x_t \,=\, \partial_p \mc H(x_t,p_t) \,=\, B(x_t)\, e^{p_t}
\,-\, D(x_t)\, e^{-p_t} \quad \text{for almost all $t\in[0,T]$}\,.
\end{equation}
It is given by
\begin{equation}
\label{12}
p_t \,=\, \log\frac{\dot x_t + \sqrt{\dot x_t^2 + 4\,B(x_t)\,
    D(x_t)}}{2\,B(x_t)} \,=\, \frac{1}{2}\, W'(x_t) \,+\,
\operatorname{arcsinh}\frac{\dot x_t}{2\sqrt{B(x_t)\,
    D(x_t)}}\,,
\end{equation}
where $W$ has been introduced at \eqref{06}. Moreover,
\begin{align}
\label{13}
\mc I_T(x) \,&=\, \int_0^T \big\{\, p_t\, \dot x_t \,-\,
\mc H(x_t,p_t)\,\big\}\, dt \\
\label{14}
&=\, \int_0^T \Big\{\, B(x_t)\, \big[\, 1 - e^{p_t} + p_t\,
e^{p_t}\,\big] \,+\, D(x_t)\, \big[\, 1 - e^{-p_t} - p_t\,
e^{-p_t}\,\big] \Big\}\, dt\,.
\end{align}
\end{lemma}

The proof of these results is divided in several steps. In the next
lemma, we collect simple properties of the Lagrangian
$\mc L(\rho, v)$ introduced in \eqref{04}.

\begin{lemma}
\label{s14}
Let $\cb{\psi_*(z)} := \sup_{|p|\le 1}\{\, p\, z - ( e\, \Vert
c\Vert_\infty/2)\, p^2\}$, $z\in\bb R$, a convex, even function, which
is increasing on $[0,\infty)$ and vanishes only at $z=0$.
\begin{itemize}
\item[(a)] For every $\rho\in[0,1]$, $\mc L(\rho,\cdot\,)$ is convex,
lower semicontinuous, non-negative, and vanishes only at
$v = F(\rho)$. Moreover, $\mc L(\rho,v) \ge \psi_*(v - F(\rho))$ for
all $v\in\bb R$.
\item[(b)] $\mc L(\rho,v) \ge |v|\, \{\log[1+ |v|/(\Vert
c\Vert_\infty)] - 1\}$ for all $\rho\in[0,1]$, $v\in\bb R$.
\item[(c)] $\mc L(\rho,v) \le (v-F(\rho))^2/(4\,  c_{\min}\,
\min\{\rho,1-\rho\})$ for all $0<\rho<1$, $v\in\bb R$.
\item[(d)] $\mc L(\rho,v) \ge W'(\rho)\, v$ for all $0<\rho<1$,
$v\in\bb R$, with an equality if $v = -F(\rho)$.
\end{itemize}
\end{lemma}

\begin{proof} (a) Recall from \eqref{01} the definition of the rates
$B(\cdot)$, $D(\cdot)$.  From (\ref{04}), as $F=B-D$,
\begin{equation*}
\mc H(\rho,p) =  F(\rho)\, p +  B(\rho)\, (e^p-1-p) +
D(\rho)\, (e^{-p} - 1 + p).
\end{equation*}
Since $B + D = E_{\nu^n_\rho}[c] \ge c_{\min}$, the function $\mc H(\rho,\cdot)$
is strictly convex. Moreover,
$\mc H(\rho,0) = 0$  and
$\partial_p\mc H(\rho,0) = F(\rho).$
By convexity, $\mc H(\rho,p) \ge  F(\rho)\, p,$ $p\in\mathbb R.$
Consequently,
\begin{equation*}
\mc L(\rho, F(\rho))=\sup_{p\in\mathbb R}
\{F(\rho)p-\mc H(\rho,p)\} = 0.
\end{equation*}
On the other hand, if $v\neq F(\rho)$,
the derivative of $pv-\mc H(\rho,p)$
at $p=0$ is nonzero, which implies
$\mc L(\rho,v)>0$.
Since $\mc L(\rho,\cdot)$ is the supremum
of affine functions, it is convex and
lower semicontinuous. Its non-negativity
follows by taking $p=0$ in the supremum.
For $|p|\le 1$, we have $e^{\pm p} - 1\mp p \le (e/2)\, p^2.$
Together with $B + D\le \Vert c\Vert_\infty$, this yields
\begin{equation*}
\mc H(\rho,p) \,\le\,  F(\rho)\, p \,+\, ( e\Vert c\Vert_\infty/2)\, p^2\,.
\end{equation*}
Restricting the supremum to $|p|\le 1$ yields the lower bound in (a).

(b) Let $\cb{q} := \log[1+|v|/(\Vert c\Vert_\infty)]$ and
$\cb{p} := q\, {\rm sign}(v)$. If $v\ge 0$, then
\begin{equation*}
\mc H(\rho,p) \le B(\rho)\, (e^q - 1) \le |v|,
\end{equation*}
and the same bound holds for $v<0$. Hence
\begin{equation*}
\mc L(\rho,v) \ge p\, v - \mc H(\rho,p)
\ge |v|\, (q-1),
\end{equation*}
which proves (b).

(c) Since $(e^{p} - 1 - p) + (e^{-p} - 1 + p) = 2(\cosh p - 1) \ge p^2$,
and $\min\{B(\rho),D(\rho)\} \ge c_{\min}\min\{\rho,1-\rho\}$, we obtain
\begin{equation*}
\mc H(\rho,p) \ge F(\rho)\, p + c_{\min}\, \min\{\rho,1-\rho\}\,
p^2.
\end{equation*}
Taking the supremum over $p$ in the
definition of $\mc L$ yields (c).

(d) By \eqref{06}, $e^{W'(\rho)} = D(\rho)/B(\rho)$, so
that $\mc H(\rho, W'(\rho)) = 0$, which yields the inequality.
Moreover,
\begin{equation*}
\partial_p \mc H(\rho, W'(\rho)) = D(\rho) - B(\rho),
\end{equation*}
which is equal to $-F(\rho)$. Since $\mc H(\rho,\cdot)$ is
convex, the supremum which defines $\mc L(\rho, -F(\rho))$ is thus
attained at $p = W'(\rho)$.
\end{proof}

The next result provides a variational formula for the rate functional
$\mc I_T(\cdot) $, very similar to the one which appears in the theory
of large deviations of interacting particle systems, \cite[Chapter
10]{kl}. For $p\in C^1([0,T])$, let $J_{T,p} \colon D_T \to \bb R$ be
given by
\begin{equation*}
\cb{J_{T,p}(x)} \,:=\, p_T\, x_T \,-\, p_0\, x_0 \,-\, \int_0^T \dot
p_t\, x_t\, dt \,-\, \int_0^T \mc H(x_t,p_t)\, dt\,.
\end{equation*}

\begin{lemma}
\label{s15}
For each $p\in C^1([0,T])$, $J_{T,p} (\cdot)$ is continuous, and
\begin{equation*}
\mc I_T(x) = \sup_{p\in C^1([0,T])} J_{T,p}(x) \qquad
\text{for every $x\in D_T$}\,.
\end{equation*}
\end{lemma}

\begin{proof}
We divide the proof into three steps.

\smallskip\noindent{\it Step 1: Continuity of $J_{T,p}$.}  Fix
$p\in C^1([0,T])$.  Suppose that $x^n\to x$ in $D_T$ under the
Skorohod topology. Then $x^n_0\to x_0$, $x^n_T\to x_T$, and
$x^n_t\to x_t$ at every continuity point of $x$, hence almost
everywhere.  Since the paths take values in $[0,1]$ and $\mc H$ is
continuous, dominated convergence yields
\begin{equation*}
J_{T,p}(x^n)\longrightarrow J_{T,p}(x).
\end{equation*}
Thus, $J_{T,p}$ is continuous on $D_T$.

\smallskip\noindent{\it Step 2: Absolutely continuous paths.}
Suppose that $x$ is absolutely continuous.
By integration by parts, for every $p\in C^1([0,T])$,
\begin{equation*}
J_{T,p}(x)=\int_0^T \left\{p_t\dot x_t-\mc H(x_t,p_t)\right\}\, dt\,.
\end{equation*}
By the definition of $\mc L$, $ J_{T,p}(x)\le \mc I_T(x).  $ Hence,
\begin{equation*}
\sup_{p\in C^1([0,T])}J_{T,p}(x)
\le \mc I_T(x).
\end{equation*}

We turn to the reversed inequality.  For a bounded measurable function
$\cb{p}\colon [0,T] \to \bb R$, let
\begin{align*}
\cb{\widetilde J_{T,p}(x)} \,:=\, \int_0^T \left\{p_t\dot x_t-\mc
H(x_t,p_t)\right\}\, dt\,.
\end{align*}
Fix $K>0$. Since every measurable function $\cb{p}:[0,T]\to[-K,K]$ can be
approximated almost everywhere by $C^1$ functions taking values in
$[-K,K]$, dominated convergence implies that
\begin{equation*}
\sup_{p\in C^1([0,T])}J_{T,p}(x)
\ge
\sup_{\substack{p\text{ measurable}\\ |p|\le K}}
\widetilde J_{T,p}(x).
\end{equation*}

Let $(q_j)_{j\ge1}$ be dense in $[-K,K]$, with $q_1=0$. Denote by
$\cb{\mc A_m}$, $m \ge 1$, the set of measurable functions
$\cb{p}\colon [0,T] \to \{q_1,\ldots,q_m\}$. Let $p^{(m)}\in \mc A_m$ be
such that
\begin{equation*}
p^{(m)}_t\dot x_t-\mc H(x_t,p^{(m)}_t)
=\max_{1\le j\le m}
\{q_j\dot x_t-\mc H(x_t,q_j)\}\,, \quad 0\le t\le T\,.
\end{equation*}
By definition of $p^{(m)}$ and $\widetilde J_{T,p}$,
\begin{align*}
\sup_{\substack{p\text{ measurable}\\ |p|\le K}} \widetilde J_{T,p}(x)
\,  &\ge \,
\sup_{p \in \mc A_{m} }
\int_0^T \left\{p_t\dot x_t-\mc H(x_t,p_t)\right\}\, dt
\,\ge \,
\int_0^T \left\{p^{(m)}_t\dot x_t-\mc H(x_t,p^{(m)}_t)\right\}\, dt
\\
& =\, \int_0^T \max_{1\le j\le m}
\left\{q_j\dot x_t-\mc H(x_t,q_j)\right\}\, dt
\,.
\end{align*}
Therefore, by monotone convergence,
\begin{equation*}
\begin{aligned}&\sup_{p\in C^1([0,T])}J_{T,p}(x) \,\ge\,
\limsup_{m\to\infty} \int_0^T \max_{1\le j\le m}
\left\{q_j\dot x_t-\mc H(x_t,q_j)\right\}\, dt
\,=\,
\int_0^T\sup_{|q|\le K}
\{q\dot x_t-\mc H(x_t,q)\}\,dt.
\end{aligned}
\end{equation*}
Letting $K\to\infty$ and applying
monotone convergence again, yields that
\begin{equation*}
\sup_{p\in C^1([0,T])}J_{T,p}(x)
\ge \int_0^T\mc L(x_t,\dot x_t)\,dt
=\mc I_T(x).
\end{equation*}
This proves the assertion for
absolutely continuous paths.

\smallskip\noindent{\it Step 3: Non-absolutely continuous paths.}
Suppose that $x$ is not absolutely continuous.  Then there exists
$\varepsilon>0$ such that, for every $\delta>0$, we can find finitely
many non-overlapping intervals $[s_k,t_k]\subset[0,T]$ satisfying
\begin{equation*}
\sum_{k=1}^m(t_k-s_k)<\delta,
\qquad
\sum_{k=1}^m|x_{t_k}-x_{s_k}|
\ge\varepsilon.
\end{equation*}
Fix $M>0$ and choose $\delta^{-1}=\|c\|_\infty(e^M+1)$.  Set
$\cb{\theta_k}:=\operatorname{sign}(x_{t_k}-x_{s_k})$ and define the step
function
\begin{equation*}
p^M_t=M\sum_{k=1}^m\theta_k\,\mathbf 1_{(s_k,t_k]}(t).
\end{equation*}
By smoothing the jumps of $p^M$ in $(0,T)$ on short intervals to their
right, we can construct functions $p^{M,j}\in C^1([0,T])$ with
$\|p^{M,j}\|_\infty\le M$.  The right-continuity of $x$ yields that
\begin{equation*}
\begin{aligned}
\lim_{j\to\infty}
J_{T,p^{M,j}}(x)
=M\sum_{k=1}^m
\theta_k(x_{t_k}-x_{s_k})-\int_0^T\mc H(x_t,p^M_t)\,dt.
\end{aligned}
\end{equation*}
Since $\mc H(\rho,0)=0$ and
$|\mc H(\rho,p)| \le \|c\|_\infty(e^M+1)$, for $|p|\le M$, the choice
of $\delta$ implies
\begin{equation*}
\Big|\, \int_0^T \mc H(x_t,p^M_t)\,dt\, \Big| \,\le\, 1\,.
\end{equation*}
Therefore,
\begin{equation*}
\begin{aligned}
\sup_{p\in C^1([0,T])}J_{T,p}(x)
&\ge M\sum_{k=1}^m
|x_{t_k}-x_{s_k}|-1\ge M\varepsilon-1.
\end{aligned}
\end{equation*}
Letting $M\to\infty$, we conclude that
\begin{equation*}
\sup_{p\in C^1([0,T])}J_{T,p}(x) \,=\, +\infty\,.
\end{equation*}
Since $\mc I_T(x) = +\infty$, this completes the proof.
\end{proof}

Let $\Upsilon \colon \bb R_+ \to \bb R_+$ be given by
\begin{equation*}
\cb{\Upsilon (v) } \,:=\,  v\, \Big [\, \log \Big( e +
\frac{v}{\Vert c\Vert_\infty} \,\Big)\, -1 \, \Big]\,.
\end{equation*}

\begin{lemma}
\label{s16}
For every $x\in D_T$, $0\le s<t\le T$,
\begin{equation*}
|\, x(t)-x(s)\, | \, \le \, 2\, (t-s)\,
\Upsilon^{-1} \Big( \frac{\mc I_T(x)}{t-s} \Big)
\,+\, (e-1) \, \Vert c\Vert_\infty \, (t-s) \,.
\end{equation*}
\end{lemma}

\begin{proof}
Fix $0\leq s<t\leq T$ and $x\in D_T$.  We may assume, without loss of
generality, that $x$ is absolutely continuous. Thus,
\begin{equation*}
|x_t - x_s|\, \le\,
\int_s^t |\dot x_r| \, dr \,\le\, A\, (t-s) \,+\,
\int_s^t  |\dot x_r| \, \mtt 1\{ \, |\dot x_r| \ge A \, \}\, dr
\end{equation*}
for every $A>0$. Let
$\cb{g}\colon [ (e-1) \Vert c\Vert_\infty , \infty) \to \bb R_+$ be the
increasing function given by
$\cb{g(v)}: = \log [ 1 + v/\Vert c\Vert_\infty] - 1$.  By Lemma
\ref{s14}(a) and (b) and \eqref{05}, the second term is less than or
equal to
\begin{equation*}
\frac{1}{g(A)}\,
\int_s^t  |\dot x_r| \, g(|\dot x_r| )\,
\mtt 1\{  |\dot x_r| \ge A \}\, dr
\,\le\,
\frac{1}{g(A)}\,
\int_s^t  \mc L( x_r,  \dot x_r) \, dr
\,\le\,
\frac{1}{g(A)}\,
\int_0^T  \mc L( x_r , \dot x_r) \, dr
\,\le\, \frac{1}{g(A)}\,  \mc I_T(x)
\end{equation*}
provided $A\ge (e-1) \, \Vert c\Vert_\infty$. Therefore,
\begin{equation*}
|x_t - x_s|\, \le\,  \inf_{A\ge (e-1) \, \Vert c\Vert_\infty}
\big\{\, A\, (t-s) \,+\, \frac{1}{g(A)}\,  \mc I_T(x) \, \big\}\,.
\end{equation*}
Let $\cb{A'}:= A - (e-1) \, \Vert c\Vert_\infty$,
$\cb{h(A')}: = g(A' + (e-1) \, \Vert c\Vert_\infty) = \log [ e + A'/\Vert
c\Vert_\infty] - 1$ to rewrite this expression as
\begin{equation*}
\inf_{A' \ge 0}
\big\{\, A'\, (t-s) \,+\, \frac{1}{h(A')}\,  \mc I_T(x) \, \big\}
\,+\, (e-1) \, \Vert c\Vert_\infty \, (t-s) \,.
\end{equation*}
If $\mc I_T(x)>0$, choose $A'>0$ so that $A'\, (t-s) \,=\,  [1/ h(A')] \,  \mc I_T(x) $,
that is $\Upsilon (A') = A'\, h(A') \,=\,  \mc I_T(x) / (t-s)$.
The case $\mc I_T(x)=0$ follows by letting $A'\downarrow 0$ in the preceding bound.
\end{proof}

\begin{proof}[Proof of Proposition \ref{s12}]
By Lemma~\ref{s15}, $\mc I_T$ is the supremum of continuous
functions, hence lower semicontinuous, and so is $\mc I_T(\cdot|z)$,
since $\{x : x_0=z\}$ is a closed set. By the definition \eqref{05}
and Lemma~\ref{s14}(a), $\mc I_T (\cdot|z)$ is non-negative. By
this same result, it vanishes if and only if $\dot x_t = F(x_t)$ for
$0\le t\le T$ and $x_0=z$.

Fix $q>0$. As $\mc I_T(\cdot|z)$ is lower semicontinuous, the level
set $\cb{\ms E_q} := \{\mc I_T(\cdot|z)\le q\}$ is closed. Since
$\mc I_T(x|z)\le q$ implies $\mc I_T(x)<\infty$, every trajectory
in $\ms E_q$ is absolutely continuous. Hence,
$\ms E_q\subset C([0,T])$. By Lemma~\ref{s16}, the trajectories
in $\ms E_q$ are equicontinuous. Moreover, they are uniformly
bounded since they take values in $[0,1]$. Hence, by the
Arzel\`a--Ascoli theorem, $\ms E_q$ is relatively compact in
$C([0,T])$. Since $\ms E_q$ is closed, it is compact in
$C([0,T])$, and therefore compact in $D([0,T])$. This completes
the proof.
\end{proof}

\begin{proof}[Proof of Lemma \ref{s13}]
Let $I:= \mc I_T(x)$. By Lemma~\ref{s15},
$I = \sup_{p\in C^1([0,T])} J_{T,p}(x)$ and, as $J_{T,0}(x)=0$,
$I\ge 0$.

\smallskip\noindent{\it Step 1: Reduction to a pointwise problem.} As
$x$ is absolutely continuous, by Step 2 of the proof of
Lemma~\ref{s15} (or by \eqref{05}),
\begin{equation*}
I \,=\, \int_0^T \mc L(x_t,\dot x_t)\, dt\,.
\end{equation*}
Denote by $\cb{\mc T}$ the set of points $t\in(0,T)$ at which $x$ is
differentiable. Its complement in $[0,T]$ has Lebesgue measure zero,
the function $t\mapsto \dot x_t$ is measurable on $\mc T$, and, by
assumption, $0<x_t<1$ for all $t\in\mc T$.

\smallskip\noindent{\it Step 2: The maximiser.} Fix $0<\rho<1$ and
$v\in\bb R$, and write $B$, $D$ for $B(\rho)$,
$D(\rho)$. By \eqref{01}, $B\ge c_{\min}\,(1-\rho)>0$ and
$D\ge c_{\min}\,\rho>0$. The function
$\cb{g(q)} := q\,v - \mc H(\rho,q)$ is smooth,
$g''(q) = -\,(B e^q + D e^{-q})<0$, and $g(q)\to-\infty$ as
$|q|\to\infty$. Hence, the supremum which defines $\mc L(\rho,v)$ in
\eqref{04} is attained at a unique point $\cb{p(\rho,v)}$,
characterised by $g'(p(\rho,v))=0$, that is, by
\begin{equation*}
v \,=\, B\, e^{p(\rho,v)} \,-\, D\, e^{-p(\rho,v)}\,.
\end{equation*}
As $q\mapsto B e^q - D e^{-q}$ is a strictly increasing
bijection of $\bb R$, $p(\rho,v)$ is the only solution of this
equation, and $y = e^{p(\rho,v)}$ is the positive root of
$B y^2 - v\, y - D = 0$. This is the first identity in
\eqref{12}. For the second one, let $\cb{a} := 2\sqrt{BD}$,
$p=p(\rho,v)$, and $\cb{r} := p - (1/2)\log(D/B)$. Then,
\begin{equation}
\label{15}
B\, e^{p} \,-\, D\, e^{-p} \,=\, a\, \sinh r\,,\qquad
B\, e^{p} \,+\, D\, e^{-p} \,=\, a\, \cosh r\,,
\end{equation}
so that $r = \operatorname{arcsinh}(v/a)$. Since
$e^{W'(\rho)} = D(\rho)/B(\rho)$ (see the proof of
Lemma~\ref{s14}(d)), the second identity follows.

The map $(\rho,v)\mapsto p(\rho,v)$ is continuous on
$(0,1)\times\bb R$. Hence, $\cb{p_t} := p(x_t,\dot x_t)$ for $t\in\mc T$,
$\cb{p_t} := 0$ otherwise, defines a measurable function which satisfies
\eqref{11} for all $t\in\mc T$. Conversely, if $\tilde p$
satisfies \eqref{11} almost everywhere, by uniqueness of the
solution, $\tilde p_t = p_t$ for almost all $t$.

\smallskip\noindent{\it Step 3: The formula for $\mc I_T$.} By Step 2,
$\mc L(x_t,\dot x_t) = p_t\,\dot x_t - \mc H(x_t,p_t)$ for
$t\in\mc T$, which proves \eqref{13}. Replacing $v$ by
$B e^{p} - D e^{-p}$, $p=p(\rho,v)$, in the first term,
\begin{equation*}
p\, v \,-\, \mc H(\rho,p) \,=\,
p\,(B e^{p} - D e^{-p}) - B\, (e^p-1) - D\, (e^{-p}-1)
\,=\, B\,[\,1-e^p+p\,e^p\,] + D\,[\,1-e^{-p}-p\,e^{-p}\,]\,,
\end{equation*}
which yields \eqref{14}.
\end{proof}

\subsection*{$\mc I_T$-density}

In this subsection, we show that any trajectory with finite rate can
be approximated by a sequence of regular trajectories. The main result
reads as follows. Let $\cb{\mc A} \subset D_T$ be the subset of
trajectories $x\in C^1([0,T])$ such that (a) there exists $\delta>0$
such that $\dot x_t=F(x_t)$ for $0\leq t\leq\delta$, and (b) $0<x_t<1$
for all $0<t\leq T$.

\begin{proposition}
\label{s17}
Let $x\in D_T$ such that $\mc I_T(x) <+\infty$. Then, there exists a
sequence of trajectories $x^{(n)} \in \mc A$ such that
$x^{(n)}_0 = x_0$ for all $n$, $x^{(n)} \to x$ in $D_T$ and
$\mc I_T(x^{(n)} ) \to \mc I_T(x)$.
\end{proposition}

The proof of this result is divided in three steps. The assertion
follows from Lemmata \ref{s18}, \ref{s19}, and \ref{s21}
below, whose approximations preserve the initial condition.
Let $\cb{\mc A_1}\subset D_T$ be the subset of trajectories $x$ in $D_T$ for
which there exists $\delta>0$ such that $\dot x_t = F(x_t)$ for
$0\le t\le \delta$.

\begin{lemma}
\label{s18}
Let $x\in D_T$ such that $\mc I_T(x) <+\infty$. Then, there exists a
sequence of trajectories $x^{(n)} \in \mc A_1$ such that $x^{(n)} \to
x$ in $D_T$ and $\mc I_T(x^{(n)} ) \to \mc I_T(x)$.
\end{lemma}

\begin{proof}
Fix $x\in D_T$ such that $\mc I_T(x)<\infty$, and let
$\cb{z}:=x_0$. By \eqref{05}, $x\in D^{\rm ac}_T$; in particular, $x$
is uniformly continuous on $[0,T]$. Denote by $(y_t : t\ge0)$ the
solution of the ODE $\cb{\dot y_t}=F(y_t)$, $y_0=z$. As
$F(0)=B(0)>0$ and $F(1)=-D(1)<0$, $y$ takes values in
$[0,1]$. Moreover, $0<y_t<1$ for every $t>0$.  Indeed, if $y_{t_0}=0$
for some $t_0>0$, then $t_0$ is a minimum point of $y$ in the interior
of $[0,\infty)$, so that $0=\dot y_{t_0}=F(0)$, which is a
contradiction. The same argument excludes $y_{t_0}=1$.  Finally, as
$|F|\le B+D\le\|c\|_\infty$ on $[0,1]$,
$|y_t-z|\le\|c\|_\infty\,t$ for all $t\ge0$.

For $0<\epsilon<T/2$, let $\cb{x^\epsilon}$ be the trajectory which follows
the ODE during the time interval $[0,\epsilon]$, then retraces this
path backwards, returning to $z$ at time $2\epsilon$, and then follows
$x$ with a delay $2\epsilon$:
\begin{equation*}
\cb{x^\epsilon_t}\;:=\;
\begin{cases}
y_t\,, & 0\le t\le\epsilon\,,\\
y_{2\epsilon-t}\,, & \epsilon\le t\le2\epsilon\,,\\
x_{t-2\epsilon}\,, & 2\epsilon\le t\le T\,.
\end{cases}
\end{equation*}
As $y_0=x_0=z$, the definitions agree at $t=\epsilon$ and at
$t=2\epsilon$. Hence, $x^\epsilon$ belongs to $D^{\rm ac}_T$, takes
values in $[0,1]$, $x^\epsilon_0=x_0$, and its derivative is given by
$\dot x^\epsilon_t=F(x^\epsilon_t)$ for $0<t<\epsilon$,
$\dot x^\epsilon_t=-F(x^\epsilon_t)$ for $\epsilon<t<2\epsilon$, and
$\dot x^\epsilon_t=\dot x_{t-2\epsilon}$ for almost every
$2\epsilon<t<T$. As $x^\epsilon$ coincides on $[0,\epsilon]$ with the
solution $y$ of the ODE, $x^\epsilon\in\mc A_1$ (with $\delta=\epsilon$).

We claim that $x^\epsilon$ converges to $x$ uniformly on $[0,T]$,
and therefore in $D_T$, as $\epsilon\to0$. Indeed, for $x\in D_T$ and
$\theta>0$, let $w(x,\theta)$ be the modulus of continuity of the
trajectory $x$:
\begin{equation}
\label{58}
\cb{w(x,\theta)}:=\sup_{|t-s|\le\theta}|x_t-x_s|\,.
\end{equation}
For $0\le t\le2\epsilon$, $x^\epsilon_t=y_s$ for some
$0\le s\le\epsilon$, so that
$|x^\epsilon_t-x_t|\le|y_s-z|+|x_0-x_t|\le\|c\|_\infty\,\epsilon
+w(x,2\epsilon)$, while, for $2\epsilon\le t\le T$,
$|x^\epsilon_t-x_t|=|x_{t-2\epsilon}-x_t|\le w(x,2\epsilon)$. Hence,
\begin{equation*}
\sup_{0\le t\le T}|x^\epsilon_t-x_t|\;\le\;\|c\|_\infty\,\epsilon
\;+\;w(x,2\epsilon)\,,
\end{equation*}
and the right-hand side vanishes as $\epsilon\to0$ because $x$ is
uniformly continuous.

We turn to the cost of $x^\epsilon$. By \eqref{05} and the changes of
variables $s=2\epsilon-t$ and $s=t-2\epsilon$ in the integrals over
$[\epsilon,2\epsilon]$ and $[2\epsilon,T]$,
\begin{equation*}
\mc I_T(x^\epsilon)\;=\;\int_0^\epsilon\mc L(y_s,F(y_s))\,ds
\;+\;\int_0^\epsilon\mc L(y_s,-F(y_s))\,ds
\;+\;\int_0^{T-2\epsilon}\mc L(x_s,\dot x_s)\,ds\,.
\end{equation*}
By Lemma~\ref{s14}(a), the first integral vanishes and, since
$\mc L$ is non-negative, the third one is bounded by $\mc I_T(x)$.

The second integral is the cost of climbing the potential $W$ against
the flow of the ODE. Recall from \eqref{06}, \eqref{01} that $W$
is continuous on $[0,1]$, smooth on $(0,1)$, and that
$W'=\log(D/B)$ on $(0,1)$. Fix $0<a<\epsilon$; the interval
$[0,a)$ is excluded because $W$ is not differentiable at $0$ and $1$.
Since $y_s\in(0,1)$ for $a\le s\le\epsilon$, by Lemma~\ref{s14}
(d) and the chain rule,
\begin{equation*}
\mc L(y_s,-F(y_s))\;=\;-\,W'(y_s)\,F(y_s)\;=\;-\,W'(y_s)\,\dot y_s
\;=\;-\,\frac{d}{ds}\,W(y_s)\,,\qquad a\le s\le\epsilon\,,
\end{equation*}
so that
$\int_a^\epsilon\mc L(y_s,-F(y_s))\,ds=W(y_a)-W(y_\epsilon)$. Let
$a\downarrow0$. As the integrand is non-negative and $W$ is continuous
on $[0,1]$, by the monotone convergence theorem,
\begin{equation*}
\int_0^\epsilon\mc L(y_s,-F(y_s))\,ds\;=\;W(z)\,-\,W(y_\epsilon)\,.
\end{equation*}
Therefore,
\begin{equation*}
\mc I_T(x^\epsilon)\;\le\;\mc I_T(x)\;+\;W(z)\;-\;W(y_\epsilon)\,.
\end{equation*}
As $y_\epsilon\to z$ and $W$ is continuous on $[0,1]$,
$\limsup_{\epsilon\to0}\mc I_T(x^\epsilon)\le\mc I_T(x)$. On the other
hand, by Lemma~\ref{s15}, $\mc I_T$ is the supremum of the
continuous functionals $J_{T,p}$, $p\in C^1([0,T])$, and is therefore
lower semicontinuous. Since $x^\epsilon\to x$ in $D_T$,
$\liminf_{\epsilon\to0}\mc I_T(x^\epsilon)\ge\mc I_T(x)$.

To complete the proof, it remains to set $\cb{x^{(n)}}:=x^{\epsilon_n}$ for
a sequence $(\epsilon_n : n\ge1)$ in $(0,T/2)$ which converges to $0$.
Note that $x^{(n)}_0=x_0$ for all $n$, so that, in addition,
$\mc I_T(x^{(n)}|x_0)\to\mc I_T(x|x_0)$.
\end{proof}

The next approximation relies on a representation of the Lagrangian
$\mc L$ stated in the next result. For $\beta$, $a\ge0$, let
\begin{equation*}
\cb{g(\beta,a)}\;:=\;\sup_{p\in\bb R}\big\{\,p\,a-\beta\,(e^{p}-1)\,\big\}\,,
\end{equation*}
so that $g(\beta,a)=a\log(a/\beta)-a+\beta$ if $\beta>0$, where
$0\log0=0$, while $g(0,0)=0$ and $g(0,a)=+\infty$ if $a>0$. As a
supremum of linear functions of $(\beta,a)$, $g$ is convex on
$[0,\infty)^2$. Moreover, $g(\beta,\beta)=0$ and, for $\beta$,
$\beta'>0$ and $a\ge0$,
\begin{equation}
\label{19}
g(\beta,a)-g(\beta',a)\;=\;a\log\frac{\beta'}{\beta}\,+\,\beta-\beta'\,.
\end{equation}

Let
\begin{equation}
\label{57}
\cb{a(\rho,v)}\,:=\,\tfrac12\big\{\big(v^2
+4B(\rho)D(\rho)\big)^{1/2}+v\big\}\,,
\qquad
\cb{d(\rho,v)}\,:=\,\tfrac12\big\{\big(v^2
+4B(\rho)D(\rho)\big)^{1/2}-v\big\}\,,
\end{equation}
so that $a(\rho,v)$, $d(\rho,v)\ge0$, $a(\rho,v)-d(\rho,v)=v$,
$a(\rho,v)\,d(\rho,v)=B(\rho)D(\rho)$ and, as
$4BD\le(B+D)^2\le\|c\|_\infty^2$ by \eqref{01},
\begin{equation}
\label{22}
a(\rho,v)+d(\rho,v)\;=\;\big(v^2+4B(\rho)D(\rho)\big)^{1/2}
\;\le\;|v|+\|c\|_\infty\,.
\end{equation}

\begin{lemma}
\label{s57}
For all $\rho\in[0,1]$ and $v\in\bb R$,
\begin{equation*}
\mc L(\rho,v)\;=\;g\big(B(\rho),a(\rho,v)\big)\,+\,
g\big(D(\rho),d(\rho,v)\big)\,.
\end{equation*}
\end{lemma}

\begin{proof}
Fix $\rho\in[0,1]$ and $v\in\bb R$. For $a$, $d\ge0$ such that $a-d=v$,
and $p\in\bb R$,
\begin{equation}
\label{20}
p\,v-\mc H(\rho,p)\;=\;\big\{p\,a-B(\rho)\,(e^{p}-1)\big\}
\,+\,\big\{-p\,d-D(\rho)\,(e^{-p}-1)\big\}\,.
\end{equation}
As the supremum over $p$ (equivalently, over $-p$) of the second term
is $g(D(\rho),d)$,
\begin{equation}
\label{21}
\mc L(\rho,v)\;\le\;g\big(B(\rho),a\big)\,+\,g\big(D(\rho),d\big)
\qquad\text{for all $a$, $d\ge0$ such that $a-d=v$.}
\end{equation}

It remains to prove the reversed inequality.  If $0<\rho<1$, then
$a(\rho,v)>0$, $d(\rho,v)>0$, and,
$a(\rho,v)\,d(\rho,v)=B(\rho)D(\rho)$. It follows from this identity
that the derivatives of the two concave functions of $p$ between
braces in \eqref{20}, with $a=a(\rho,v)$, $d=d(\rho,v)$, vanish at the
same point $p_0=\log\{a(\rho,v)/B(\rho)\}$. Hence, the supremum of
their sum is the sum of their suprema, which is the assertion of the
lemma.

If $\rho=1$, then $B(1)=0$, $a(1,v)=v^+$ and $d(1,v)=v^-$.  If $v>0$,
then the right-hand side of the statement of the lemma is equal to
$g(0,v) + g(D(1), 0) \ge g(0,v) = +\infty$, and $\mc L(1,v)=+\infty$
as well. If $v\le0$, then the right-hand side of the statement of the
lemma is equal to $g(D(1),v^-) $, and $\mc L(1,v)=g(D(1),-v)$. This
proves the assertion for $\rho=1$. The case $\rho=0$ is analogous.
\end{proof}

Let $\cb{\mc A_2}\subset D_T$ be the subset of trajectories $x$ in $\mc A_1$
such that $0<x_t <1$ for all $t\in (0,T]$.

\begin{lemma}
\label{s19}
Let $x\in D_T$ such that $\mc I_T(x) <+\infty$. Then, there exists a
sequence of trajectories $x^{(n)} \in \mc A_2$ such that $x^{(n)} \to
x$ in $D_T$ and $\mc I_T(x^{(n)} ) \to \mc I_T(x)$.
\end{lemma}

\begin{proof}
Since the Skorohod topology is metrisable, by Lemma~\ref{s18} and a
diagonal argument, it is enough to prove the assertion for trajectories
$x\in\mc A_1$ such that $\mc I_T(x)<\infty$. Fix such a trajectory, and
let $0<\delta\le T$ be such that $\cb{\dot x_t}=F(x_t)$ for $0\le
t\le\delta$.

Denote by $(x^*_t : t\ge0)$ the solution of the ODE
$\cb{\dot x^*_t}=F(x^*_t)$, $x^*_0=x_0$. We showed in the proof of
Lemma~\ref{s18} that $x^*$ takes values in $[0,1]$ and that
$0<x^*_t<1$ for all $t>0$. Hence, by continuity,
\begin{equation}
\label{16}
\cb{\kappa_*}\;:=\;\min_{\delta\le t\le T}\min\{x^*_t,1-x^*_t\}\;>\;0\,.
\end{equation}
On the other hand, by uniqueness of the solution of the ODE,
$x_t=x^*_t$ for $0\le t\le\delta$.

For $n\ge2$, let $\cb{\lambda}:=1/n\in(0,1/2]$, and let
\begin{equation}
\label{17}
\cb{x^{(n)}}\;:=\;(1-\lambda)\,x\;+\;\lambda\,x^*
\;=\;\Big(1-\frac1n\Big)\,x\;+\;\frac1n\,x^*\,.
\end{equation}

\smallskip\noindent\textit{Step 1: Elementary properties of $x^{(n)}$.}
The trajectory $x^{(n)}$ is absolutely continuous, takes values in
$[0,1]$, $x^{(n)}_0=x_0$, and
$\dot x^{(n)}_t=(1-\lambda)\,\dot x_t+\lambda\,F(x^*_t)$ for almost every
$t\in[0,T]$. As $x=x^*$ on $[0,\delta]$, $x^{(n)}$ coincides with $x^*$
on this interval, so that $x^{(n)}\in\mc A_1$. Moreover, for
$0<t\le T$,
\begin{equation}
\label{18}
\begin{aligned}
x^{(n)}_t\;&=\;(1-\lambda)\,x_t+\lambda\,x^*_t\;\ge\;\lambda\,x^*_t\;>\;0\,,\\
1-x^{(n)}_t\;&=\;(1-\lambda)\,(1-x_t)+\lambda\,(1-x^*_t)\;\ge\;
\lambda\,(1-x^*_t)\;>\;0\,.
\end{aligned}
\end{equation}
Hence, $x^{(n)}\in\mc A_2$. Finally,
$\sup_{0\le t\le T}|x^{(n)}_t-x_t|=\lambda\sup_{0\le t\le T}|x^*_t-x_t|
\le1/n$, so that $x^{(n)}$ converges to $x$ uniformly, and therefore in
$D_T$. By Lemma~\ref{s15}, $\mc I_T$ is lower semicontinuous, so
that $\liminf_n\mc I_T(x^{(n)})\ge\mc I_T(x)$. It remains to prove that
$\limsup_n\mc I_T(x^{(n)})\le\mc I_T(x)$.

If $B$ and $D$ were affine, $\mc H(\cdot,p)$ would be affine
for every $p\in\bb R$, $\mc L$ would be jointly convex, and the bound
$\mc I_T(x^{(n)})\le(1-\lambda)\,\mc I_T(x)+\lambda\,\mc I_T(x^*)
=(1-\lambda)\,\mc I_T(x)$ would follow at once. This is not true in
general: if $F$ is not affine, the set of zeros of $\mc I_T$, which is
the set of solutions of the ODE, is not convex, so that $\mc I_T$ is not
convex. We recover convexity by writing $\mc L$ in terms of the rates
$B$, $D$ and of the fluxes of created and annihilated
particles. The error due to the non-linearity of $B$ and $D$
is of order $\lambda$, and it is controlled by \eqref{18}, which
asserts that the rates along $x^{(n)}$ are also at least of order
$\lambda$.

\smallskip\noindent\textit{Step 2: A pointwise bound.} Fix
$t\in[\delta,T]$ such that $x$ is differentiable at $t$ and
$\mc L(x_t,\dot x_t)<\infty$, which is the case for almost every
$t\in[\delta,T]$. Let $\cb{a_t}:=a(x_t,\dot x_t)$,
$\cb{d_t}:=d(x_t,\dot x_t)$, and
\begin{equation*}
\begin{gathered}
\cb{a^{(n)}_t}\,:=\,(1-\lambda)\,a_t+\lambda\,B(x^*_t)\,,\qquad
\cb{d^{(n)}_t}\,:=\,(1-\lambda)\,d_t+\lambda\,D(x^*_t)\,,\\
\cb{B^{(n)}_t}\,:=\,(1-\lambda)\,B(x_t)+\lambda\,B(x^*_t)\,,\qquad
\cb{D^{(n)}_t}\,:=\,(1-\lambda)\,D(x_t)+\lambda\,D(x^*_t)\,.
\end{gathered}
\end{equation*}
As $B(x^*_t)-D(x^*_t)=F(x^*_t)$ and $a(\rho, v) - d(\rho, v)=v$,
$a^{(n)}_t-d^{(n)}_t=\dot x^{(n)}_t$. Since $g$ is convex and
$g(\beta,\beta)=0$, by Lemma \ref{s57},
\begin{equation*}
g\big(B^{(n)}_t,a^{(n)}_t\big)\,+\,g\big(D^{(n)}_t,d^{(n)}_t\big)
\;\le\;(1-\lambda)\,\big\{g\big(B(x_t),a_t\big)
+g\big(D(x_t),d_t\big)\big\}
\;=\;(1-\lambda)\,\mc L(x_t,\dot x_t)\,.
\end{equation*}

Since $a^{(n)}_t-d^{(n)}_t=\dot x^{(n)}_t$, by \eqref{21},
\begin{equation*}
\mc L(x^{(n)}_t,\dot x^{(n)}_t) \,\le\,
g\big(B(x^{(n)}_t),a^{(n)}_t\big)\,+\,g\big(D(x^{(n)}_t),d^{(n)}_t\big)\,.
\end{equation*}
Therefore, in view of the previous two bounds,
\begin{equation}
\label{24}
\mc L(x^{(n)}_t,\dot x^{(n)}_t)\;\le\;(1-\lambda)\,\mc L(x_t,\dot x_t)
\;+\;R^{(n)}_t\,,
\end{equation}
where
\begin{equation*}
\cb{R^{(n)}_t}\;:=\;
g\big(B(x^{(n)}_t),a^{(n)}_t\big)
\,+\,g\big(D(x^{(n)}_t),d^{(n)}_t\big)
\,-\, g\big(B^{(n)}_t,a^{(n)}_t\big)
\, - \,g\big(D^{(n)}_t,d^{(n)}_t\big)
\,.
\end{equation*}

Since $0< x^*_t <1$, $B^{(n)}_t>0$, $D^{(n)}_t>0$, $B(x^{(n)}_t)>0$,
and $D(x^{(n)}_t) >0$. Therefore, by \eqref{19},
\begin{equation}
\label{59}
R^{(n)}_t \; \le \;a^{(n)}_t\log^{+}\frac{B^{(n)}_t}{B(x^{(n)}_t)}
\,+\,d^{(n)}_t\log^{+}\frac{D^{(n)}_t}{D(x^{(n)}_t)}
\,+\,\big|B(x^{(n)}_t)-B^{(n)}_t\big|
\,+\,\big|D(x^{(n)}_t)-D^{(n)}_t\big|\,.
\end{equation}

\smallskip\noindent\textit{Step 3: The remainder.}  In this step, we
provide a uniform bound for $R^{(n)}_t $ and show that it converges
pointwise to $0$.

As
$x^{(n)}_t-x_t=\lambda\,(x^*_t-x_t)$ and
$x^{(n)}_t-x^*_t=(1-\lambda)\,(x_t-x^*_t)$, writing
$B(x^{(n)}_t)-B^{(n)}_t$ as
$(1-\lambda)\{B(x^{(n)}_t)-B(x_t)\}
+\lambda\{B(x^{(n)}_t)-B(x^*_t)\}$ yields
\begin{equation*}
\big|B(x^{(n)}_t)-B^{(n)}_t\big|\;\le\;
2K_0\,\lambda\,(1-\lambda)\,|x_t-x^*_t|\;\le\;2K_0\,\lambda\,,
\end{equation*}
and the same bound holds for $|D(x^{(n)}_t)-D^{(n)}_t|$. On the other
hand, as $\log^+ y\le (y-1)^+$, by the previous bound,
\begin{equation}
\label{25}
\log^{+}\frac{B^{(n)}_t}{B(x^{(n)}_t)}\;\le\;
\frac{2K_0\,\lambda}{B(x^{(n)}_t)}\;\le\;
\frac{2K_0}{c_{\min}}\,\min\Big\{\frac{1}{\kappa_*}\,,\,
\frac{2\lambda}{1-x_t}\Big\}\,,
\end{equation}
where $2\lambda/(1-x_t):=+\infty$ if $x_t=1$. The second inequality
holds because, by \eqref{01}, \eqref{18}, \eqref{16}, and since
$\lambda\le1/2$,
$B(x^{(n)}_t)\ge c_{\min}\,(1-x^{(n)}_t)\ge
c_{\min}\max\{\lambda\kappa_*,(1-x_t)/2\}$.  The same bound, with
$1-x_t$ replaced by $x_t$, holds for
$\log^{+}\{D^{(n)}_t/D(x^{(n)}_t)\}$. Finally, by \eqref{22} and
\eqref{01}, $a^{(n)}_t+d^{(n)}_t\le|\dot x_t|+\|c\|_\infty$.  Putting
these estimates together, we obtain that, for all $n\ge2$,
\begin{equation*}
0\;\le\;R^{(n)}_t\;\le\;C_0\,\big(1+|\dot x_t|\big)\,,\qquad\text{where}\quad
\cb{C_0}\,:=\,2K_0\,\Big\{1+\frac{1+\|c\|_\infty}{c_{\min}\,\kappa_*}\Big\}\,.
\end{equation*}

It remains to show that $R^{(n)}_t\to0$ as $n\to\infty$. The last two
terms on the right-hand side of \eqref{59} are bounded by
$2K_0\lambda = 2K_0/n$. If $x_t<1$, by \eqref{25}, the logarithm in
the first term vanishes as $n\to\infty$, while
$a^{(n)}_t\le|\dot x_t|+\|c\|_\infty$. If $x_t=1$, as
$\mc L(1,\dot x_t)<\infty$ and $g(0,a)=+\infty$ if $a>0$, by Lemma
\ref{s57}, $\dot x_t\le0$ so that
$a_t = a(x_t, \dot x_t) =(\dot x_t)^+=0$ and
$a^{(n)}_t=\lambda\,B(x^*_t)\le \lambda\,\|c\|_\infty$. In this case,
by \eqref{25}, the first term on the right-hand side of \eqref{59} is
bounded by $2K_0\|c\|_\infty\lambda/(c_{\min}\kappa_*)$. The second
term is handled in the same way, using that $d_t=(\dot x_t)^-=0$ if
$x_t=0$.

\smallskip\noindent\textit{Step 4: Conclusion.} As $x^{(n)}=x=x^*$ on
$[0,\delta]$, by Lemma~\ref{s14}(a),
$\mc L(x^{(n)}_t,\dot x^{(n)}_t)=\mc L(x_t,\dot x_t)=0$ for almost
every $0\le t\le\delta$. Hence, by \eqref{05} and \eqref{24},
\begin{equation*}
\mc I_T(x^{(n)})\;\le\;(1-\lambda)\int_\delta^T\mc L(x_t,\dot x_t)\,dt
\;+\;\int_\delta^TR^{(n)}_t\,dt\;\le\;\mc I_T(x)\;+\;\int_\delta^TR^{(n)}_t\,dt\,.
\end{equation*}
Since $\dot x$ is integrable on $[0,T]$, by Step~3 and the dominated
convergence theorem, the last integral vanishes as $n\to\infty$. Thus,
$\limsup_n\mc I_T(x^{(n)})\le\mc I_T(x)$, which, together with Step~1,
proves that $\mc I_T(x^{(n)})\to\mc I_T(x)$.

Note, finally, that the approximations constructed in the proof of
Lemma~\ref{s18} and in \eqref{17} preserve the initial condition.
Hence, the sequence $x^{(n)}$ can be chosen so that $x^{(n)}_0=x_0$ for
all $n$, in which case $\mc I_T(x^{(n)}|x_0)\to\mc I_T(x|x_0)$ as well.
\end{proof}

\begin{lemma}
\label{s20}
Fix $0<\kappa\le1/2$, and let
$\cb{C_\kappa}:=2K_0\{1+(1+\|c\|_\infty)/(c_{\min}\kappa)\}$. Then, for all
$\rho,\rho'\in[\kappa,1-\kappa]$ and $v\in\mathbb R$,
\begin{equation*}
\mc L(\rho,v)\;\le\;\mc L(\rho',v)+C_\kappa\,(1+|v|)\,|\rho-\rho'|\,.
\end{equation*}
\end{lemma}

\begin{proof}
Fix $\rho$, $\rho'\in[\kappa,1-\kappa]$ and $v\in\mathbb R$, and let
$a := a(\rho',v)$, $d := d(\rho',v)$ be given by \eqref{57}. By
\eqref{21} at $\rho$ and by Lemma \ref{s57} at $\rho'$,
\begin{equation*}
\mc L(\rho,v)-\mc L(\rho',v) \,\le\, g\big(B(\rho),a\big) -
g\big(B(\rho'),a\big) \,+\, g\big(D(\rho),d\big) - g\big(D(\rho'),d\big)\,.
\end{equation*}
By \eqref{02}, $B$ and $D$ are bounded below by
$c_{\min}\kappa$ on $[\kappa,1-\kappa]$. Hence, by \eqref{19},
the right-hand side is bounded by
\begin{equation*}
(a+d)\,\Big\{\log^{+}\frac{B(\rho')}{B(\rho)}
+\log^{+}\frac{D(\rho')}{D(\rho)}\Big\}
+\big|B(\rho)-B(\rho')\big|+\big|D(\rho)-D(\rho')\big|\,.
\end{equation*}
By \eqref{22}, $a+d\le|v|+\|c\|_\infty\le(1+\|c\|_\infty)(1+|v|)$.
As $\log y\le y-1$,
$\log^{+}\{B(\rho')/B(\rho)\}\le K_0|\rho-\rho'|/(c_{\min}\kappa)$, and
the same bound holds for $D$. This proves the assertion.
\end{proof}

Let $\cb{\mc A_3}\subset D_T$ be the subset of trajectories $x$ in $\mc A_2$
which belong to $C^1([0,T])$. Note that $\mc A_3 = \mc A$.

\begin{lemma}
\label{s21}
Let $x\in D_T$ such that $\mc I_T(x) <+\infty$. Then, there exists a
sequence of trajectories $x^{(n)} \in \mc A_3$ such that $x^{(n)} \to
x$ in $D_T$ and $\mc I_T(x^{(n)} ) \to \mc I_T(x)$.
\end{lemma}

\begin{proof}
Since the Skorohod topology is metrisable, by Lemma~\ref{s19} and a
diagonal argument, it is enough to prove the assertion for trajectories
$x\in\mc A_2$ such that $\mc I_T(x)<\infty$. We mollify such a trajectory
in time, but only away from $t=0$, where we leave it unchanged.
Otherwise, the approximation would not belong to $\mc A_1$ in general:
if $F$ is not affine, an average of time translates of a solution of the
ODE is not a solution. Leaving the trajectory unchanged near $t=0$
also preserves the initial condition.

Fix $x\in\mc A_2$ such that $\mc I_T(x)<\infty$, and let $0<\delta\le T$
be such that $\dot x_t=F(x_t)$ for almost every $0\le t\le\delta$. As $x$
is absolutely continuous, $x_t=x_0+\int_0^tF(x_s)\,ds$ for
$0\le t\le\delta$. Hence, $x$ is continuously differentiable on
$[0,\delta]$, $\cb{\dot x_t}=F(x_t)$ for all $0\le t\le\delta$ and, as
$|F|\le\|c\|_\infty$, $x$ is $\|c\|_\infty$-Lipschitz on $[0,\delta]$.
Extend $x$ to $(T,\infty)$ by setting $\cb{x_t}:=x_T$ for $t>T$. The extended
trajectory is absolutely continuous on $[0,\infty)$, $\dot x_t=0$ for
$t>T$, and it takes values in $[0,1]$ and has the same modulus of
continuity as $x$. Since $0<x_t<1$ for $0<t\le T$,
\begin{equation*}
\cb{\kappa}\;:=\;\min_{\delta/3\le t\le T}\min\{x_t,1-x_t\}\;>\;0\,,
\end{equation*}
and $\min\{x_t,1-x_t\}\ge\kappa$ for all $t\ge\delta/3$.

Let $\cb{\psi}\colon\mathbb R\to[0,\infty)$ be a smooth function whose support
is contained in $(0,1)$ and such that $\int\psi(s)\,ds=1$, let
$\cb{\psi_a(s)}:=a^{-1}\psi(s/a)$, $a>0$, and let $\cb{\chi}\colon[0,\infty)\to[0,1]$
be a smooth function such that $\chi(t)=1$ for $t\le\delta/3$ and
$\chi(t)=0$ for $t\ge2\delta/3$. For $0<a\le\delta/3$, let
\begin{equation*}
\cb{x^a_t}\;:=\;\int_0^a x_{t+s}\,\psi_a(s)\,ds\,,\qquad
\cb{\hat x^a_t}\;:=\;\chi(t)\,x_t\;+\;\{1-\chi(t)\}\,x^a_t\,,
\qquad 0\le t\le T\,.
\end{equation*}
Thus, $\hat x^a$ coincides with $x$ on $[0,\delta/3]$, and with the
mollified trajectory $x^a$ on $[2\delta/3,T]$.

\smallskip\noindent\textit{Step 0: $\hat x^a$ belongs to $\mc A_3$.} The
trajectory $x^a$ takes values in $[0,1]$, and
\begin{equation}
\label{26}
|x^a_t-x_{t+s}|\;\le\;w(x,a)\qquad\text{for all $0\le t\le T$ and
$0\le s\le a$.}
\end{equation}
Moreover, by Fubini's theorem, for $0\le t'<t\le T$,
\begin{equation*}
x^a_t-x^a_{t'}\;=\;\int_0^a\psi_a(s)\int_{t'}^{t}\dot x_{u+s}\,du\,ds
\;=\;\int_{t'}^{t}\Big\{\int_0^a\dot x_{u+s}\,\psi_a(s)\,ds\Big\}\,du\,,
\end{equation*}
and the function between braces is continuous in $u$, because $\dot x$
is integrable on $[0,\infty)$ and $\psi_a$ is uniformly continuous.
Therefore, $x^a\in C^1([0,T])$ and
\begin{equation}
\label{27}
\dot x^a_t\;=\;\int_0^a\dot x_{t+s}\,\psi_a(s)\,ds\,,\qquad 0\le t\le T\,.
\end{equation}
As $x$ is continuously differentiable on $[0,\delta]$ and $\chi\,x$
vanishes on $[2\delta/3,T]$, $\chi\,x\in C^1([0,T])$. Hence,
$\hat x^a\in C^1([0,T])$. On $[0,\delta/3]$, $\hat x^a=x$ follows the
ODE, so that $\hat x^a\in\mc A_1$, and $0<\hat x^a_t<1$ for
$0<t\le\delta/3$ because $x\in\mc A_2$. For $t\ge\delta/3$, $x^a_t$ is an
average of the values $x_{t+s}$, $0\le s\le a$, and $\hat x^a_t$ is a
convex combination of $x_t$ and $x^a_t$. Therefore,
\begin{equation}
\label{28}
\min\{x^a_t,1-x^a_t\}\;\ge\;\kappa\,,\qquad
\min\{\hat x^a_t,1-\hat x^a_t\}\;\ge\;\kappa\,,\qquad
\delta/3\le t\le T\,.
\end{equation}
This proves that $\hat x^a\in\mc A_3$. Finally, $\hat x^a_0=x_0$ and, by
\eqref{26},
$|\hat x^a_t-x_t|=\{1-\chi(t)\}\,|x^a_t-x_t|\le w(x,a)$. Hence, as $x$ is
uniformly continuous, $\hat x^a$ converges to $x$ uniformly as $a\to0$,
and therefore in $D_T$.

\smallskip\noindent\textit{Step 1: Lower bound.} By
Lemma~\ref{s15}, $\mc I_T$ is lower semicontinuous, so that
$\liminf_{a\to0}\mc I_T(\hat x^a)\ge\mc I_T(x)$. It remains to prove that
$\limsup_{a\to0}\mc I_T(\hat x^a)\le\mc I_T(x)$. Since $\hat x^a=x$ on $[0,\delta/3]$ and follows the ODE there, Lemma~\ref{s14}(a) yields
$\mc L(\hat x^a_t,\dot{\hat x}^a_t)=0$ for $0\le t\le\delta/3$. We
estimate separately the integrals of
$\mc L(\hat x^a_t,\dot{\hat x}^a_t)$ over the intervals
$[\delta/3,2\delta/3]$ and $[2\delta/3,T]$.

\smallskip\noindent\textit{Step 2: The interval $[\delta/3,2\delta/3]$.}
Fix $\delta/3\le t\le2\delta/3$. Then $t+s\le\delta$ for all
$0\le s\le a$, so that, by \eqref{27},
$\dot x^a_t=\int_0^aF(x_{t+s})\,\psi_a(s)\,ds$. As $F$ is $2K_0$-Lipschitz
and $x$ is $\|c\|_\infty$-Lipschitz on $[0,\delta]$,
\begin{equation*}
|x^a_t-x_t|\;\le\;\|c\|_\infty\,a\,,\qquad
|\hat x^a_t-x_t|\;\le\;\|c\|_\infty\,a\,,\qquad
\big|\dot x^a_t-F(x_t)\big|\;\le\;2K_0\,\|c\|_\infty\,a\,.
\end{equation*}
On the other hand, since $\dot x_t=F(x_t)$,
$\dot{\hat x}^a_t=\chi(t)\,F(x_t)+\{1-\chi(t)\}\,\dot x^a_t
+\chi'(t)\,(x_t-x^a_t)$, so that
\begin{equation*}
\dot{\hat x}^a_t-F(\hat x^a_t)\;=\;\big\{F(x_t)-F(\hat x^a_t)\big\}
\;+\;\{1-\chi(t)\}\,\big\{\dot x^a_t-F(x_t)\big\}
\;+\;\chi'(t)\,(x_t-x^a_t)\,.
\end{equation*}
Hence, $|\dot{\hat x}^a_t-F(\hat x^a_t)|\le C_\chi\,a$, where
$\cb{C_\chi}:=(4K_0+\|\chi'\|_\infty)\,\|c\|_\infty$. Therefore, by
\eqref{28} and Lemma~\ref{s14}(c),
\begin{equation}
\label{29}
\int_{\delta/3}^{2\delta/3}\mc L(\hat x^a_t,\dot{\hat x}^a_t)\,dt
\;\le\;\frac{\delta\,C_\chi^2}{12\,c_{\min}\,\kappa}\,a^2\,.
\end{equation}

\smallskip\noindent\textit{Step 3: The interval $[2\delta/3,T]$.} On this
interval, $\hat x^a=x^a$. Fix $2\delta/3\le t\le T$. By \eqref{28}
and the definition of $\kappa$, $x^a_t$ and $x_{t+s}$, $0\le s\le a$,
belong to $[\kappa,1-\kappa]$. In particular, by Lemma~\ref{s14}(a)
and (c), $\mc L(x^a_t,\cdot)$ is a finite convex function. Hence, by
\eqref{27}, Jensen's inequality, Lemma~\ref{s20} and
\eqref{26},
\begin{align*}
\mc L(x^a_t,\dot x^a_t)\;&\le\;\int_0^a\mc L(x^a_t,\dot x_{t+s})\,
\psi_a(s)\,ds\\
&\le\;\int_0^a\mc L(x_{t+s},\dot x_{t+s})\,\psi_a(s)\,ds
\;+\;C_\kappa\,w(x,a)\int_0^a\big\{1+|\dot x_{t+s}|\big\}\,\psi_a(s)\,ds\,,
\end{align*}
where $C_\kappa$ is the constant of Lemma~\ref{s20}. Integrate over
$t\in[2\delta/3,T]$ and apply Fubini's theorem. Recall that
$[2\delta/3+s,T+s]\subset[0,T+a]$ for $0\le s\le a$, that $\mc L\ge0$,
and that $\dot x_r=0$ for $r>T$, so that, by \eqref{04} and \eqref{01},
$\mc L(x_r,\dot x_r)=\mc L(x_T,0)\le\|c\|_\infty$ for $r>T$. We obtain
\begin{equation}
\label{30}
\int_{2\delta/3}^T\mc L(\hat x^a_t,\dot{\hat x}^a_t)\,dt\;\le\;
\mc I_T(x)\;+\;\|c\|_\infty\,a
\;+\;C_\kappa\,w(x,a)\,\Big\{T+\int_0^T|\dot x_r|\,dr\Big\}\,.
\end{equation}

\smallskip\noindent\textit{Step 4: Conclusion.} By Step~1,
\eqref{29} and \eqref{30},
\begin{equation*}
\mc I_T(\hat x^a)\;\le\;\mc I_T(x)\;+\;\|c\|_\infty\,a
\;+\;\frac{\delta\,C_\chi^2}{12\,c_{\min}\,\kappa}\,a^2
\;+\;C_\kappa\,w(x,a)\,\Big\{T+\int_0^T|\dot x_r|\,dr\Big\}\,.
\end{equation*}
The constants $C_\chi$ and $C_\kappa$ do not depend on $a$, $\dot x$ is
integrable on $[0,T]$, and $w(x,a)\to0$ as $a\to0$. Hence,
$\limsup_{a\to0}\mc I_T(\hat x^a)\le\mc I_T(x)$, which, together with
Step~1, proves that $\mc I_T(\hat x^a)\to\mc I_T(x)$. To complete the
proof, it remains to set $\cb{x^{(n)}}:=\hat x^{a_n}$ for a sequence
$(a_n : n\ge1)$ in $(0,\delta/3]$ which converges to $0$.

Note, finally, that $\hat x^a_0=x_0$. As the approximations constructed
in the proofs of Lemmata~\ref{s18} and \ref{s19} also preserve the
initial condition, the sequence $x^{(n)}$ can be chosen so that
$x^{(n)}_0=x_0$ for all $n$, in which case
$\mc I_T(x^{(n)}|x_0)\to\mc I_T(x|x_0)$ as well.
\end{proof}

\subsection*{Time-reversal}

The explicit form of the maximiser obtained in Lemma \ref{s13}
yields an explicit formula for $\mc L$ and for the rate function. For
$0<\rho<1$ and $v\in\bb R$, let
\begin{equation*}
\cb{\mc L^{\rm s}(\rho,v)} \,:=\, v\, \operatorname{arcsinh}\frac{v}
{2\sqrt{B(\rho)\,D(\rho)}} \,-\, \sqrt{v^2 + 4\,B(\rho)\,
  D(\rho)} \,+\, B(\rho) \,+\, D(\rho)\,.
\end{equation*}

\begin{corollary}
\label{s22}
For all $0<\rho<1$ and $v\in\bb R$, with $B = B(\rho)$,
$D=D(\rho)$,
\begin{equation}
\label{31}
\mc L(\rho,v) \,=\, v\, \log \frac{v+\sqrt{v^2+4BD}}{2B}
\,-\, \sqrt{v^2+4BD} \,+\, B \,+\, D \,=\, \frac12\,
W'(\rho)\, v \,+\, \mc L^{\rm s}(\rho,v)\,.
\end{equation}
The function $\mc L^{\rm s}(\rho,\cdot)$ is even and convex, and
$\mc L^{\rm s}(\rho,v)\ge \mc L^{\rm s}(\rho,0) = (\sqrt{
  B}-\sqrt{D})^2$. In particular, under the hypotheses of
Lemma~\ref{s13},
\begin{equation}
\label{32}
\mc I_T(x) \,=\, \int_0^T \Big\{\, \dot x_t\, \log\frac{\dot
  x_t+\sqrt{\dot x_t^2+4BD}}{2B} \,-\, \sqrt{\dot x_t^2
  + 4BD} \,+\, B \,+\, D \,\Big\}\, dt\,,
\end{equation}
where $B$, $D$ stand for $B(x_t)$, $D(x_t)$, and
\begin{equation}
\label{33}
\mc I_T(x) \,=\, \frac12\, \big[\, W(x_T) - W(x_0)\,\big] \,+\,
\int_0^T \mc L^{\rm s}(x_t,\dot x_t)\, dt\,.
\end{equation}
\end{corollary}

\begin{proof}
Fix $0<\rho<1$, $v\in\bb R$, and let $p = p(\rho,v)$ be the maximiser
introduced in Step 2 of the proof of Lemma~\ref{s13}. By
\eqref{15},
$Be^p + De^{-p} = a\cosh r = \sqrt{v^2 + a^2} = \sqrt{v^2 + 4BD}$, so that
\begin{equation*}
\mc L(\rho,v) \,=\, p\,v - \mc H(\rho,p) \,=\, p\,v \,-\,
\sqrt{v^2+4BD} \,+\, B \,+\, D\,.
\end{equation*}
The two expressions of $p$ in \eqref{12} yield the two identities
in \eqref{31}. The function $\mc L^{\rm s}(\rho,\cdot)$ is
clearly even,
$\partial_v \mc L^{\rm s}(\rho,v) = \operatorname{arcsinh} \big(v/
2\sqrt{BD}\,\big)$ has the sign of $v$, and
$\partial^2_v\mc L^{\rm s}(\rho,v) = (v^2+4BD)^{-1/2}>0$,
which proves the assertions on $\mc L^{\rm s}$. Formula \eqref{32}
follows from \eqref{05} and \eqref{31}, as $0<x_t<1$ for
$0<t\le T$.

We turn to \eqref{33}. Recall, from the paragraph following
\eqref{06}, that $W$ is continuous on $[0,1]$ and smooth on
$(0,1)$. Fix $0<\epsilon<T$.
As $x$ is continuous and $0<x_t<1$ for $\epsilon\le t\le T$, the set
$x([\epsilon,T])$ is a compact subset of $(0,1)$, on which $W$ is
smooth. Hence, $t\mapsto W(x_t)$ is absolutely continuous on
$[\epsilon,T]$, with derivative $W'(x_t)\,\dot x_t$, and, by
\eqref{31},
\begin{equation*}
\int_\epsilon^T \mc L(x_t,\dot x_t)\, dt \,=\, \frac12\,\big[\,
W(x_T)-W(x_\epsilon)\,\big] \,+\, \int_\epsilon^T \mc L^{\rm
  s}(x_t,\dot x_t)\, dt\,.
\end{equation*}
Let $\epsilon\downarrow 0$. As $\mc L$ and $\mc L^{\rm s}$ are
non-negative, by monotone convergence, the two integrals converge to
the corresponding integrals over $[0,T]$, the first one being equal to
$\mc I_T(x)<\infty$. Since $W$ is continuous on $[0,1]$,
$W(x_\epsilon)\to W(x_0)$, which proves \eqref{33}.
\end{proof}

\noindent\emph{The Euler--Lagrange equation.} Let $x$ be as in
Lemma~\ref{s13}. For a measurable function
$\cb{q}\colon[0,T]\to\bb R$, the function $q_t\,\dot x_t-\mc H(x_t,q_t)$ is
bounded above by $\mc L(x_t,\dot x_t)$, which is integrable. Hence,
the functional
$\widetilde J_{T,q}(x) = \int_0^T \{q_t\,\dot x_t-\mc
H(x_t,q_t)\}\,dt$, introduced in Step 2 of the proof of
Lemma~\ref{s15} for bounded functions $q$, is well defined,
with values in $[-\infty, \mc I_T(x)]$, for every measurable function
$q$. By \eqref{13}, $\widetilde J_{T,p}(x) = \mc
I_T(x)$. Conversely, if $\widetilde J_{T,q}(x) = \mc I_T(x)$, then
$q_t$ maximises $r\mapsto r\,\dot x_t - \mc H(x_t,r)$ for almost all
$t$, so that $q=p$ almost everywhere. Thus, the supremum in the
variational formula of Lemma~\ref{s15}, which is in general
not attained in $C^1([0,T])$, is attained, in the class of measurable
functions, exactly at $p$, and \eqref{11} is the corresponding
Euler--Lagrange equation. Since $\partial_p\mc H(\rho,0) = F(\rho)$,
$p= 0$ almost everywhere if and only if $x$ solves the equation
$\dot x_t = F(x_t)$.

\smallskip\noindent \emph{Integrability of $p$.} Since
$1-e^{q}+q\,e^{q}\ge (1/2)\, q\,e^{q}$ for $q\ge 2$, if there exists
$\delta>0$ such that $\delta\le x_t\le 1-\delta$ for all
$0\le t\le T$, then, by \eqref{14} and since $B(x_t)$,
$D(x_t)\ge c_{\min}\delta$,
\begin{equation*}
\int_0^T |p_t|\, e^{|p_t|}\, dt \,\le\, 2\, e^2\, T \,+\, \frac{2\,
  \mc I_T(x)}{c_{\min}\, \delta}\,\cdot
\end{equation*}
For small $p_t$, the integrand in \eqref{14} is equal to
$(1/2)\,[\,B(x_t)+D(x_t)\,]\, p_t^2 + O(p_t^3)$. This is the
counterpart, for the non-quadratic Hamiltonian $\mc H$, of the formula
$(1/2)\int\chi(\rho)\,|\nabla H|^2$ for the rate function in
\cite[Chapter 10]{kl}.

\smallskip\noindent
\emph{Time reversal.} By \eqref{31}, for $0<\rho<1$ and
$v\in\bb R$,
\begin{equation*}
\mc L(\rho,v) \,-\, \mc L(\rho,-v) \,=\, W'(\rho)\, v\,, \qquad
\mc L^{\rm s}(\rho,v) \,=\, \frac12\, \big[\, \mc L(\rho,v) \,+\,
\mc L(\rho,-v)\,\big]\,.
\end{equation*}
As $\mc L(\rho,-v)\ge 0$, with an equality if and only if
$v=-F(\rho)$, the first identity gives Lemma~\ref{s14}(d) at
once. Assume that $0<x_t<1$ for all $0\le t\le T$, so that $W'(x_t)$
is bounded, and let $\cb{\hat x_t} := x_{T-t}$, which is absolutely
continuous, with $\dot{\hat x}_t = -\,\dot x_{T-t}$. Integrating
\eqref{31} along $x$ and along $\hat x$ yields that
$\mc I_T(\hat x)<\infty$ and
\begin{equation*}
\mc I_T(x) \,-\, \mc I_T(\hat x) \,=\, W(x_T) \,-\, W(x_0)\,,
\end{equation*}
in accordance with the identification of the quasi-potential with
$\ms W$ in Theorem~\ref{s03}.

\smallskip\noindent
\emph{The boundary.} The assumption that $0<x_t<1$ for $t>0$
cannot be removed. Let $x$ be absolutely continuous. At a point of
$\{t : x_t=1\}$ which is not isolated in this set and at which $x$ is
differentiable, $\dot x_t$ is a limit of vanishing difference
quotients. As this set has at most countably many isolated points,
$\dot x_t = 0$ for almost all $t$ in $\{t : x_t=1\}$. On the other
hand, as $B(1)=0$, $\partial_p \mc H(1,q) = -\, D(1)\, e^{-q}
<0$ for all $q\in\bb R$. Hence, \eqref{11} fails on this set if it
has positive measure. For instance, $x\equiv 1$ has
$\mc I_T(x) = T\, \mc L(1,0) = T\, D(1)$, and the supremum
$\mc L(1,0) = \sup_q D(1)\, (1-e^{-q})$ is only approached as
$q\to+\infty$. The same argument applies to $\{t:x_t=0\}$, with
$\mc L(0,0) = B(0)$. In general, if $\mc I_T(x)<\infty$,
\eqref{11} and \eqref{12} hold for almost all $t$ in the open
set $\{t : 0<x_t<1\}$, and
\begin{equation*}
\mc I_T(x) \,=\, \int_{\{t\,:\, 0<x_t<1\}} \mc L(x_t,\dot x_t)\, dt
\,+\, B(0)\, \big|\{t : x_t=0\}\big| \,+\, D(1)\,
\big|\{t : x_t=1\}\big|\,,
\end{equation*}
where $|A|$ stands for the Lebesgue measure of a set
$A\subset[0,T]$.

\section{Replacements}
\label{sec04}

In this section, we estimate the cost of replacing a local function by
a function of the particle density.  The proof is similar to the one
of \cite[Theorem 5.1]{dl25}, but has important differences.  As we
need to replace local functions (and not, as in \cite{dl25}, sums over
the torus of translations of a local function), the proof does not
require a logarithmic Sobolev inequality and a concentration
inequality for the canonical measures \cite[Lemma 5.7 and Proposition
5.8]{dl25}.  This explains why no condition on the reaction rate,
other than $b<d$ (cf.\ Remark~\ref{s02}), is needed.

Fix a probability measure $\nu$ on $\Omega_n$. For $x\in \bb T^d_n$,
$1\le j\le d$, and a density $f$ with respect to $\nu$, let
\begin{equation*}
\begin{gathered}
\cb{I^{x,x+e_j}(f;\nu)} \,:=\, \int \Big[\,
\sqrt{f(T_{x,x+e_j}\eta)} \,-\, \sqrt{f(\eta)}\,\Big]^2 \, d\nu\,,
\quad \cb{I_n(f;\nu )} \,:=\, \sum_{j=1}^d
\sum_{x\in\bb T^d_n} I^{x,x+e_j}(f;\nu)\,.
\end{gathered}
\end{equation*}

The next integration by parts formula only uses the invariance of the
reference measure under the exchange $T_{x,x+e_j}$.

\begin{lemma}
\label{s23}
Fix $x \in \bb T_n^d$ and $1 \le j \le d$.  Let $\nu$ be a probability
measure on $\Omega_n$ invariant under the exchanges $T_{x,x+e_j}$.
Then,
\begin{equation*}
\Big|\int h \, [\eta_x - \eta_{x+e_j}]\, f\; d\nu\,\Big|
\,\le\, \frac{\beta }{2} \, I^{x,x+e_j}(f;\nu)
\,+\, \frac{1}{2\beta} \, \int h^2 \, f \; d\nu
\end{equation*}
for all $\beta>0$, density $f$ with respect to $\nu$, and function
$h\colon \Omega_n \to \bb R$ such that $h(T_{x, x+e_j} \eta) = h(\eta)$
for all $\eta \in \Omega_n$.
\end{lemma}

\begin{proof}
Let $T = T_{x,x+e_j}$. Since $\nu$ and $h$ are invariant under
$T$, while $\eta_x - \eta_{x+e_j}$ changes sign, the change of
variables $\eta\mapsto T\eta$ yields
\begin{equation*}
\int h\, [\eta_x - \eta_{x+e_j}]\, f\, d\nu\,=\, \frac{1}{2}
\int h\, [\eta_x - \eta_{x+e_j}]\, [\, f - f\circ T\,]\, d\nu \,.
\end{equation*}
Write $f - f\circ T$ as $ (\sqrt{f} - \sqrt{f\circ T}\,)\, (\sqrt{f} +
\sqrt{f\circ T}\,)$, bound $|\eta_x - \eta_{x+e_j}|$ by $1$, and apply
the inequality $|uv| \le \beta u^2 + (4\beta)^{-1} v^2$ with
$u = \sqrt{f} - \sqrt{f\circ T}$, $v= h\, (\sqrt{f} + \sqrt{f\circ
T}\,)$. To conclude, observe that, by the same change of variables,
$\int h^2 (\sqrt{f} + \sqrt{f\circ T}\,)^2 d\nu\le 2 \int h^2 (f
+ f\circ T)\, d\nu= 4 \int h^2 f\, d\nu$.
\end{proof}

For $0\le\rho\le 1$ and $x\in\bb T^d_n$, let
$\cb{\bar\eta^\rho_x} := \eta_x - \rho$, and let
$\cb{\bar\eta^n_x} := \eta_x - \rho^n(\eta)$ be the occupation variable
centred at the density of particles of the configuration $\eta$. For
a finite set $A\subset\bb Z^d$ such that ${\rm diam}(A)<n$, regarded as
a subset of $\bb T^d_n$, let
$\cb{\bar\eta^\rho_A} := \prod_{z\in A}\bar\eta^\rho_z$ and
$\cb{\bar\eta^n_A} := \prod_{z\in A}\bar\eta^n_z$. As $\rho^n$ is
invariant under the exchanges, so is $\bar\eta^n_z$ under the exchanges
$T_{x,x+e_j}$ such that $z\notin\{x,x+e_j\}$.

\begin{lemma}
\label{s24}
Let $\nu$ be a probability measure on $\Omega_n$ invariant under the
exchanges $T_{x,x+e_j}$, $x\in\bb T^d_n$, $1\le j\le d$. Fix a
non-empty finite set $A\subset \bb Z^d$ such that
$2\,{\rm diam}(A)\le n$. There exists a
finite constant $C_A$, depending only on $d$ and $A$, such that
\begin{equation*}
\Big|\int \mc G\, \bar\eta^n_A\, f\, d\nu\Big| \,\le\, \alpha\, N\,
g_d(n)\, I_n(f;\nu) \,+\, \frac{C_A}{N}\, \Big(\, \mf c_G \,+\,
\frac{\mf c_G^2}{\alpha}\,\Big)
\end{equation*}
for all $\alpha>0$, densities $f$ with respect to $\nu$, and functions
$\mc G\colon\Omega_n\to\bb R$ invariant under the exchanges and such
that $\Vert\mc G\Vert_\infty\le \mf c_G$.
\end{lemma}

\begin{proof}
Let $i$ be the largest element of $A$ for the lexicographic order,
$\cb{A'} := A\setminus\{i\}$, and $\cb{h_0} := \mc G\, \bar\eta^n_{A'}$, so that
$|h_0|\le \mf c_G$ and $h_0(T_{x,x+e_j}\eta) = h_0(\eta)$ for every
edge $\{x,x+e_j\}$ which does not contain a site of $A'$. As
$\bar\eta^n_i = \sum_x \eta_x\, [\delta_i(x) - N^{-1}]$, by
\eqref{50}, with $\Psi_i$ the translation by $i$ of the flow of
Lemma~\ref{s54},
\begin{equation*}
\int \mc G\, \bar\eta^n_A\, f\, d\nu \,=\, \sum_{j=1}^d \sum_{x\in\bb
T^d_n} \Psi_i(x,x+e_j) \int h_0\, [\eta_x - \eta_{x+e_j}]\, f\,
d\nu\,.
\end{equation*}
There are at most $2d|A|$ edges which contain a site of $A'$ and, by
Lemma~\ref{s54}(b), for each of them,
$|\Psi_i(b)|\le c_d\, {\rm diam}(A)/N$. Their contribution is thus
bounded by $C'_A\, \mf c_G/N$, where
$\cb{C'_A }:= 2d\, |A|\, c_d\, {\rm diam}(A)$. By Lemma~\ref{s23} applied
with $h = \Psi_i(x,x+e_j)\, h_0$, and by Lemma~\ref{s54}(a), for
every $\beta>0$, the contribution of the other edges is bounded by
\begin{equation*}
\frac{\beta}{2}\, I_n(f;\nu) \,+\, \frac{c_d\, g_d(n)\, \mf
c_G^2}{2\beta}\,\cdot
\end{equation*}
To conclude, choose $\beta = 2\alpha N g_d(n)$.
\end{proof}

Fix $0<\rho<1$, and a cylinder function
$\cb{h}\colon\{0,1\}^{\bb Z^d}\to\bb R$. Let $\cb{\Lambda_h}$ be the
support of $h$, that is, the smallest finite set $\Lambda$ such that
$h$ depends only on $(\eta_x : x\in\Lambda)$. The function $h$ is a
polynomial in the variables $\eta_x$, $x\in\Lambda_h$, of degree at
most one in each of them: there exist real numbers $\hat h(A)$,
$A\subset\Lambda_h$, such that
\begin{align*}
h \,=\, \sum_{A\subset\Lambda_h} \hat h(A)\, \eta_A \,,
\end{align*}
where $\cb{\eta_A} := \prod_{x\in A}\eta_x$. For example,
$\hat h(\varnothing) = h (\bs 0)$,
$\hat h(\{x\}) = h (\mf d_x) - h (\bs 0)$, where $\bs 0$ is the
configuration with no particles, and $\mf d_x$ the one with a single
particle at $x\in \Lambda_h$. Since $\eta_x = \bar\eta^\rho_x + \rho$,
$\eta_A = \sum_{B\subset A} \rho^{|A\setminus B|}\,
\bar\eta^\rho_B$, so that
\begin{equation*}
h \,=\, \sum_{B\subset\Lambda_h} \phi_B(\rho)\, \bar\eta^\rho_B\,,
\qquad \cb{\phi_B(\rho)} \,:=\, \sum_{A:\, B\subset A\subset\Lambda_h}
\hat h(A)\, \rho^{|A\setminus B|}\,.
\end{equation*}
Under $\nu^n_\rho$, the variables $\bar\eta^\rho_x$ are independent
with zero mean. Hence,
$E_{\nu^n_\rho}[h] = \phi_\varnothing(\rho) = \sum_A \hat h(A) \,
\rho^{|A|}$. Therefore, if $\mtt p_h \colon [0,1]\to \bb R$ represents
the polynomial given by
$\cb{\mtt p_h (\alpha) := E_{\nu^n_\alpha}[h]}$,
\begin{align}
\label{34}
h(\eta) - \mtt p_h(\rho) \,=\, \sum_{\varnothing\neq B\subset\Lambda_h}
\phi_B(\rho)\, \bar\eta^\rho_B\,.
\end{align}

\begin{proposition}[Super-exponential replacement]
\label{s25}
Let $h\colon\{0,1\}^{\bb Z^d}\to\bb R$ be a cylinder function. For
every $T>0$, $\delta>0$ and bounded measurable function
$\varphi\colon[0,T]\times[0,1]\to\bb R$,
\begin{equation*}
\lim_{n\to\infty} \frac{1}{N}\log\, \sup_{\eta\in\Omega_n} \mb
P^n_\eta\Big[\, \Big|\int_0^T \varphi(t,\rho^n_t)\, \big\{
h(\zeta^n(t)) - \mtt p_h(\rho^n_t)\big\}\, dt\, \Big| > \delta\,\Big]
\,=\, -\infty\,.
\end{equation*}
\end{proposition}

\begin{proof}
Recall that $\Lambda_h$ represents the support of $h$. Assume that
$n> 2\,{\rm diam}(\Lambda_h)$.  By the exponential Chebyshev
inequality, for each fixed $n$, the expression appearing in the
statement of the proposition is bounded above by
\begin{equation*}
-\, \kappa  \, \delta \, +\,
\sup_{\eta\in\Omega_n} \frac{1}{N}\log\,  \mb
E^n_\eta\Big[\, \exp\Big\{ \kappa\, N\, \Big|\int_0^T \varphi(t,\rho^n_t)\, \big\{
h(\zeta^n(t)) - \mtt p_h(\rho^n_t)\big\}\, dt\, \Big| \, \Big\}\,\Big]
\end{equation*}
for all $\kappa>0$. As $E[ e^{|Y|} ] \le 2\, \max_{\pm} E[ e^{\pm
Y}]$, the previous expression is less than or equal to
\begin{equation*}
-\, \kappa  \, \delta \, +\, \frac{1}{N}\log\, 2 \,+\, \max_{\pm}
\sup_{\eta\in\Omega_n} \frac{1}{N}\log\,  \mb
E^n_\eta\Big[\, \exp\Big\{ \pm\, \kappa\, N\, \int_0^T \varphi(t,\rho^n_t)\, \big\{
h(\zeta^n(t)) - \mtt p_h(\rho^n_t)\big\}\, dt\, \Big\}\,\Big]\,.
\end{equation*}

Let $V\colon[0,T]\times\Omega_n\to\bb R$ be given by
$V(t, \eta) = \pm\, \kappa\, N\, \varphi(t,\rho^n(\eta))\, \big\{
h(\eta) - \mtt p_h(\rho^n(\eta)) \big\}$, $V_t := V(t,\cdot)$,
and, for a density $f$ with respect to $\nu^n_{1/2}$, let
\begin{equation*}
\cb{\Gamma'_n(f;\nu^n_{1/2})}\,:=\,\frac12\, \int
\big\{\,\mf L_n \,f-2\,(\,\mf L_n\,\sqrt f\,)\,\sqrt f\,\big\}\,d\nu^n_{1/2}
\end{equation*}
be the integrated carr\'e du champ associated to the generator
$\mf L_n$ introduced in \eqref{03}. We claim that
\begin{equation}
\label{35}
\mb E^n_\eta\Big[\exp\Big\{\int_0^T V(t,\zeta^n(t))\, dt\Big\}\Big]
\,\le\, 2^{N}\, e^{(1/2)  T \Vert c\Vert_\infty  N }\,
\exp \int_0^T \sup_f \Big\{ \int V_t\, f\, d\nu^n_{1/2}
\,-\, \Gamma'_n(f;\nu^n_{1/2}) \Big\} \, dt
\end{equation}
for every $\eta\in\Omega_n$.

To prove \eqref{35}, fix $\eta\in\Omega_n$ and note that
\begin{equation*}
\mb E^n_\eta\Big[\exp\Big\{\int_0^T V(t,\zeta^n(t))\, dt\Big\}\Big]
\,\le\, 2^{N}\,
\mb E^n_{\nu^n_{1/2}} \Big[\exp\Big\{\int_0^T V(t,\zeta^n(t))\, dt\Big\}\Big]
\,.
\end{equation*}
By the Feynman--Kac formula, \cite[Lemma B.1]{jl}, the previous expectation is
bounded by
\begin{align*}
\exp \int_0^T \sup_f \Big\{ \int V_t\, f\, d\nu^n_{1/2}
\,+\, \frac{1}{2}\, \int \mf L^*_n \bs 1 \, f\, d\nu^n_{1/2}
\,-\, \Gamma'_n(f;\nu^n_{1/2}) \Big\} \, dt\,,
\end{align*}
where $\mf L^*_n$ is the adjoint of $\mf L_n$ with
respect to $\nu^n_{1/2}$, and the supremum is carried out with respect
to all densities $f$ with respect to $\nu^n_{1/2}$.

As the measure $\nu^n_{1/2}$ is invariant for the exclusion dynamics,
$\mf L^*_n \bs 1 =  N L^{G,*}_n \bs 1$, where $L^{G,*}_n$ is the
adjoint of $L^G_n$ in $\bb L^2(\nu^n_{1/2})$. To complete the proof of the
claim \eqref{35}, it remains to note that
$L^{G,*}_n\mb 1 = c(T_0\eta) - c(\eta)\le \Vert c\Vert_\infty$.

By \eqref{34} with $\rho=\rho^n(\eta)$,
\begin{equation*}
V(t, \eta) = \pm\, \kappa\, N\,
\sum_{\varnothing\neq B\subset\Lambda_h} \varphi(t,\rho^n(\eta))\,
\phi_B(\rho^n(\eta))\,\bar\eta_B^m\,.
\end{equation*}
Let
$\mc G_B (\eta) = \pm\, \kappa\, N\, \varphi(t,\rho^n(\eta))\,
\phi_B(\rho^n(\eta))$ so that
$\Vert \mc G_B \Vert_\infty \le \kappa\, N\, \Vert
\varphi\Vert_\infty\, C_h$ for some finite constant $C_h$ which
depends only on $h$. By Lemma \ref{s24} with parameter
$\alpha= N/ [2^{|\Lambda_h| +1} \, n^b]$, there exist finite
constants $C_B$, depending only on $B$ and $d$, such that
\begin{equation*}
\int V_t\, f\, d\nu^n_{1/2} \,\le\, \Gamma'_n(f;\nu^n_{1/2})
\,+\,
\sum_{\varnothing\neq B\subset\Lambda_h}
C_B\,  \Big( \kappa\, \Vert \varphi\Vert_\infty\, C_h
\,+\, 2^{|\Lambda_h| +1} \, \kappa^2 \, \Vert \varphi\Vert_\infty^2\,
C_h^2\, n^b\, \Big) \,.
\end{equation*}

Collecting all previous estimates yields that the expression appearing
in the statement of the proposition is less than or equal to
\begin{equation*}
-\kappa\, \delta \,+\, 2\,\log 2\, +\,   T \Vert c\Vert_\infty
\,+\, C_1\, T\, \frac{1}{N}\,
\Big( \kappa \,+\, \kappa^2 \, n^b\, \Big) \,.
\end{equation*}
As $b<d$, letting $N\to\infty$ and then $\kappa\to+\infty$ completes
the proof.
\end{proof}

\section{Proof of Theorem \ref{s01}}
\label{sec05}

In this section, we prove the particle density dynamical large
deviations principle. The proof is similar to the one of the large
deviations principle for the empirical measure of interacting particle
systems \cite[Chapter 10]{kl}.

\subsection*{The upper bound}

We first establish the exponential tightness.

\begin{lemma}
\label{s26}
For every $M>0$, there exists a compact subset
$\mc K_M$ of $D_T$ such that
\begin{equation*}
\sup_{\eta}\mb P^n_\eta[\rho^n\notin\mc K_M]
\le e^{-MN},\qquad n\ge1.
\end{equation*}
\end{lemma}

\begin{proof}
Recall from \eqref{58} the definition of the modulus of continuity
$w(\rho^n, \theta)$.  Flips occur at rate at most
$N\Vert c\Vert_\infty$, and each flip changes $\rho^n$ by
$1/N$. Hence, the number of flips in an interval of length $2\theta$
is stochastically dominated by a Poisson random variable with mean
$2N\Vert c\Vert_\infty\theta$. Moreover, as the Poisson process,
denoted by $\mtt N (t)$, is increasing, if $w(\rho^n,\theta) \ge a$
then $\mtt N( (k+2)\theta) - \mtt N(k\theta) \ge a$ for some
$0\le k\le (T/\theta) +1$.  Thus, by the Chernoff bound on Poisson
distributions, for every $\epsilon>0$ and sufficiently small
$\theta>0$,
\begin{equation*}
\sup_\eta\mb P^n_\eta\big[w(\rho^n,\theta)
>\epsilon\big]\le\left(\frac{T}{\theta}+1\right)
\left(\frac{2e\Vert c\Vert_\infty\theta}{\epsilon}\right)^{\epsilon N}.
\end{equation*}

Let $w'$ denote the modulus of continuity on $D_T$ introduced in
\cite[Section 12]{bil}, defined by
$w'(x,\theta):=\displaystyle\inf_{\pi}\displaystyle\max_{1\le
i\le\nu}w(x;[t_{i-1},t_i]),$ where the infimum is taken over all
partitions $\pi=\{0=t_0<t_1<\cdots<t_\nu=T\}$ satisfying
$\displaystyle\min_{1\le i\le\nu}(t_i-t_{i-1})>\theta$. It satisfies
$w'(x,\theta)\le w(x,2\theta)$ for $\theta<T/2$.

Fix $M>0$.  For each $k\ge1$, the preceding estimate allows us to
choose $\theta_k>0$ and $n_k\ge1$ such that
\begin{equation*}
\sup_\eta\mb P^n_\eta
\big[w'(\rho^n,\theta_k)>1/k\big]
\le e^{-(M+k)N},\qquad n\ge n_k.
\end{equation*}
Since $w'(x,\theta)\to0$ as $\theta\downarrow0$ for every
$x\in D_T$, and $\Omega_n$ is finite for each $n$, we may
decrease $\theta_k$ so that the same bound holds for all
$n\ge1$.

By \cite[Theorem 12.3]{bil}, the closure $\cb{\mc K_M}$ of
$
\big\{x\in D_T: w'(x,\theta_k)\le 1/k\text{ for all }k\ge1\big\}
$
is compact. Therefore, by the union bound,
\begin{equation*}
\begin{aligned}
\sup_\eta\mb P^n_\eta[\rho^n\notin\mc K_M]
&\le \sum_{k\ge1}e^{-(M+k)N}=\frac{e^{-(M+1)N}}{1-e^{-N}}\le e^{-MN},
\end{aligned}
\end{equation*}
where the last inequality follows from $N\ge1$.
This proves the lemma.
\end{proof}

Recall from Lemma \ref{s15} the definition of  functional
$J_{T,p}\colon D_T \to \bb R$.

\begin{lemma}
\label{s27}
Fix $T>0$, $p\in C^1([0,T])$, and a sequence
$(\eta^n:n\geq1)$ with $\eta^n\in\Omega_n$.
Let $\mb Q^n$ be the law of $(\rho_t^n:0\leq t\leq T)$
under $\mb P_{\eta^n}^n$.
Then, for every Borel subset $\mc E$ of $D_T$,
\begin{equation*}
\limsup_{n\to\infty}
\frac{1}{N}\log\mb Q^n(\mc E)
\leq -\inf_{x\in\mc E}J_{T,p}(x).
\end{equation*}
\end{lemma}

\begin{proof}
Fix $p\in C^1([0,T])$. Since
\begin{equation*}
\begin{aligned}
e^{-Np_t\rho^n}
(\partial_t+\mf L_n)e^{Np_t\rho^n}=N\dot p_t\rho^n
+N\left[c^+(e^{p_t}-1)+c^-(e^{-p_t}-1)\right]\,,
\end{aligned}
\end{equation*}
by \cite[Appendix 1]{kl}, the process
\begin{equation*}
\begin{aligned}
\cb{\mc M^{n,p}_t}
:=\exp\Bigg\{N\left[p_t\rho^n_t-p_0\rho^n_0
-\int_0^t\dot p_s\rho^n_s\,ds\right]-N\int_0^t
\left[c^+(\zeta^n(s))(e^{p_s}-1)+c^-(\zeta^n(s))(e^{-p_s}-1)\right]ds
\Bigg\}
\end{aligned}
\end{equation*}
is a positive mean-one martingale under $\mb P^n_\eta$, where $\zeta^n(t)= \xi^n(tN/(n^b\upsilon_d(n)))$.

Fix $\delta>0$, and let $\mc R^n_\delta$ be the event
\begin{equation*}
\begin{aligned}
\left|
\int_0^T
\big[c^+(\zeta^n(t))-B(\rho^n_t)\big]
(e^{p_t}-1)\,dt
\right|+\left|\int_0^T\big[c^-(\zeta^n(t))
-D(\rho^n_t)\big](e^{-p_t}-1)\,dt\right|>\delta.
\end{aligned}
\end{equation*}
By Proposition~\ref{s25},
\begin{equation*}
\limsup_{n\to\infty}\frac{1}{N}\log\sup_\eta\mb P^n_\eta[\mc R^n_\delta]=-\infty.
\end{equation*}
On the complement of $\mc R^n_\delta$,
\begin{equation*}
\mc M^{n,p}_T\geq\exp\left\{N\left[J_{T,p}(\rho^n)-\delta\right]\right\},
\end{equation*}
Hence, for every Borel subset $\mc E$ of $D_T$,
\begin{equation*}
\begin{aligned}
\mb Q^n(\mc E)
\leq {}&
\mb P^n_{\eta^n}[\mc R^n_\delta]+
\exp\left\{-N\left[\inf_{x\in\mc E}J_{T,p}(x)
-\delta\right]\right\}\mb E^n_{\eta^n}[\mc M^{n,p}_T].
\end{aligned}
\end{equation*}
Since $\mb E^n_{\eta^n}[\mc M^{n,p}_T]=1$, the preceding
bound and the superexponential decay of
$\mb P^n_{\eta^n}[\mc R^n_\delta]$ imply that
\begin{equation*}
\limsup_{n\to\infty}
\frac1N\log\mb Q^n(\mc E)\leq-\inf_{x\in\mc E}J_{T,p}(x)+\delta.
\end{equation*}
Letting $\delta\downarrow0$, we obtain
\begin{equation*}
\limsup_{n\to\infty}\frac1N\log\mb Q^n(\mc E)\leq-\inf_{x\in\mc E}J_{T,p}(x).
\end{equation*}
This completes the proof.
\end{proof}

\begin{proof}[Proof of Theorem \ref{s01}: Upper bound]
We first prove the upper bound for compact sets.
Let $\mc K$ be a compact subset of $D_T$, and fix
$\epsilon>0$.

For each $x\in\mc K$ with $x_0=z$, Lemma~\ref{s15} yields
$p\in C^1([0,T])$ such that
\begin{equation*}
J_{T,p}(x)\geq
\min\{\mc I_T(x\mid z),\epsilon^{-1}\}-\epsilon.
\end{equation*}
By the continuity of $J_{T,p}$, there exists an open neighbourhood $\mc U_x$ of $x$ such that
\begin{equation*}
J_{T,p}(y)>
\min\{\mc I_T(x\mid z),\epsilon^{-1}\}-2\epsilon,
\qquad y\in\mc U_x.
\end{equation*}

For $x\in\mc K$ with $x_0\neq z$, let
\begin{equation*}
\cb{\mc U_x}:=\left\{y\in D_T:|y_0-z|>\frac{|x_0-z|}{2}\right\}.
\end{equation*}
This is an open neighbourhood of $x$, and
$\mb Q^n(\mc U_x)=0$ for all sufficiently large $n$.

By compactness, finitely many of these neighbourhoods,
say $\mc U_{x_1},\ldots,\mc U_{x_m}$, cover $\mc K$.
For each $x_i$ with $x_i(0)=z$, applying
Lemma~\ref{s27} to $\mc U_{x_i}$ and using
the choice of $p$ yields
\begin{equation*}
\limsup_{n\to\infty}\frac1N
\log\mb Q^n(\mc U_{x_i})
\leq
-\min\{\mc I_T(x_i\mid z),\epsilon^{-1}\}
+2\epsilon.
\end{equation*}
For each $x_i$ with $x_i(0)\neq z$, we have
$\mb Q^n(\mc U_{x_i})=0$ for all sufficiently large $n$.
Since
$
\mb Q^n(\mc K)
\leq\sum_{i=1}^m\mb Q^n(\mc U_{x_i}),
$
we obtain
\begin{equation*}
\limsup_{n\to\infty}\frac1N\log
\mb Q^n(\mc K)
\leq
-\min\left\{
\inf_{x\in\mc K}\mc I_T(x\mid z),\epsilon^{-1}
\right\}+2\epsilon.
\end{equation*}
Letting $\epsilon\downarrow0$ gives the upper bound
for compact sets.

Now let $\mc K$ be closed. By Lemma~\ref{s26},
for every $M>0$,
\begin{equation*}
\mb Q^n(\mc K)\leq\mb Q^n(\mc K\cap\mc K_M)+e^{-MN},
\end{equation*}
where $\mc K\cap\mc K_M$ is compact. Applying the
compact-set upper bound and then letting $M\to\infty$
yields the upper bound for closed sets, proving the upper bound.
\end{proof}

\subsection*{The lower bound}

Fix $p\in C([0,T])$. Denote by $\mb P^{n,p}_\eta$ the law of the
Markov process obtained by the superposition of the exclusion dynamics
with a Glauber dynamics acting at the origin in which, at time $t$,
particles are created at the origin at rate $N c^+(\eta)\, e^{p_t}$ and
annihilated at rate $N c^-(\eta)\, e^{-p_t}$.

\begin{lemma}
\label{s28}
Fix $p\in C([0,T])$.  For every $z\in[0,1]$, sequence
$(\eta^n : n\ge 1)$, $\eta^n\in\Omega_n$, such that
$\rho^n(\eta^n)\to z$, and  $\delta >0$,
\begin{equation*}
\lim_{n\to\infty} \mb P^{n,p}_{\eta^n} \Big[\,
\sup_{0\le t\le T}|\rho^n_t-x^p_t|\,>\, \delta\, \Big]\,=\, 0\,,
\end{equation*}
where $x^p$ is the solution of the {\rm ODE}
$ \dot x^p_t=\partial_p\mc H(x^p_t,p_t)$, $x^p_0=z$.
\end{lemma}

\begin{proof}
By \cite[Appendix~1]{kl}, the density of $\mb P^{n,p}_\eta$ with
respect to $\mb P^n_\eta$ on $[0,T]$ is
\begin{equation*}
\frac{d\mb P^{n,p}_\eta}{d\mb P^n_\eta}
=\exp\left\{N\int_0^Tp_t\,d\rho^n_t-N\int_0^T\left[c^+(\zeta^n(t))(e^{p_t}-1)+c^-(\zeta^n(t))(e^{-p_t}-1)\right]dt\right\},
\end{equation*}
where $\int_0^T p_t\,d\rho^n_t$ denotes the sum of $p_t(\rho^n_t-\rho^n_{t-})$ over the jump times $t\le T$ of
$\rho^n$.

The square of this density is equal to the density associated with $2p$, multiplied by
\begin{equation*}
\exp\left\{N\int_0^T\left[c^+(\zeta^n(t))(e^{p_t}-1)^2+c^-(\zeta^n(t))(e^{-p_t}-1)^2\right]dt\right\}.
\end{equation*}
Hence, for some finite constant $C_p$ independent of $n$ and $\eta$,
\begin{equation*}
\mb E^n_\eta\left[\left(\frac{d\mb P^{n,p}_\eta}{d\mb P^n_\eta}\right)^2\right]\le e^{C_pN}.
\end{equation*}
By the Cauchy--Schwarz inequality, for every event $\mc E$,
\begin{equation*}
\mb P^{n,p}_\eta[\mc E]\le\mb P^n_\eta[\mc E]^{1/2}e^{C_pN/2}\,.
\end{equation*}
In particular, Proposition
\ref{s25} remains valid with $\mb P^n_\eta$
replaced by $\mb P^{n,p}_\eta$.

Under $\mb P^{n,p}_{\eta^n}$, Dynkin's formula gives
\begin{equation*}
\rho^n_t
=\rho^n_0+\int_0^t\left[c^+(\zeta^n(s))e^{p_s}-c^-(\zeta^n(s))e^{-p_s}\right]ds+\mss M^n_t,
\end{equation*}
where $\mss M^n$ is a martingale whose predictable quadratic variation satisfies
\begin{equation*}
\langle\mss M^n\rangle_T\le\frac{2T\Vert c\Vert_\infty e^{\Vert p\Vert_\infty}}{N}.
\end{equation*}
By Doob's inequality, $\sup_{t\le T}|\mss M^n_t|\to0$ in probability.

By Proposition~\ref{s25}, applied under
$\mb P^{n,p}_{\eta^n}$, the rates $c^+(\zeta^n(s))$ and
$c^-(\zeta^n(s))$ can be replaced by $B(\rho^n_s)$ and
$D(\rho^n_s)$, respectively, in the time integrals above. To
obtain uniform convergence in $t$, first apply the replacement
estimate on a finite time grid and then use the uniform boundedness of
the rates and the continuity of $p$ to extend the estimate to all
$t\in[0,T]$. The resulting replacement error vanishes in probability,
uniformly in $t$.  Consequently,
\begin{equation*}
\rho^n_t
=\rho^n_0+\int_0^t\left[B(\rho^n_s)e^{p_s}
-D(\rho^n_s)e^{-p_s}\right]ds \,+\, \mtt R^n_t\,,
\end{equation*}
where $\sup_{0\le t\le T} |\mtt R^n_t| \to 0$ in probability.

Since $p$ is bounded and
$\partial_p\mc H(\rho,p)=B(\rho)e^p-D(\rho)e^{-p}$ is
uniformly Lipschitz in $\rho$, Gronwall's inequality yields that
$\sup_{0\le t\le T}|\rho^n_t-x^p_t| \to 0$ in probability, where $x^p$
is the solution of the ODE appearing in the statement of the lemma.
\end{proof}

For $\rho\in[0,1]$ and $p\in\bb R$, let
\begin{equation}
\label{36}
\cb{\mf h(p)} \,:=\, p\, e^p - e^p + 1\,, \qquad
\cb{\mc Q(\rho,p)} \,:=\, p\, \partial_p\mc H(\rho,p) - \mc H(\rho,p)
\,=\, B(\rho)\, \mf h(p) + D(\rho)\, \mf h(-p)\,.
\end{equation}

\begin{proof}[Proof of Theorem \ref{s01}: Lower bound]
Fix an open subset $\mc U$ of $D_T$, $x\in\mc U$ such that
$\mc I_T(x|z)<\infty$, and $\epsilon>0$. We prove that
\begin{equation}
\label{37}
\liminf_{n\to\infty} \frac1N \log \mb Q^n(\mc U) \,\ge\, -\,
\mc I_T(x|z) \,-\, \epsilon\,,
\end{equation}
which yields the lower bound.

\smallskip\noindent{\it Step 1: Reduction to a regular trajectory.}
By Proposition~\ref{s17} and since $\mc U$ is open, there exists
$\hat x\in\mc A\cap\mc U$ such that $\hat x_0=z$ and
$\mc I_T(\hat x|z)\le \mc I_T(x|z)+\epsilon$. By definition of
$\mc A$, $\hat x\in C^1([0,T])$, $0<\hat x_t<1$ for $0<t\le T$, and
there exists $\delta>0$ such that $\dot{\hat x}_t = F(\hat x_t)$ for
$0\le t\le\delta$.

\smallskip\noindent{\it Step 2: The control.} Recall from Step 2 of
the proof of Lemma~\ref{s13} that, for $0<\rho<1$,
$p\mapsto\partial_p\mc H(\rho,p)$ is an increasing bijection of
$\bb R$, whose inverse $v\mapsto p(\rho,v)$ is such that
$(\rho,v)\mapsto p(\rho,v)$ is continuous on $(0,1)\times\bb R$. Let
\begin{equation*}
\cb{q_t} \,:=\, 0 \quad\text{for } 0\le t\le\delta\,, \qquad
q_t \,:=\, p\big(\hat x_t,\dot{\hat x}_t\big) \quad\text{for }
\delta\le t\le T\,.
\end{equation*}
As $\partial_p\mc H(\rho,0)=F(\rho)$ and
$\dot{\hat x}_\delta = F(\hat x_\delta)$, the two definitions agree at
$t=\delta$. Since $\hat x\in C^1([0,T])$ and $\hat x_t\in(0,1)$ for
$\delta\le t\le T$, $q$ is continuous, hence bounded, on $[0,T]$. By
construction, $\dot{\hat x}_t = \partial_p\mc H(\hat x_t,q_t)$ for
$0\le t\le T$. Thus, $\hat x$ is the solution of the ODE appearing in
Lemma~\ref{s28}, with $p$ replaced by $q$, and, by the uniqueness
assertion of Lemma~\ref{s13}, $q$ coincides almost everywhere
with the function $p$ of this lemma. Hence, by \eqref{13} and
\eqref{36},
\begin{equation}
\label{38}
\mc I_T(\hat x|z) \,=\, \int_0^T \mc Q(\hat x_t,q_t)\, dt\,.
\end{equation}

\smallskip\noindent{\it Step 3: Change of measure.} Denote by
$\mb P^{n,q}_{\eta^n}$ the measure introduced before
Lemma~\ref{s28}, with $p$ replaced by $q$, and by
$\mb E^{n,q}_{\eta^n}$ the corresponding expectation. By
Lemma~\ref{s28}, $\sup_{0\le t\le T}|\rho^n_t - \hat x_t|\to 0$ in
$\mb P^{n,q}_{\eta^n}$-probability. As $\hat x$ is continuous and
$\mc U$ is an open neighbourhood of $\hat x$ in $D_T$,
\begin{equation}
\label{39}
\lim_{n\to\infty} \mb P^{n,q}_{\eta^n}\big[\, \rho^n\in\mc U\,\big]
\,=\, 1\,.
\end{equation}
Under $\mb P^{n,q}_{\eta^n}$, the process
\begin{equation*}
N\int_0^t q_s\, d\rho^n_s \,-\, N\int_0^t q_s\, \big[\,
c^+(\zeta^n(s))\, e^{q_s} - c^-(\zeta^n(s))\, e^{-q_s}\,\big]\, ds
\end{equation*}
is a mean-zero martingale. Hence, by the formula for the
Radon--Nikodym derivative of $\mb P^{n,q}_{\eta^n}$ with respect to
$\mb P^{n}_{\eta^n}$ given in the proof of Lemma~\ref{s28}, the
relative entropy of $\mb P^{n,q}_{\eta^n}$ with respect to
$\mb P^{n}_{\eta^n}$ is
\begin{equation*}
\frac{1}{N}\, H\big(\mb P^{n,q}_{\eta^n}\big|\mb P^n_{\eta^n}\big)
\,=\, \mb E^{n,q}_{\eta^n}\Big[\int_0^T\big\{\,
c^+(\zeta^n(t))\,\mf h(q_t) + c^-(\zeta^n(t))\,\mf h(-q_t)\,\big\}\,
dt\Big]\,.
\end{equation*}
By Proposition~\ref{s25}, which holds under
$\mb P^{n,q}_{\eta^n}$ by Lemma~\ref{s28}, the rates $c^+(\zeta^n(t))$
and $c^-(\zeta^n(t))$ can be replaced in this time integral by
$B(\rho^n_t)$ and $D(\rho^n_t)$, with an error which vanishes in
probability, and therefore in $L^1$, since $q$ and the rates are
bounded. As $\rho^n$ converges uniformly in probability to $\hat x$
and $B$, $D$ are continuous, by \eqref{36} and \eqref{38},
\begin{equation*}
\lim_{n\to\infty} \frac{1}{N}\, H\big(\mb P^{n,q}_{\eta^n}\big|\mb
P^n_{\eta^n}\big) \,=\, \int_0^T \mc Q(\hat x_t,q_t)\, dt \,=\,
\mc I_T(\hat x|z)\,.
\end{equation*}

\smallskip\noindent{\it Step 4: Conclusion.} By the entropy
inequality, for every event $\mc E$ such that
$\mb P^{n,q}_{\eta^n}[\mc E]>0$,
\begin{equation*}
\log\frac{\mb P^n_{\eta^n}[\mc E]}{\mb P^{n,q}_{\eta^n}[\mc E]}\,\ge\,
-\, \frac{H(\mb P^{n,q}_{\eta^n}|\mb P^n_{\eta^n})+e^{-1}}{\mb
P^{n,q}_{\eta^n}[\mc E]}\,\cdot
\end{equation*}
Apply this inequality to $\mc E = \{\rho^n\in\mc U\}$, and recall that
$\mb Q^n(\mc U) = \mb P^n_{\eta^n}[\rho^n\in\mc U]$. By
\eqref{39} and Step 3,
\begin{equation*}
\liminf_{n\to\infty}\frac{1}{N}\log\mb Q^n(\mc U) \,\ge\, -\,
\mc I_T(\hat x|z) \,\ge\, -\, \mc I_T(x|z) \,-\, \epsilon\,,
\end{equation*}
which is \eqref{37}.
\end{proof}

\section{Proof of Theorem \ref{s03}}
\label{sec06}

In this section, we prove the large deviations principle for the
density of particles under the stationary state. As the macroscopic
dynamics is one-dimensional---the density of particles evolves
according to the ordinary differential equation $\dot\rho = F(\rho)$,
where $F$ is the function introduced in \eqref{01}---the
quasi-potential is explicit, and the rate function can be identified.
It is the potential $W$ introduced
in \eqref{06}, shifted by its minimum, that is, the function
$\ms W$ defined in \eqref{07}. The result holds in every
dimension, for all positive rates.

The proof follows the strategy of \cite[Section 6]{flt}, which adapts
to an infinite-dimensional setting the approach of Freidlin and
Wentzell \cite[Chapter 6]{fw}. The stationary state is represented
through the invariant measure of a discrete-time Markov chain which
records the successive visits of the process to small neighbourhoods
of the stationary points of the macroscopic dynamics, and the
transition probabilities of this chain are estimated by means of the
dynamical large deviations principle.

\subsection*{The quasi-potential}
\label{ss03}

In this subsection, we present the properties of the rate function
$\mc I_T$ needed in the proof of Theorem~\ref{s03}. They replace
the analysis of Sections 3--5 of \cite{flt}. Let
$\cb{\mc B(\delta)} := \cup_{1\le i\le\ell}(r_i-\delta,r_i+\delta)$ for
$\delta>0$, where $r_1<\cdots<r_\ell$, $\ell\ge 1$, are the zeros of $F$
introduced above.

\begin{lemma}
\label{s29}
\leavevmode
\begin{itemize}
\item[(a)] For $z\in[0,1]$ and $x\in D_T$, $\mc I_T(x|z) = 0$ if and
only if $x$ is the solution of $\dot x_t = F(x_t)$, $x_0 = z$. Every
solution of this equation converges, as $t\to\infty$, to one of the
zeros $r_i$. Moreover, if $|x_0 - r_i|\le\beta$, then
$|x_t - r_i|\le\beta\, e^{2K_0t}$ for all $t\ge0$.
\item[(b)] For every $0<\delta<d_0/2$, there exist $T_\delta$,
$c_\delta>0$ such that $\mc I_{T_\delta}(x)\ge c_\delta$ for every
$x\in D_{T_\delta}$ such that $x_t\notin\mc B(\delta)$ for all
$0\le t\le T_\delta$.
\end{itemize}
\end{lemma}

\begin{proof}
(a) The first assertion follows from Lemma~\ref{s14}(a). As
$F(0)>0>F(1)$, the solutions of the equation remain in $[0,1]$. Being
solutions of a one-dimensional autonomous equation, they are monotone,
and therefore converge to a zero of $F$. The last assertion follows
from Gronwall's inequality, since $F(r_i)=0$ and $F$ is
$2K_0$-Lipschitz.

(b) Let $\cb{f_\delta} := \min\{|F(\rho)| : \rho\in[0,1]\setminus\mc
B(\delta)\}>0$ and $\cb{T_\delta} := 2/f_\delta$. Let $x\in D_{T_\delta}$
be a trajectory which does not visit $\mc B(\delta)$ and such that
$\mc I_{T_\delta}(x)<\infty$. Then $x$ is continuous, and it takes
values in a connected component of $[0,1]\setminus\mc B(\delta)$, on
which $F$ has a constant sign. Assume that $F\ge f_\delta$ on this
component, the other case being analogous. By
Lemma~\ref{s14}(a) and Jensen's inequality,
\begin{equation*}
\mc I_{T_\delta}(x) \,\ge\, \int_0^{T_\delta}\psi_*\big(\dot x_t -
F(x_t)\big)\, dt \,\ge\, T_\delta\,
\psi_*\Big(\frac{x_{T_\delta}-x_0}{T_\delta} -
\frac{1}{T_\delta}\int_0^{T_\delta}F(x_t)\, dt\Big)\,.
\end{equation*}
The argument of $\psi_*$ is bounded above by
$1/T_\delta - f_\delta = -f_\delta/2$. As $\psi_*$ is even and
increasing on $[0,\infty)$, $\mc I_{T_\delta}(x)\ge
T_\delta\, \psi_*(f_\delta/2) =: c_\delta>0$.
\end{proof}

For $y\in\bb R$, let $\cb{y^+} := \max\{y,0\}$, $\cb{y^-} := \max\{-y,0\}$, and,
for $s$, $s'\in[0,1]$, let
\begin{equation}
\label{40}
\cb{\ms V(s,s')} \,:=\, \int_s^{s'}\big(W'(y)\big)^+\, dy \;\;\text{if
} s\le s'\,, \qquad \cb{\ms V(s,s')} \,:=\, \int_{s'}^{s}\big(W'(y)\big)^-\,
dy \;\;\text{if } s>s'\,.
\end{equation}
These integrals are finite, since $W'$ has only logarithmic
singularities at $0$ and $1$. Thus, $\ms V(s,s')$ is the total increase
of $W$ along the segment from $s$ to $s'$. The function $\ms V$ is
non-negative and continuous on $[0,1]^2$,
$\ms V(s,s')\ge W(s')-W(s)$,
$\ms V(s,s'') \le \ms V(s,s') + \ms V(s',s'')$, with an equality if
$s'$ lies between $s$ and $s''$, and
\begin{equation}
\label{41}
\ms V(s,s') \,-\, \ms V(s',s) \,=\, W(s') \,-\, W(s)\,.
\end{equation}
Let $\cb{v_{ij}} := \ms V(r_i,r_j)$, $1\le i$, $j\le\ell$.

\begin{lemma}
\label{s30}
\leavevmode
\begin{itemize}
\item[(a)] Let $x\in D_T$ be absolutely continuous. Then,
$\int_{t_1}^{t_2}\mc L(x_t,\dot x_t)\, dt\ge\ms V(x_{t_1},x_{t_2})$
for all $0\le t_1\le t_2\le T$. In particular,
$\mc I_T(x)\ge\ms V(x_0,x_t)$ for all $x\in D_T$, $0\le t\le T$.
\item[(b)] For all $s\neq s'$ in $(0,1)$ and $\epsilon>0$, there exist
$T>0$ and a monotone trajectory $x\in C([0,T])$ such that
$x_0 = s$, $x_T = s'$, and $\mc I_T(x)\le\ms V(s,s')+\epsilon$.
\item[(c)] Let $0<\kappa\le1/2$ and $s$, $s'\in[\kappa,1-\kappa]$. The
trajectory $\cb{x_t} := s + t(s'-s)$, $0\le t\le 1$, satisfies
$\mc I_1(x)\le(|s'-s| + \max_y|F(y)|)^2/(4c_{\min}\kappa)$, where the
maximum is carried over the segment between $s$ and $s'$. In
particular, if $|s-r_i|\le\beta$ and $|s'-r_i|\le\beta$ for some
$1\le i\le\ell$ and $0<\beta\le d_0/2$, then
$\mc I_1(x)\le C_*\beta^2$, where
$\cb{C_*} := 2(1+K_0)^2/(c_{\min}d_0)$.
\end{itemize}
\end{lemma}

\begin{proof}
(a) By time translation, we may assume that $t_1 = 0$ and $t_2 = T$.
We consider the case $\cb{s}:=x_0<\cb{s'}:=x_T$; the case $s>s'$ is analogous. Let
$s = \cb{y_0<y_1<\dots<y_m} = s'$ be the points $s$, $s'$ and the zeros of $F$ in $(s,s')$, so that $W$ is monotone on each interval $[y_{k-1},y_k]$. Fix $k$ such that $W$ is increasing on
$[y_{k-1},y_k]$, $\epsilon'>0$ small, and let
$\cb{[y,y'] }:= [y_{k-1},y_k]\cap[\epsilon',1-\epsilon']$. Let
\begin{equation*}
\cb{t''} := \inf\{t : x_t = y'\}\ \ \ \ \cb{t'} := \sup\{t\le t'' : x_t = y\},
\end{equation*}
so that $y<x_t<y'$ for $t'<t<t''$. As $W$ is continuously differentiable on $[y,y']$, by Lemma~\ref{s14}(d),
\begin{equation*}
\int_{t'}^{t''}\mc L(x_t,\dot x_t)\, dt \,\ge\, \int_{t'}^{t''}W'(x_t)\,
\dot x_t\, dt \,=\, W(y') - W(y)\,.
\end{equation*}
The intervals $(t',t'')$ associated to different indices $k$ are disjoint. From (\ref{04}), $\mc L\ge0$, summing these inequalities
and letting $\epsilon'\to0$ yield
\begin{equation*}
\mc I_T(x)\ge\sum_k[W(y_k)-W(y_{k-1})],
\end{equation*}
where the sum is carried over the indices $k$ for which $W$ is increasing on $[y_{k-1},y_k]$. This sum is equal to $\ms V(s,s')$.

(b)  Again, it suffices to consider $s<s'$.  Let $\cb{y_0<\dots<y_m}$ be as in the proof of (a), and set
\begin{equation*}
\cb{\kappa} := \min\{s,1-s'\},\ \ \ \ 0<\cb{\theta}<\min_{1\le k\le m}(y_k-y_{k-1})/3.
\end{equation*}
We construct a monotone path from $s$ to $s'$ by concatenating the following pieces on each interval $[y_{k-1},y_k]$:
\begin{itemize}
\item If $y_{k-1}$ is a zero of $F$, move linearly from  $y_{k-1}$ to $y_{k-1}+\theta$ in time $1$.
 \item Between the endpoints of the linear pieces, follow $\dot x=F(x)$ if $F>0$, and $\dot x=-F(x)$ if $F<0$.

 \item If $y_k$ is a zero of $F$, move linearly from
$y_k-\theta$ to $y_k$ in time $1$.
\end{itemize}
If an endpoint is not a zero of $F$, the corresponding linear piece is omitted. Since $F$ does not vanish on the compact intervals traversed by the ODE pieces, each such piece takes finite time.
By Lemma~\ref{s14}(a), the pieces satisfying
$\dot x=F(x)$ have zero cost. By
Lemma~\ref{s14}(d), those satisfying
$\dot x=-F(x)$ have cost at most
$W(y_k)-W(y_{k-1})$.
Moreover, by Lemma~\ref{s14}(c) and the Lipschitz continuity of $F$, each linear piece has cost at most $C'_\kappa\theta^2$, where $\cb{C'_\kappa}:=\frac{(1+2K_0)^2}{4c_{\min}\kappa}.$
Consequently, the resulting path, defined on some finite time interval $[0,T]$, satisfies
\begin{equation*}
\mc I_T(x) \le \ms V(s,s')+2mC'_\kappa\theta^2.
\end{equation*}
Choosing $\theta$ sufficiently small proves (b).

(c) The linear trajectory remains in $[\kappa,1-\kappa]$ and has derivative $s'-s$. The first assertion thus follows from
Lemma~\ref{s14}(c).
For the second one, take $\kappa = d_0/2$,
and note that $|s'-s|\le 2\beta$ and that, as $F(r_i) = 0$, $|F(y)|\le2K_0\beta$ on the segment between $s$ and $s'$.
\end{proof}

By Lemma~\ref{s30}(a), (b), and since the constant trajectory
equal to $r_i$ has no cost, for $1\le i\le\ell$ and $0<s<1$,
\begin{equation}
\label{42}
\cb{\ms V(r_i,s)} \,=\, \inf\big\{\mc I_T(x) : T>0\,,\; x\in D_T\,,\;
x_0 = r_i\,,\; x_T = s\big\}\,,
\end{equation}
while, for $s\in\{0,1\}$, the left-hand side is bounded above by the
right-hand side. Thus, $\ms V(r_i,\cdot)$ is the quasi-potential
\cite[(2.11)]{flt} associated to the stationary point $r_i$. By
\eqref{41}, $v_{i,i+1} - v_{i+1,i} = W(r_{i+1}) - W(r_i)$. As $W$ is
monotone on $[r_i,r_{i+1}]$, $v_{i+1,i}=0$ if $W$ is increasing, whereas $v_{i,i+1}=0$ if $W$ is decreasing. Thus, 
the equation $\dot\rho = F(\rho)$ has a heteroclinic orbit from $r_i$
to $r_{i+1}$, or from $r_{i+1}$ to $r_i$, along which the dynamical
rate function vanishes.

\begin{lemma}
\label{s31}
For every $0\le s\le1$,
$\min_{1\le i\le\ell}\{\ms W(r_i)+\ms V(r_i,s)\} = \ms W(s)$.
\end{lemma}

\begin{proof}
By the property of $\ms V$ established after \eqref{40}, we have $\ms V(r_i,s)\geq W(s)-W(r_i)$ for every $1\leq i\leq\ell$. Hence,
\begin{equation*}
\min_{1\le i\le\ell}\{W(r_i)+\ms V(r_i,s)\}\ge W(s).
\end{equation*}
To prove the reverse inequality, first suppose that $s\le r_1$. Since $W$ is decreasing on
$[s,r_1]$, we have $\ms V(r_1,s) = W(s)-W(r_1)$. Similarly, if $s\ge r_\ell$, $\ms V(r_\ell,s) = W(s)-W(r_\ell)$. Finally, suppose that
$r_i\le s\le r_{i+1}$. By the monotonicity of $W$ on $[r_i,r_{i+1}]$, if $W$ is increasing, then  $\ms V(r_i,s) = W(s)-W(r_i)$, whereas if $W$ is decreasing, then $\ms V(r_{i+1},s) =W(s)-W(r_{i+1})$. Thus, in every case,
\begin{equation*}
\min_{1\le i\le\ell}
\{W(r_i)+\ms V(r_i,s)\}\le W(s).
\end{equation*}
Combining the two inequalities with \eqref{07} completes the proof.
\end{proof}

\subsection*{A Markov chain on the boundaries of the wells}
\label{ss04}

Recall that $\cb{d_0} := \min\big\{r_1,\;1-r_\ell,\;r_{i+1}-r_i,\;1\le i<\ell\big\}>0,$
where $r_1<\cdots<r_\ell$, $\ell\ge1$, are the zeros of $F$.
From now on, let $0<\beta_0<\beta_1<d_0/8$, and take $n$ large enough
so that $1/N<\beta_0/4$. Let
\begin{equation*}
\cb{\mc B_i} \,:=\, (r_i-\beta_0\,,\, r_i+\beta_0)\,, \quad
\cb{\mc C_i} \,:=\, \{\rho\in[0,1] : \beta_1\le|\rho-r_i|\le2\beta_1\}\,,
\quad \cb{\mc B} \,:=\, \bigcup_{i=1}^\ell\mc B_i\,, \quad \cb{\mc C}
\,:=\, \bigcup_{i=1}^\ell\mc C_i\,.
\end{equation*}
For $\mc A\subset[0,1]$, let
$\cb{\mc A^n} := \{\eta\in\Omega_n : \rho^n(\eta)\in\mc A\}$ and
$\cb{H_{\mc A}} := \inf\{t\ge0 : \rho^n_t\in\mc A\}$. Since $\rho^n_t$
changes by $\pm1/N$ at each jump, it cannot move from
$\{\rho : |\rho-r_i|<\beta_1\}$ to $\{\rho : |\rho-r_i|>2\beta_1\}$, or
in the reverse direction, without visiting $\mc C_i$. Recall that for all $\delta>0$, $\cb{\mc B(\delta)} := \cup_{1\le i\le\ell}(r_i-\delta,r_i+\delta)$.

\begin{lemma}
\label{s32}
For every $0<\delta<d_0/2$, there exist $T_\delta$, $C_0>0$ and $n_0$ such
that
\begin{equation*}
\sup_{\eta\in\Omega_n}\mb P^n_\eta\big[H_{\mc B(\delta)}>kT_\delta\big]
\,\le\, e^{-kC_0N} \quad\text{for all } n\ge n_0\,,\; k\ge 1\,.
\end{equation*}
In particular,
$\limsup_n N^{-1}\log\sup_\eta\mb E^n_\eta[H_{\mc B(\delta)}]\le0$.
\end{lemma}

\begin{proof}
Let $ T_\delta$ be given by Lemma~\ref{s29}(b), and let
$\cb{\mc D} := \{x\in D_{T_\delta} : x_t\notin\mc B(\delta)\,,\, 0\le t\le T_\delta\}$,
which is closed in $D_{T_\delta}$. For each $n$, choose $\eta^n\in\Omega_n$ maximising
$\mb P^n_\eta[H_{\mc B(\delta)}>T_\delta]$.
Passing to a subsequence, we may assume that $N^{-1}\log\mb P^n_{\eta^n}[H_{\mc B(\delta)}>T_\delta]$
converges to its limit superior and $\rho^n(\eta^n)$ converges to some
$z\in[0,1]$. Since $\{H_{\mc B(\delta)}>T_\delta\}\subset\{\rho^n\in\mc D\}$, the upper bound of
Theorem~\ref{s01} and Lemma~\ref{s29}(b) yield
\begin{equation*}
\limsup_{n\to\infty}\frac{1}{N}\log\sup_{\eta\in\Omega_n}
\mb P^n_\eta[H_{\mc B(\delta)}>T_\delta]\le -c_\delta.
\end{equation*}
Let $\cb{C_0} := c_\delta/2$, we obtain, for all
sufficiently large $n$,
\begin{equation*}
\sup_{\eta\in\Omega_n}\mb P^n_\eta[H_{\mc B(\delta)}>T_\delta]\le e^{-C_0N}.
\end{equation*}
The bound for $k\ge2$ follows from the Markov property.
Finally, the tail-integral formula gives
\begin{equation*}
\sup_{\eta\in\Omega_n}\mb E^n_\eta[H_{\mc B(\delta)}]
\le T_\delta\sum_{k=0}^\infty e^{-kC_0N}
=\frac{T_\delta}{1-e^{-C_0N}},
\end{equation*}
which proves the last assertion.
\end{proof}

Let $\cb{\partial\mc B^n}$ be the set of configurations $\eta\in\mc B^n$
for which there exists a sequence of configurations
$\eta^0,\dots,\eta^k = \eta$ such that $\eta^0\in\mc C^n$, each $\eta^j$ is obtained from
$\eta^{j-1}$ by a jump of the dynamics, and
$\eta^j\notin\mc B^n$ for $j<k$. Let
$\cb{\partial\mc B^n_i} := \partial\mc B^n\cap\mc B^n_i$. Let
\begin{equation*}
\cb{\tau} \,:=\, \inf\big\{t>H_{\mc C} : \rho^n_t\in\mc B\big\}\,,
\end{equation*}
and define recursively $\cb{\tau_1} := \tau$,
$\cb{\tau_{k+1}} := \tau_k + \tau\circ\vartheta_{\tau_k}$, where $\cb{\vartheta_t}$ denotes the time-shift by $t$.
Recall from Section~\ref{ss01} that $\cb{\zeta^n}$ is the Markov chain with generator $\cb{\mf L_n}$ defined in \eqref{03}.
By construction, $\zeta^n(\tau_k)\in\partial\mc B^n$. By the strong Markov property,
$\cb{Z_k} := \zeta^n(\tau_k)$, $k\ge1$, is a Markov chain on $\partial\mc B^n$.

Starting from $\partial\mc B^n_i$, we have
$H_{\mc C} = H_{\mc C_i}$, and $Z_1$ belongs to
$\partial\mc B^n_{i-1}\cup\partial\mc B^n_i\cup\partial\mc B^n_{i+1}$,
with the obvious modifications at the endpoints,
since $\rho^n$ cannot cross $\mc B_{i\pm1}$
without entering it. The chain $Z$ is irreducible. Indeed, every $\eta'\in\partial\mc B^n_j$
can be written as $T_0\xi$ for some
$\xi\notin\mc B^n$ satisfying
$|\rho^n(\xi)-r_j|\le\beta_0+1/N$. Since
$c>0$, the exclusion dynamics connects all configurations with the same number of particles, and since the flips at the origin change
this number by $\pm1$, starting from any configuration in $\partial\mc B^n_i$, with positive probability, the process visits $\mc C^n_i$, then reaches $\xi$ without entering $\mc B^n$, and finally
jumps to $\eta'$, provided $j=i$, or $|j-i| = 1$ and $\rho^n(\xi)$ lies between $r_i$ and $r_j$. Denote by $\cb{\lambda_n}$ the unique
invariant probability measure of the chain $(Z_k : k\ge1)$.

\begin{lemma}
\label{s33}
Fix $1\le i\le\ell$, $j\in\{i-1,i+1\}\cap\{1,\dots,\ell\}$,
$\epsilon>0$, and $0<\beta_1<d_0/8$. There exists
$\beta^*\in(0,\beta_1/2)$ such that, for all $0<\beta_0<\beta^*$,
\begin{equation*}
\liminf_{n\to\infty}\frac{1}{N}\log\inf_{\eta\in\partial\mc B^n_i}\mb
P^n_\eta\big[Z_1\in\partial\mc B^n_j\big] \,\ge\, -v_{ij} -
\epsilon\,.
\end{equation*}
\end{lemma}

\begin{proof}
This is the counterpart of \cite[Lemma 22]{flt}.
We consider the case $j=i+1$; the case $j=i-1$ is analogous.
Let $\cb{\beta^*}:=\min\left\{\frac{\beta_1}{4}, \left(\frac{\epsilon}{2C_*}\right)^{1/2}\right\},$
where $C_*$ is the constant in Lemma~\ref{s30}(c).
Fix $0<\beta_0<\beta^*$.
For each $n$, choose $\eta^n\in\partial\mc B_i^n$
minimising the transition probability in the statement.
Passing to a subsequence along which the limit inferior is attained, we may assume that
$\rho^n(\eta^n)\to s$, with $|s-r_i|\le\beta_0$.
By Lemma~\ref{s30}(b)--(c), there exists a continuous
path $\cb{x}:[0,T]\to(0,1)$ obtained by concatenating a linear
path from $s$ to $r_i$ in time $1$ and a non-decreasing path
from $r_i$ to $r_{i+1}$, such that
\begin{equation*}
\mc I_T(x)\le C_*\beta_0^2+v_{i,i+1}
+\frac{\epsilon}{2}
\le v_{i,i+1}+\epsilon.
\end{equation*}
Choose an open neighbourhood $\mc U$ of $x$ in $D_T$
such that $\sup_{0\le t\le T}|y_t-x_t|<\frac{\beta_0}{2}$, $y\in\mc U.$
We claim that every $y\in\mc U$ reaches $\mc C$
and subsequently enters $\mc B_{i+1}$ before any other
$\mc B_k$.
Indeed, for $t\le1$, $|y_t-r_i|<\frac{3\beta_0}{2}<\beta_1,$
so $H_{\mc C}(y)>1$. Since $x_t\ge r_i$ for $t\ge1$,
the path $y$ cannot reach the left component of $\mc C_i$.
Moreover, as $x$ is continuous and connects $r_i$ to
$r_{i+1}$, there exists $\cb{t_*}\in[1,T]$ such that
$x_{t_*}=r_i+3\beta_1/2$. Thus $y_{t_*}\in\mc C_i$, and
$H_{\mc C}(y)\le t_*$, $y_{H_{\mc C}(y)}\ge r_i+\beta_1.$
By the monotonicity of $x$ on $[1,T]$, for
$t\ge H_{\mc C}(y)$,
\begin{equation*}
\begin{aligned}
y_t&>x_t-\frac{\beta_0}{2}
\ge x_{H_{\mc C}(y)}-\frac{\beta_0}{2}>y_{H_{\mc C}(y)}-\beta_0\ge r_i+\beta_1-\beta_0>r_i+\beta_0.
\end{aligned}
\end{equation*}
On the other hand,
\begin{equation*}
y_t<r_{i+1}+\frac{\beta_0}{2},
\qquad
|y_T-r_{i+1}|<\frac{\beta_0}{2}.
\end{equation*}
Consequently, after hitting $\mc C$, the path $y$
enters $\mc B_{i+1}$ before any other $\mc B_k$.
It follows that
\begin{equation*}
\{\rho^n\in\mc U\}
\subset
\{Z_1\in\partial\mc B^n_{i+1}\},
\qquad \mb P^n_{\eta^n}\text{-a.s.}
\end{equation*}
Finally, since $x$ takes values in $(0,1)$, the lower bound of
Theorem~\ref{s01} yields
\begin{equation*}
\begin{aligned}
&\liminf_{n\to\infty}\frac1N
\log\inf_{\eta\in\partial\mc B_i^n}
\mb P^n_\eta
[Z_1\in\partial\mc B^n_{i+1}]\ge
\liminf_{n\to\infty}\frac1N
\log\mb P^n_{\eta^n}[\rho^n\in\mc U]\ge-\mc I_T(x)
\ge-v_{i,i+1}-\epsilon.
\end{aligned}
\end{equation*}
This completes the proof.
\end{proof}

\begin{lemma}
\label{s34}
Fix $i\neq j$ in $\{1,\dots,\ell\}$ and $\epsilon>0$. There exists
$\beta^*\in(0,d_0/8)$ such that, for all $0<\beta_0<\beta_1<\beta^*$,
\begin{equation*}
\limsup_{n\to\infty}\frac{1}{N}\log\sup_{\eta\in\partial\mc B^n_i}\mb
P^n_\eta\big[Z_1\in\partial\mc B^n_j\big] \,\le\, -v_{ij}+\epsilon\,.
\end{equation*}
\end{lemma}

\begin{proof}
This is the counterpart of \cite[Lemmata 23 and 24]{flt}. By continuity of $\ms V$, there exists $\cb{\beta^*}\in(0,d_0/8)$ such that
$\ms V(s,s')\ge v_{ij}-\epsilon$ whenever $|s-r_i|\le2\beta^*$ and
$|s'-r_j|\le2\beta^*$. Fix $0<\beta_0<\beta_1<\beta^*$. Starting from
$\partial\mc B^n_i$, on the event $\{Z_1\in\partial\mc B^n_j\}$, the process
$\rho^n$ must visit $\mc C_j$ after time
$H_{\mc C}$ and before entering $\mc B$. Hence, by the strong Markov property, for every $T'>0$,
\begin{equation*}
\sup_{\eta\in\partial\mc B^n_i}\mb P^n_\eta\big[Z_1\in\partial\mc
B^n_j\big] \,\le\, \sup_{\xi\in\mc C^n_i}\mb P^n_\xi\big[H_{\mc
C_j}<H_{\mc B}\big] \,\le\, \sup_{\xi\in\Omega_n}\mb
P^n_\xi\big[H_{\mc B}>T'\big] \,+\, \sup_{\xi\in\mc C^n_i}\mb
P^n_\xi\big[H_{\mc C_j}\le T'\big]\,.
\end{equation*}
By Lemma~\ref{s32} with $\delta = \beta_0$, we may choose $T'>0$
sufficiently large so that
\begin{equation*}
\limsup_{n\to\infty}\frac{1}{N}\log\sup_{\xi\in\Omega_n}
\mb P^n_\xi\big[H_{\mc B}>T'\big]
\le -v_{ij}.
\end{equation*}

Let $\cb{\mc D_j}$ be the set of
trajectories $y\in D_{T'}$ such that $y_t\in\mc C_j$ or $y_{t-}\in\mc C_j$ for some $0\le t\le T'$.
This set is closed in $D_{T'}$. For each $n$, choose $\cb{\xi^n}\in\mc C^n_i$ maximising $\mb P^n_\xi[H_{\mc C_j}\le T']$.
Passing to a subsequence along which the logarithmic
probabilities converge to their limit superior,
we may assume that
$\rho^n(\xi^n)\to s$ for some $s\in\mc C_i$.
Since $\{H_{\mc C_j}\le T'\}\subset\{\rho^n\in\mc
D_j\}$, the upper bound of Theorem~\ref{s01} yields
\begin{equation*}
\limsup_{n\to\infty}\frac{1}{N}\log
\sup_{\xi\in\mc C^n_i}
\mb P^n_\xi\big[H_{\mc C_j}\le T'\big]
\le-\inf_{y\in\mc D_j}\mc I_{T'}(y\mid s).
\end{equation*}
Every trajectory $y\in\mc D_j$ with finite cost
$\mc I_{T'}(y\mid s)$ is continuous, starts from $s$,
and visits $\mc C_j$ at some time $t\le T'$.
Hence,  by Lemma~\ref{s30}(a),
\begin{equation*}
\mc I_{T'}(y)\ge\ms V(s,y_t)\ge v_{ij}-\epsilon.
\end{equation*}
Combining the two bounds completes the proof.
\end{proof}

The next result is the one-dimensional version of the lemmata of
Freidlin and Wentzell on the invariant measures of Markov chains
\cite[Chapter 6, Lemmata 3.1 and 3.2]{fw} used in \cite[Lemma
25]{flt}.

\begin{lemma}
\label{s35}
Let $(Y_k : k\ge0)$ be an irreducible Markov chain on a finite set
$\Omega$, with transition probability $P$ and invariant probability
measure $\lambda$. Let $\Omega_1,\dots,\Omega_\ell$ be a partition of
$\Omega$ such that $P(y,\Omega_j) = 0$ for all $y\in\Omega_i$,
$|i-j|\ge2$. Assume that there exist positive numbers
$p_{ij}\le\tilde p_{ij}$, $|i-j| = 1$, such that
$p_{ij}\le P(y,\Omega_j)\le\tilde p_{ij}$ for all $y\in\Omega_i$. Then,
for $1\le i<\ell$,
\begin{equation*}
\frac{p_{i,i+1}}{\tilde p_{i+1,i}} \,\le\,
\frac{\lambda(\Omega_{i+1})}{\lambda(\Omega_i)} \,\le\, \frac{\tilde
p_{i,i+1}}{p_{i+1,i}}\,\cdot
\end{equation*}
\end{lemma}

\begin{proof}
Let $\cb{\mc A} := \Omega_1\cup\dots\cup\Omega_i$. By stationarity, and
since the chain does not jump between non-adjacent sets,
\begin{equation*}
\begin{aligned}
\sum_{y\in\Omega_i}\lambda(y)\, P(y,\Omega_{i+1}) \, & =\,
\sum_{y\in\mc A}\lambda(y)\, P(y,\mc A^c) \\
& =\, \sum_{y\notin\mc A}\lambda(y)\, P(y,\mc A) \,=\,
\sum_{y\in\Omega_{i+1}}\lambda(y)\, P(y,\Omega_i)\,.
\end{aligned}
\end{equation*}
By assumption, the left-hand side lies between
$p_{i,i+1}\, \lambda(\Omega_i)$ and
$\tilde p_{i,i+1}\, \lambda(\Omega_i)$, while the right-hand side lies
between $p_{i+1,i}\, \lambda(\Omega_{i+1})$ and
$\tilde p_{i+1,i}\, \lambda(\Omega_{i+1})$.
\end{proof}

\begin{proposition}
\label{s36}
For every $\epsilon>0$, there exists $\beta^*>0$ such that, for every
$0<\beta_1<\beta^*$, there exists $\beta_0^*\in(0,\beta_1)$ with the
following property. For all $0<\beta_0<\beta_0^*$ and $1\le i\le\ell$,
\begin{equation*}
\begin{gathered}
\liminf_{n\to\infty}\frac{1}{N}\log\lambda_n(\partial\mc B^n_i)
\,\ge\, -\ms W(r_i) - \epsilon\,, \\
\limsup_{n\to\infty}\frac{1}{N}\log\lambda_n(\partial\mc B^n_i)
\,\le\, -\ms W(r_i)+\epsilon\,.
\end{gathered}
\end{equation*}
\end{proposition}

\begin{proof}
This is the counterpart of \cite[Proposition 3]{flt}. Let
$\cb{\epsilon'} := \epsilon/(4\ell)$. By Lemmata~\ref{s33}
and~\ref{s34}, applied with $\epsilon'$ to all pairs $(i,j)$
such that $|i-j| = 1$, there exists $\beta^*$ and, for every
$\beta_1<\beta^*$, there exists $\beta_0^*$ such that, for every
$\beta_0<\beta_0^*$ and $n$ large enough,
$e^{-N(v_{ij}+\epsilon')}\le\mb P^n_\eta[Z_1\in\partial\mc B^n_j]\le
e^{-N(v_{ij}-\epsilon')}$ for all $\eta\in\partial\mc B^n_i$,
$|i-j| = 1$. As the chain $Z$ does not jump between non-adjacent sets
$\partial\mc B^n_i$, by Lemma~\ref{s35} and \eqref{41},
\begin{equation*}
\Big|\, \frac{1}{N}\log\frac{\lambda_n(\partial\mc
B^n_{i+1})}{\lambda_n(\partial\mc B^n_i)} \,+\, W(r_{i+1}) -
W(r_i)\,\Big| \,\le\, 2\epsilon'\,, \qquad 1\le i<\ell\,.
\end{equation*}
Hence,
$|N^{-1}\log[\lambda_n(\partial\mc B^n_i)/\lambda_n(\partial\mc B^n_k)]
+ W(r_i) - W(r_k)|\le2\ell\epsilon'$ for all $i$, $k$. As
$\sum_k\lambda_n(\partial\mc B^n_k) = 1$ and
$\min_kW(r_k) = \min_{[0,1]}W$, the assertion follows.
\end{proof}

\begin{remark}
\label{s37}
In the notation of \cite[Section 2.6]{flt}, as the chain $Z$ jumps
only between adjacent sets, among the trees rooted at $i$ only the one
formed by the edges $(k,k+1)$, $k<i$, and $(k,k-1)$, $k>i$, has
transitions of positive probability. Its weight,
$\sum_{k<i}v_{k,k+1}+\sum_{k>i}v_{k,k-1}$, is equal, by
\eqref{41}, to $W(r_i)$ up to an additive constant. Hence, the
exponents $w_i - w$ of \cite[(2.15)]{flt} are given by $\ms W(r_i)$,
and, by \eqref{42}, the rate function \cite[(2.14)]{flt} is the
function $\min_i\{\ms W(r_i)+\ms V(r_i,\cdot)\}$, which is identified
in Lemma~\ref{s31}.
\end{remark}

\subsection*{Proof of Theorem~\ref{s03}}
\label{ss05}

The proof relies on the following representation of the stationary
state, see \cite[(6.6)]{flt} and \cite[Chapter 6, Section 4]{fw}. Let
$$
\cb{\mf C_n} \,:=\, \int_{\partial\mc
B^n}\mb E^n_\eta[\tau]\, \lambda_n(d\eta)\,.
$$

\begin{lemma}
\label{s38}
For every subset $A$ of $\Omega_n$,
\begin{equation*}
\nu^n_{\rm ss}(A) \,=\, \frac{1}{\mf C_n}\int_{\partial\mc B^n}\mb
E^n_\eta\Big[\int_0^\tau\mb 1\{\zeta^n(s)\in A\}\, ds\Big]\,
\lambda_n(d\eta)\,.
\end{equation*}
\end{lemma}

\begin{proof}
Fix $\eta\in\partial\mc B^n$. For
$\xi\in\partial\mc B^n$, let
\begin{equation*}
\cb{g(\xi)}:=\mb E^n_\xi\Big[\int_0^\tau\mb 1\{\zeta^n(s)\in A\}\,ds\Big],\qquad \cb{X_k}:=\int_{\tau_k}^{\tau_{k+1}}
\mb 1\{\zeta^n(s)\in A\}\,ds.
\end{equation*}
By the strong Markov property, $\mb E^n_\eta[X_k\mid\mc F_{\tau_k}]=g(Z_k)$.
Since the underlying process is a finite-state
irreducible continuous-time Markov chain,
$\tau$ has uniformly bounded second moments
over initial states in $\partial\mc B^n$.
Consequently, $\sum_{k=1}^K\{X_k - g(Z_k)\}$ is a martingale with bounded second moments of its increments. By the strong law of large numbers for
martingales and the ergodic theorem for the chain $Z$,
\begin{equation*}
\frac{1}{K}\int_{\tau_1}^{\tau_{K+1}}\mb 1\{\zeta^n(s)\in A\}\,ds\longrightarrow \int g\,d\lambda_n \qquad\mb P^n_\eta\text{-a.s.}
\end{equation*}
Applying the same argument with  $A = \Omega_n$, yields
\begin{equation*}
\frac{\tau_{K+1}-\tau_1}{K}\longrightarrow\mf C_n>0
\qquad\mb P^n_\eta\text{-a.s.}
\end{equation*}
In particular, $\tau_{K+1}\to\infty$ almost surely.
On the other hand, by the ergodic theorem for the original process,
\begin{equation*}
\frac1t\int_0^t\mb 1\{\zeta^n(s)\in A\}\,ds \longrightarrow\nu^n_{\rm ss}(A) \qquad\mb P^n_\eta\text{-a.s.}
\end{equation*}
Taking $t=\tau_{K+1}$ and letting $K\to\infty$
gives
\begin{equation*}
\nu^n_{\rm ss}(A)=\frac{1}{\mf C_n}\int g\,d\lambda_n,
\end{equation*}
which proves the assertion.
\end{proof}

\begin{lemma}
\label{s39}
We have $\liminf_n N^{-1}\log\mf C_n\ge0$. Moreover, for every
$\epsilon>0$, there exists $\beta^*\in(0,d_0/8)$ such that, for all
$0<\beta_0<\beta_1<\beta^*$,
$\limsup_nN^{-1}\log\sup_{\eta\in\partial\mc B^n}\mb E^n_\eta[\tau]\le
\epsilon$. In particular, $\limsup_n N^{-1}\log\mf C_n\le\epsilon$.
\end{lemma}

\begin{proof}
This is the counterpart of \cite[Lemma 26]{flt}.
Recall that $g_d(n)$ is defined in \eqref{03}.
The total jump rate of $\cb{\zeta^n}$ is bounded by $dN^3g_d(n)\, n^{-b} + N\Vert c\Vert_\infty$.
Since $\partial\mc B^n\subset\mc B^n$, the stopping time $\tau$ is larger than the first
jump time. Hence,
\begin{equation*}
\mf C_n\ge\frac{1}{dN^3g_d(n)\, n^{-b}+N\Vert c\Vert_\infty},
\end{equation*}
which proves the first assertion, since the denominator grows
polynomially in $n$.

By the strong Markov property, $\mb E^n_\eta[\tau]\le\mb E^n_\eta[H_{\mc C}] +\sup_\xi\mb E^n_\xi[H_{\mc B}].$
By Lemma~\ref{s32},  it remains to estimate $\mb E^n_\eta[H_{\mc C}]$ for $\eta\in\partial\mc B^n_i$, in which case $H_{\mc C} = H_{\mc C_i}$.
Choose $\beta^*\in(0,d_0/8)$ such that $13C_*(\beta^*)^2\le\epsilon/3$,
where $C_*$ is the constant in Lemma~\ref{s30}(c), and fix $0<\beta_0<\beta_1<\beta^*$. We claim that
\begin{equation}
\label{43}
\liminf_{n\to\infty}\frac{1}{N}\log\inf\Big\{\mb P^n_\xi\big[H_{\mc
C_i}<3\big] : |\rho^n(\xi)-r_i|\le2\beta_1\Big\} \,\ge\,
-\frac{\epsilon}{3}\,\cdot
\end{equation}
For each $n$, let $\cb{\xi^n}$ attain the infimum. Passing to a subsequence along which the logarithmic
probabilities converge to their limit inferior, we may assume that $\rho^n(\xi^n)\to s$,
where $|s-r_i|\le2\beta_1$. Let $x$ be the concatenation of two linear trajectories from $s$ to $r_i$ and from $r_i$ to $r_i+3\beta_1$, each  in time $1$. By Lemma~\ref{s30}(c), $\mc I_2(x)\le13\, C_*\beta_1^2\le\epsilon/3$. At some time $t<2$, the trajectory $x$ reaches $r_i+3\beta_1/2$. Hence, every trajectory $y$ satisfying $\sup_{0\le t\le2}|y_t-x_t|<\beta_1/2$ visits $\mc C_i$ before time $2$. The lower bound of Theorem~\ref{s01} therefore yields
\eqref{43}, as in the proof of Lemma~\ref{s33}.

Starting from $\partial\mc B^n_i$, the process $\rho^n$ remains in $(r_i-\beta_1,r_i+\beta_1)$ before $H_{\mc C_i}$. Hence, by \eqref{43} and the Markov property, for all sufficiently large $n$ and $k\ge1$,
\begin{equation*}
\mb P^n_\eta[H_{\mc C_i}\ge3k]\le(1-e^{-\epsilon N/2})^k, \qquad \eta\in\partial\mc B^n_i.
\end{equation*}
Consequently,
\begin{equation*}
\mb E^n_\eta[H_{\mc C_i}]\le3\, e^{\epsilon N/2}.
\end{equation*}
Combining this estimate with Lemma~\ref{s32}, we obtain
\begin{equation*}
\limsup_{n\to\infty}\frac{1}{N}\log\sup_{\eta\in\partial\mc B^n} \mb E^n_\eta[\tau]\le\frac{\epsilon}{2} \le\epsilon.
\end{equation*}
Since $\lambda_n$ is a probability measure on $\partial\mc B^n$, the same upper bound holds for $\mf C_n$. This completes the proof.
\end{proof}

\begin{lemma}
\label{s40}
For every $1\le i\le\ell$ and every open subset $\mc O$ of $[0,1]$ containing $r_i$,
\begin{equation}
\label{44}
\liminf_{n\to\infty}\frac{1}{N}\log\nu^n_{\rm ss}\big(\rho^n\in\mc O\big)\ge -\ms W(r_i).
\end{equation}
\end{lemma}

\begin{proof}
Fix $\epsilon>0$. Choose $\beta_1>0$ sufficiently
small so that the estimates of
Proposition~\ref{s36} and
Lemma~\ref{s39} apply, and
$[r_i-2\beta_1,r_i+2\beta_1]\subset\mc O$. Then choose
$\beta_0<\beta_1e^{-2K_0}/2$ sufficiently small so that Proposition~\ref{s36} applies. Starting from $\partial\mc B^n_i$, the process $\rho^n_t$ remains in $\mc O$ for $t<H_{\mc C_i}$, and $H_{\mc C_i}\le\tau$.
Hence, by Lemma~\ref{s38},
\begin{equation*}
\nu^n_{\rm ss}(\rho^n\in\mc O) \,\ge\, \frac{1}{\mf C_n}\,
\lambda_n(\partial\mc B^n_i)\, \inf_{\eta\in\partial\mc B^n_i}\mb
P^n_\eta\big[H_{\mc C_i}\ge1\big]\,.
\end{equation*}
By Proposition~\ref{s36} and Lemma~\ref{s39}, it
remains to show that
\begin{equation*}
\liminf_{n\to\infty}\frac{1}{N}\log
\inf_{\eta\in\partial\mc B^n_i}
\mb P^n_\eta[H_{\mc C_i}\ge1]\ge0.
\end{equation*}
For each $n$, choose $\cb{\eta^n}\in\partial\mc B^n_i$ attaining the infimum. Passing to a subsequence realising the limit inferior, and extracting a further subsequence if necessary, we may assume that $\rho^n(\eta^n)\to s$,
where $|s-r_i|\le\beta_0$. By Lemma~\ref{s29}(a), the solution $x$ of $\dot x = F(x)$,
$x_0 = s$, satisfies $\mc I_1(x|s) = 0$ and $|x_t-r_i|\le\beta_0e^{2K_0}<\beta_1/2$ for $0\le t\le1$. Thus, every trajectory $y$ satisfying $\sup_{0\le t\le1}|y_t-x_t|<\beta_1/2$ remains in $(r_i-\beta_1,r_i+\beta_1)$
and does not visit $\mc C_i$ before time $1$. By the lower bound of Theorem~\ref{s01}, the limit inferior above is at least $-\mc I_1(x\mid s)=0$. Since $\epsilon>0$ is arbitrary,
\eqref{44} follows.
\end{proof}

\begin{proof}[Proof of Theorem~\ref{s03}: the lower bound]
This is the counterpart of \cite[Section 6.1]{flt}.

\smallskip\noindent{\it Step 1.} By Lemma~\ref{s40} and a diagonal
argument, there exists a sequence $\epsilon_n\to0$ such that
\begin{equation*}
\liminf_nN^{-1}\log\nu^n_{\rm ss}(|\rho^n-r_i|<\epsilon_n)\ge
-\ms W(r_i).
\end{equation*}

\smallskip\noindent{\it Step 2.} Fix an open subset $\mc O$ of $[0,1]$,
$s\in\mc O\cap(0,1)$, and $1\le i\le\ell$. We claim that
\begin{equation}
\label{45}
\liminf_{n\to\infty}\frac{1}{N}\log\nu^n_{\rm ss}(\rho^n\in\mc O)
\,\ge\, -\ms W(r_i) - \ms V(r_i,s)\,.
\end{equation}
If $s = r_i$, this is \eqref{44}. Otherwise, fix $\epsilon>0$. By Lemma~\ref{s30}(b), there exist
$T>0$ and a trajectory $x$ from $r_i$ to $s$,
taking values in $(0,1)$, such that
\begin{equation*}
\mc I_T(x)\le\ms V(r_i,s)+\epsilon.
\end{equation*}
 Since $\nu^n_{\rm ss}$ is stationary,
\begin{equation*}
\nu^n_{\rm ss}(\rho^n\in\mc O) \,=\, \int\mb P^n_\eta\big[\rho^n_T\in\mc
O\big]\, \nu^n_{\rm ss}(d\eta) \,\ge\, \nu^n_{\rm
ss}\big(|\rho^n-r_i|<\epsilon_n\big)\, \inf_{\eta :
|\rho^n(\eta)-r_i|<\epsilon_n}\mb P^n_\eta\big[\rho^n_T\in\mc O\big]\,.
\end{equation*}
The set $\{y\in D_T : y_T\in\mc O\}$ is open and contains $x$. Hence,
by Step 1 and the lower bound of Theorem~\ref{s01}, \begin{align*}
\liminf_{n\to\infty}\frac{1}{N}\log
\nu^n_{\rm ss}(\rho^n\in\mc O)
\ge-\ms W(r_i)-\mc I_T(x)
\ge-\ms W(r_i)-\ms V(r_i,s)-\epsilon.
\end{align*}
Letting $\epsilon\downarrow0$ proves
\eqref{45}.

\smallskip\noindent{\it Step 3.} By \eqref{45} and
Lemma~\ref{s31}, for every $s\in\mc O\cap(0,1)$,
\begin{align*}
\liminf_{n\to\infty}\frac{1}{N}\log
\nu^n_{\rm ss}(\rho^n\in\mc O)
\ge
-\min_{1\le i\le\ell}
\{\ms W(r_i)+\ms V(r_i,s)\}=-\ms W(s).
\end{align*}
Since $\ms W$ is continuous and
$\mc O\cap(0,1)$ is dense in $\mc O$,
we conclude that
\begin{equation*}
\liminf_{n\to\infty}\frac{1}{N}\log
\nu^n_{\rm ss}(\rho^n\in\mc O)
\ge-\inf_{s\in\mc O}\ms W(s),
\end{equation*}
which completes the proof.
\end{proof}

\begin{lemma}
\label{s41}
Fix a closed subset $\mc K$ of $[0,1]$, $1\le i\le\ell$ and
$\epsilon>0$. There exists $\beta^*\in(0,d_0/8)$ such that, for all
$0<\beta_0<\beta_1<\beta^*$,
\begin{equation*}
\limsup_{n\to\infty}\frac{1}{N}\log\sup_{\xi\in\mc C^n_i}\mb
P^n_\xi\big[H_{\mc K}<H_{\mc B}\big] \,\le\, -\inf_{s\in\mc K}\ms
V(r_i,s)+\epsilon\,.
\end{equation*}
\end{lemma}

\begin{proof}
This is the counterpart of \cite[Lemmata 27 and 28]{flt}, and the
proof is similar to the one of Lemma~\ref{s34}. We may assume
that $\mc K$ is non-empty. Let $\cb{m_{\mc K}}:=\inf_{s\in\mc K}\ms V(r_i,s).$
By continuity of $\ms V$, choose $\beta^*\in(0,d_0/8)$ such that $\ms V(r_i,s')\le\epsilon$
whenever $|s'-r_i|\le2\beta^*$. By the triangle inequality,
\begin{equation*}
\ms V(s',s)\ge\ms V(r_i,s)-\epsilon\,,
\end{equation*}
for all $s\in[0,1]$ and $|s'-r_i|\le2\beta^*$. Fix $0<\beta_0<\beta_1<\beta^*$. By Lemma~\ref{s32}, we may choose $T'>0$ sufficiently large so that
\begin{equation*}
\limsup_{n\to\infty}\frac{1}{N}\log\sup_{\xi\in\Omega_n}\mb P^n_\xi[H_{\mc B}>T']\le-m_{\mc K}.
\end{equation*}
Since
\begin{equation*}
\{H_{\mc K}<H_{\mc B}\}\subset\{H_{\mc B}>T'\}\cup\{H_{\mc K}\le T'\},
\end{equation*}
it remains to estimate the second probability.
Let $\cb{\mc D_{\mc K}}$ be the set of trajectories $y\in D_{T'}$ such that
$y_t\in\mc K$ or $y_{t-}\in\mc K$ for some $0\le t\le T'$. This set is closed in $D_{T'}$.
Arguing as in the proof of Lemma~\ref{s34}, the dynamical large deviations upper bound gives
\begin{equation*}
\limsup_{n\to\infty}\frac{1}{N}\log\sup_{\xi\in\mc C^n_i}\mb P^n_\xi[H_{\mc K}\le T']\le-\inf_{y\in\mc D_{\mc K}}\mc I_{T'}(y\mid s'),
\end{equation*}
for some $s'\in\mc C_i$. Every trajectory $y\in\mc D_{\mc K}$ with finite cost $\mc I_{T'}(y\mid s')$
is continuous, starts from $s'$, and visits $\mc K$ at some time $t\le T'$.
Hence, by Lemma~\ref{s30}(a),
\begin{equation*}
\mc I_{T'}(y\mid s')\ge\ms V(s',y_t)\ge\ms V(r_i,y_t)-\epsilon\ge m_{\mc K}-\epsilon.
\end{equation*}
Combining the two bounds completes the proof.
\end{proof}

\begin{proof}[Proof of Theorem~\ref{s03}: the upper bound]
This is the counterpart of \cite[Section 6.2]{flt}.

\smallskip\noindent{\it Step 1: Closed sets which do not contain zeros
of $F$.} Let $\cb{\mc K}$ be a closed subset of $[0,1]$ such that
$r_i\notin\mc K$ for all $i$. Fix $\epsilon>0$, choose $\beta_1$ such
that Proposition~\ref{s36}, Lemma~\ref{s39} and
Lemma~\ref{s41} hold for all $i$, and such that
$[r_i-2\beta_1,r_i+2\beta_1]\cap\mc K = \varnothing$ for
$1\le i\le\ell$, and then choose $\beta_0$. By
Lemma~\ref{s38},
\begin{equation*}
\nu^n_{\rm ss}(\rho^n\in\mc K) \,\le\, \frac{1}{\mf
C_n}\sum_{i=1}^\ell\lambda_n(\partial\mc B^n_i)\,
\sup_{\eta\in\partial\mc B^n_i}\mb E^n_\eta\Big[\int_0^\tau\mb
1\{\rho^n_s\in\mc K\}\, ds\Big]\,.
\end{equation*}
Fix $\eta\in\partial\mc B^n_i$. The process $\rho^n$ visits $\mc C_i$
before $\mc K$, so that $H_{\mc C}<H_{\mc K}$, and, on the event
$\{H_{\mc K}<\tau\}$, $\tau = H_{\mc K}+H_{\mc B}\circ\vartheta_{H_{\mc
K}}$. Hence, by the strong Markov property at times $H_{\mc K}$ and
$H_{\mc C}$,
\begin{equation*}
\mb E^n_\eta\Big[\int_0^\tau\mb 1\{\rho^n_s\in\mc K\}\, ds\Big] \,\le\,
\mb P^n_\eta\big[H_{\mc K}<\tau\big]\, \sup_{\xi\in\Omega_n}\mb
E^n_\xi\big[H_{\mc B}\big] \,\le\, \sup_{\xi\in\mc C^n_i}\mb
P^n_\xi\big[H_{\mc K}<H_{\mc B}\big]\, \sup_{\xi\in\Omega_n}\mb
E^n_\xi\big[H_{\mc B}\big]\,.
\end{equation*}
Therefore, by Lemmata~\ref{s39}, \ref{s32},
\ref{s41}, Proposition~\ref{s36} and
Lemma~\ref{s31},
\begin{equation*}
\limsup_{n\to\infty}\frac{1}{N}\log\nu^n_{\rm ss}(\rho^n\in\mc K)
\,\le\, -\min_{1\le i\le\ell}\Big\{\ms W(r_i)+\inf_{s\in\mc K}\ms
V(r_i,s)\Big\} + 2\epsilon \,=\, -\inf_{s\in\mc K}\ms W(s)+2\epsilon\,.
\end{equation*}

\smallskip\noindent{\it Step 2: Neighbourhoods of the zeros of $F$.}
We claim that, for every $1\le i\le\ell$ and $\epsilon>0$,
$\limsup_nN^{-1}\log\nu^n_{\rm ss}(|\rho^n-r_i|<\beta_0)\le-\ms
W(r_i)+2\epsilon$ for all $\beta_0>0$ small enough. Choose $\beta_1$
such that Proposition~\ref{s36} and Lemma~\ref{s39}
hold, and then $\beta_0<\beta^*_0$, where $\beta^*_0$ is given by
Proposition~\ref{s36}. Starting from $\partial\mc B^n_j$,
$j\neq i$, the process $\rho^n$ does not visit $\mc B_i$ before
$H_{\mc C}$, and it does not visit it in the time interval
$[H_{\mc C},\tau)$, by definition of $\tau$. Hence, by
Lemma~\ref{s38},
\begin{equation*}
\nu^n_{\rm ss}(\rho^n\in\mc B_i) \,\le\, \frac{1}{\mf C_n}\,
\lambda_n(\partial\mc B^n_i)\, \sup_{\eta\in\partial\mc B^n_i}\mb
E^n_\eta[\tau]\,,
\end{equation*}
and the claim follows from Proposition~\ref{s36} and
Lemma~\ref{s39}.

\smallskip\noindent{\it Step 3: Conclusion.} Let $\cb{\mc K}$ be a closed
subset of $[0,1]$, $\cb{\mc J} := \{i : r_i\in\mc K\}$, and fix
$\epsilon>0$. By Step 2, there exists $\beta_0>0$ such that the claim
of Step 2 holds for all $i\in\mc J$, and such that
${\rm dist}(r_j,\mc K)>\beta_0$ for $j\notin\mc J$. The set
$\cb{\mc K'} := \mc K\setminus\cup_{i\in\mc J}(r_i-\beta_0,r_i+\beta_0)$ is
closed and contains no zero of $F$. Apply Step 1 to $\mc K'$, with
parameters $\beta_0'<\beta_1'$ which may differ from $\beta_0$. As
$\ms W(r_i)\ge\inf_{\mc K}\ms W$ for $i\in\mc J$, and as
$\mc K'\subset\mc K$, by Steps 1 and 2,
\begin{equation*}
\limsup_{n\to\infty}\frac{1}{N}\log\nu^n_{\rm ss}(\rho^n\in\mc K)
\,\le\, -\inf_{s\in\mc K}\ms W(s) + 2\epsilon\,.
\end{equation*}
Letting $\epsilon\to0$ completes the proof.
\end{proof}

\begin{proof}[Proof of Corollary~\ref{s04}]
The assertion follows from the upper bound of
Theorem~\ref{s03}, applied to the closed set
$\{\rho\in[0,1] : {\rm dist}(\rho,\ms M)\ge\delta\}$, on which the
continuous function $\ms W$ is bounded below by a positive constant.
\end{proof}

\begin{remark}
\label{s42}
In \cite{flt}, the static rate function is expressed in terms of
the costs $v_{ij}$ of the trajectories which connect the stationary
solutions of the hydrodynamic equation, and these costs are not
explicit. In particular, the concentration of the stationary state on
the global minima of the potential is left open there. Here, the
macroscopic dynamics is one-dimensional, the costs $v_{ij}$ are given
by \eqref{40}, and the concentration on the global minima of $W$
follows (Corollary~\ref{s04}).
\end{remark}

\section{Proof of Theorem \ref{s07}}
\label{sec07}

In this section, we prove Theorem~\ref{s07}. The proof combines
Theorem~\ref{s03}, which describes the large deviations of the number
of particles under the stationary state, with the dynamical large
deviations principle for the exclusion process. On the diffusive time
scale, the Glauber dynamics performs $o(N)$ flips and can be neglected
at the large deviations level (Lemma~\ref{s43}), so that the
density profile evolves according to the exclusion dynamics, which
conserves the number of particles.

The second ingredient is the quasi-potential of the exclusion process
at fixed density, which we compute along the lines of
\cite{bdgjl03, bel}. As the exclusion process is reversible with
respect to the canonical measures, this computation is the equilibrium
counterpart of the one in \cite{bel} (cf.\ \cite[Remark 2.8]{bel}): the
quasi-potential is the relative entropy, and the optimal path is the
time-reversal of the solution of the heat equation.

\subsection*{The exclusion process}
\label{ss06}

Recall that $(\xi^n(t) : t\ge0)$ is the Markov chain with generator
$L_n$ introduced in \eqref{00}, and denote by $\cb{\bb P^\xi_\eta}$ its
law when it starts from $\eta$. The measure $\nu^n_{\rm ss}$ is
stationary for $\xi^n$. Denote by $\cb{(\tilde\xi^n(t) : t\ge0)}$ the
symmetric simple exclusion process with generator $n^2L^{\rm ex}_n$,
and by $\cb{\bb P^{\rm ex}_\eta}$ its law when it starts from $\eta$.

We construct both processes on the same probability space. Attach to
each edge $\{x,x+e_j\}$ of $\bb T^d_n$ a Poisson process of rate
$n^2$, and to the origin a Poisson process $\cb{\mc P}$ of rate $ n^b\upsilon_d(n)\Vert c\Vert_\infty$, with independent marks $U_i$
uniformly distributed on $[0,1]$, all these processes being
independent. At each arrival of the Poisson process attached to an edge,
the occupation variables at its endpoints are exchanged, in both
configurations. At the $i$-th arrival time $t_i$ of $\mc P$, the
configuration $\xi^n$ is flipped at the origin if
$U_i\le c(\xi^n(t_i-))/\Vert c\Vert_\infty$, while $\tilde\xi^n$ is
not modified. Denote by $\cb{\bb P^{\rm c}_\eta}$ the law of the pair
$(\xi^n,\tilde\xi^n)$ when both processes start from $\eta$. Its
marginals are $\bb P^\xi_\eta$ and $\bb P^{\rm ex}_\eta$.

\begin{lemma}
\label{s43}
For all $\eta\in\Omega_n$ and $t\ge0$,
$\Vert\pi^n(\xi^n(t)) -\pi^n(\tilde\xi^n(t))\Vert_{\rm TV}\le N^{-1}\mc P([0,t])$, $\bb P^{\rm c}_\eta$-almost surely. In particular, for every $T>0$ and $\epsilon>0$,
\begin{equation*}
\lim_{n\to\infty}\frac{1}{N}\log\sup_{\eta\in\Omega_n}\bb P^{\rm
c}_\eta\Big[\sup_{0\le t\le T}\mss d\big(\pi^n(\xi^n(t)),
\pi^n(\tilde\xi^n(t))\big)>\epsilon\Big] \,=\, -\infty\,.
\end{equation*}
\end{lemma}

\begin{proof}
The set $\cb{\mf D_t}:=\{x:\xi_x^n(t)\neq\tilde\xi_x^n(t)\}$
is empty at time $0$. At the arrival times of the Poisson processes attached to the edges, the set $\mf D_t$ is transformed by a transposition of two sites, so that its cardinality does not change. At the arrival times of $\mc P$, its cardinality changes by at most one. Consequently, $|\mf D_t|\le\mc P([0,t]),$
which yields the first assertion.
The random variable $\mc P([0,T])$ has a Poisson distribution with mean
$\cb{\lambda_n}:=n^b\upsilon_d(n)\Vert c\Vert_\infty T.$
Since $N=n^d$, $\upsilon_d(n)\le1$, and $b<d$, we have
\begin{equation*}
\frac{\lambda_n}{N} \le \Vert c\Vert_\infty T\,n^{b-d}
\longrightarrow0.
\end{equation*}
Hence, for all sufficiently large $n$, $\epsilon N\ge\lambda_n$. By the exponential Chebyshev inequality,
\begin{equation*}
\bb P\big[\mc P([0,T])\ge\epsilon N\big]
\le \left(\frac{e\lambda_n}{\epsilon
N}\right)^{\epsilon N}.
\end{equation*}
Using the first assertion and the bound
$\mss d\le\|\cdot\|_{\rm TV}$, we obtain
\begin{align*}
&\frac{1}{N}\log\sup_{\eta\in\Omega_n}
\bb P^{\rm c}_\eta\left[
\sup_{0\le t\le T}
\mss d\big(\pi^n(\xi^n(t)),
\pi^n(\tilde\xi^n(t))\big)>\epsilon\right]\le
\epsilon\log\left(\frac{e\lambda_n}{\epsilon N}\right)
\longrightarrow-\infty.
\end{align*}
This proves the second assertion.
\end{proof}

We turn to the dynamical large deviations principle of the exclusion
process, cf. \cite[Chap. 10]{kl}. Let $\cb{\chi(r)} := r(1-r)$,
$0\le r\le1$, be the mobility of the exclusion dynamics. For $T>0$,
$H\in C^{1,2}([0,T]\times\bb T^d)$, and a trajectory
$u\in D([0,T],\mc M_{\rm ac})$ with a square-integrable weak space
derivative $\nabla u$, let
\begin{equation}
\label{46}
\cb{J^{\rm ex}_{T,H}(u)} \,:=\, \<u_T,H_T\> - \<u_0,H_0\> -
\int_0^T\<u_t,\partial_tH_t\>\, dt + \int_0^T\<\nabla u_t,\nabla
H_t\>\, dt - \int_0^T\<\chi(u_t),|\nabla H_t|^2\>\, dt\,.
\end{equation}
For $\gamma\in\mc M_{\rm ac}$, let $\cb{I^{\rm ex}_{[0,T]}(u|\gamma)}
:= \sup_HJ^{\rm ex}_{T,H}(u)$ if $u_0 = \gamma$ and $u$ has finite
energy, defined as in \cite[(2.1)]{bel}, and
$\cb{I^{\rm ex}_{[0,T]}(u|\gamma)} := +\infty$ otherwise. For
$0\le s<t\le T$, let
$\cb{I^{\rm ex}_{[s,t]}(u)} := I^{\rm ex}_{[0,t-s]}(\tau_su|u_s)$, where
$\cb{(\tau_su)_r} := u_{s+r}$. Let
\begin{equation*}
\cb{\bb H(\gamma,H)} \,:=\, -\<\nabla\gamma,\nabla H\> +
\<\chi(\gamma),|\nabla H|^2\>\,.
\end{equation*}
If $u$ is smooth and takes values in $(0,1)$ on $[s,t]\times\bb T^d$,
an integration by parts in time yields the variational representation
\begin{equation}
\label{47}
I^{\rm ex}_{[s,t]}(u)\,=\,\sup_{H\in C^{1,2}([s,t]\times\mathbb T^d)}
\int_s^t\left\{\langle\partial_r u_r,H_r\rangle
-\bb H(u_r,H_r)\right\}\,dr\, .
\end{equation}

\begin{theorem}
\label{s44}
Fix $T>0$, $\gamma\in\mc M_{\rm ac}$, and a sequence
$\eta^n\in\Omega_n$ such that $\pi^n(\eta^n)\to\gamma$. The laws of
$(\pi^n(\tilde\xi^n(t)) : 0\le t\le T)$ under $\bb P^{\rm ex}_{\eta^n}$
satisfy a large deviations principle in $D([0,T],\mc M_+)$ with speed
$N$ and rate function $I^{\rm ex}_{[0,T]}(\cdot|\gamma)$, which is
lower semicontinuous and has compact level sets.
\end{theorem}

\begin{proposition}
\label{s45}
The rate function $I^{\mathrm{ex}}_{[0,T]}(\cdot\mid\gamma)$ satisfies the following properties.
\begin{itemize}
\item[(a)] For all $0<S<T$ and $u\in D([0,T],\mc M_+)$,
$I^{\rm ex}_{[0,T]}(u|\gamma) = I^{\rm ex}_{[0,S]}(u|\gamma) +
I^{\rm ex}_{[S,T]}(u)$;
\item[(b)] If $I^{\rm ex}_{[0,T]}(u|\gamma)<\infty$, then $u$ belongs
to $C([0,T],\mc M_{\rm ac})$, and $m(u_t) = m(\gamma)$ for all
$0\le t\le T$;
\item[(c)] $I^{\rm ex}_{[0,T]}(u|\gamma) = 0$ if $u$ is the solution
of the heat equation $\partial_tu = \Delta u$ with initial condition
$\gamma$;
\item[(d)] For every $u$ such that $I^{\rm ex}_{[0,T]}(u|\gamma)<\infty$,
there exists a sequence $(u^j : j\ge1)$ which converges to $u$ in
$D([0,T],\mc M_+)$, such that
$I^{\rm ex}_{[0,T]}(u^j|\gamma)\to I^{\rm ex}_{[0,T]}(u|\gamma)$ and,
for every $j\ge1$ and $0<\delta<T$, $u^j$ is smooth and bounded away
from $0$ and $1$ on $[\delta,T]\times\bb T^d$.
\end{itemize}
\end{proposition}

This is the dynamical large deviations principle of Kipnis, Olla and
Varadhan \cite{kov}, see \cite[Chapter 10]{kl}. For deterministic
initial configurations, and for the properties (a)--(d), we refer to
\cite[Section 4]{bel} and \cite{fgln}, where the exclusion process
evolving on an interval in weak contact with reservoirs is considered.
On the torus there are no boundary terms, and the arguments simplify.
The conservation of the mass in (b) follows from the choice, in
\eqref{46}, of test functions $H$ which depend only on time, and
(c) holds because $J^{\rm ex}_{T,H}(u) = -\int_0^T\<\chi(u_t),|\nabla
H_t|^2\>\, dt\le0$ if $u$ solves the heat equation.

\begin{corollary}
\label{s46}
Fix $T>0$, $\gamma\in\mc M_{\rm ac}$, and a sequence
$\eta^n\in\Omega_n$ such that $\pi^n(\eta^n)\to\gamma$. Then, for
every closed subset $\mc K$ and every open subset $\mc O$ of
$\mc M_+$,
\begin{equation*}
\begin{gathered}
\limsup_{n\to\infty}\frac{1}{N}\log\bb
P^\xi_{\eta^n}\big[\pi^n(\xi^n(T))\in\mc K\big] \,\le\,
-\inf\big\{I^{\rm ex}_{[0,T]}(u|\gamma) : u_T\in\mc K\big\}\,, \\
\liminf_{n\to\infty}\frac{1}{N}\log\bb
P^\xi_{\eta^n}\big[\pi^n(\xi^n(T))\in\mc O\big] \,\ge\,
-\inf\big\{I^{\rm ex}_{[0,T]}(u|\gamma) : u_T\in\mc O\big\}\,.
\end{gathered}
\end{equation*}
\end{corollary}

\begin{proof}
For $\epsilon>0$, define $\cb{\mc K^\epsilon}:=\{\pi\in\mc M_+:\mss d(\pi,\mc K)\le\epsilon\}$
and $\cb{\mc O_\epsilon}:=\{\pi\in\mc M_+:\mss d(\pi,\mc M_+\setminus\mc O)>\epsilon\}.$
Then $\mc K^\epsilon$ is closed and $\mc O_\epsilon$ is open. Under $\bb P^{\rm c}_{\eta^n}$, on the event
$\left\{\mss d\big(\pi^n(\xi^n(T)),\pi^n(\tilde\xi^n(T))\big)\le\epsilon\right\},$
the inclusion $\pi^n(\xi^n(T))\in\mc K$ implies $\pi^n(\tilde\xi^n(T))\in\mc K^\epsilon$, while $\pi^n(\tilde\xi^n(T))\in\mc O_\epsilon$ implies $\pi^n(\xi^n(T))\in\mc O$.
By Lemma~\ref{s43}, the probability that the two empirical measures differ by more than $\epsilon$ at some time in $[0,T]$ is superexponentially small at speed $N$. Moreover, the map $u\mapsto u_T$ is continuous on $D([0,T],\mc M_+)$ equipped with the Skorohod topology. Hence, by Theorem~\ref{s44}, the large deviation upper and lower bounds apply to the endpoint sets $\mc K^\epsilon$ and $\mc O_\epsilon$, respectively.

For the lower bound, observe that
$
\bigcup_{\epsilon>0}\mc O_\epsilon=\mc O.
$
Indeed, every point of the open set $\mc O$ has positive distance from its complement. Consequently, for every path $u$ with $u_T\in\mc O$, there exists $\epsilon>0$ such that  $u_T\in\mc O_\epsilon$. The coupling estimate and the lower bound of Theorem~\ref{s44} therefore yield
\begin{equation*}
\liminf_{n\to\infty}\frac{1}{N}
\log\bb P^\xi_{\eta^n}\big[\pi^n(\xi^n(T))\in\mc O\big]\ge-I^{\rm ex}_{[0,T]}(u|\gamma).
\end{equation*}
Taking the infimum over all such paths $u$ proves the lower bound.

For the upper bound, let $\cb{\psi(\epsilon)}:=\inf\big\{I^{\rm ex}_{[0,T]}(u|\gamma):u_T\in\mc K^\epsilon\big\}.$
The coupling estimate and the upper bound of
Theorem~\ref{s44} imply
\begin{equation*}
\limsup_{n\to\infty}\frac{1}{N}\log\bb P^\xi_{\eta^n}\big[\pi^n(\xi^n(T))\in\mc K\big]
\le -\psi(\epsilon).
\end{equation*}
Since $\mc K^\epsilon$ decreases to $\mc K$ as
$\epsilon\downarrow0$, $\psi(\epsilon)$ is non-decreasing as $\epsilon\downarrow0$. Set
$\cb{q}:=\lim_{\epsilon\downarrow0}\psi(\epsilon).$
If $q=+\infty$, the desired upper bound follows immediately. Otherwise, choose a sequence $\epsilon_j\downarrow0$ and paths $u^j$ such that
$u_T^j\in\mc K^{\epsilon_j}$, $I^{\rm ex}_{[0,T]}(u^j|\gamma)\le\psi(\epsilon_j)+\epsilon_j.$
The paths $u^j$ belong to a common compact level set of $I^{\rm ex}_{[0,T]}(\cdot|\gamma)$. Thus, along a subsequence, $u^j$ converges to some path $u$. Since the endpoint map is continuous and $\mss d(u_T^j,\mc K)\le\epsilon_j$, we have $u_T\in\mc K$. By lower semicontinuity,
\begin{equation*}
I^{\rm ex}_{[0,T]}(u|\gamma)
\le\liminf_{j\to\infty}
I^{\rm ex}_{[0,T]}(u^j|\gamma)
\le q.
\end{equation*}
It follows that
\begin{equation*}
\inf\big\{I^{\rm ex}_{[0,T]}(u|\gamma):
u_T\in\mc K\big\}\le q.
\end{equation*}
Combining this with the upper bound above and letting
$\epsilon\downarrow0$ completes the proof.
\end{proof}

\subsection*{The quasi-potential of the exclusion process at fixed
density}
\label{ss07}

For $0\le m\le1$, let $\cb{\mf b(m)} := -m\log m-(1-m)\log(1-m)$ be
the binary entropy. Recall that $\chi(r)= r(1-r)$, $0\le r\le1$. For a
smooth function $\cb{\gamma}\colon\bb T^d\to(0,1)$, let
\begin{equation*}
\cb{\ms D(\gamma)} \,:=\, \int_{\bb T^d}\frac{|\nabla\gamma(\theta)|^2}
{\chi(\gamma(\theta))}\, d\theta\,.
\end{equation*}

Recall from \eqref{08} the definition of the functional $\ms F_m$.  We
first establish several estimates. We then use these estimates to
bound the action of a trajectory and construct a path whose action is
close to the relative entropy of its endpoint.

\begin{lemma}
\label{s47}
For every $0\le m\le1$, the functional $\ms F_m$ is convex and lower
semicontinuous on $\mc M_+$. Moreover, for $0<m<1$ and
$\gamma\in\mc M_{\rm ac}$ such that $m(\gamma) = m$,
\begin{itemize}
\item[(a)] $0\le\ms F_m(\gamma)\le\mf b(m)\le\log2$;
\item[(b)] $\ms F_m(\gamma)\le[m(1-m)]^{-1}\int(\gamma-m)^2\,
d\theta$;
\item[(c)] if $\gamma$ is smooth and takes values in $(0,1)$, then
$\ms F_m(\gamma)\le\ms D(\gamma)/[16\pi^2m(1-m)]$.
\end{itemize}
\end{lemma}

\begin{proof}
For $\pi\in\mc M_+$, by (\ref{08}), we have
$\ms F_m(\pi) = \sup_G\{\<\pi,G\> - \int\log(1-m+me^{G(\theta)})\,
d\theta\}$. Indeed, $s(\cdot\mid m)$ is the Legendre transform of the logarithmic moment generating function of a Bernoulli random variable with parameter $m$. Since the expression inside the supremum is continuous and affine in $\pi$, the functional $\ms F_m$ is convex and lower semicontinuous.

(a) Since $s(\cdot|m)$ is convex,  for $0\le r\le1$, $s(r|m)\le(1-r)\, s(0|m) + r\, s(1|m) = -(1-r)\log(1-m) - r\log m$. Integrating this inequality and using $m(\gamma)=m$, we obtain
\begin{equation*}
\begin{aligned}
0\le\ms F_m(\gamma)&\le -(1-m)\log(1-m)-m\log m=\mf b(m)\le\log2,
\end{aligned}
\end{equation*}
where the lower bound follows by taking $G\equiv0$ in the variational representation of $\ms F_m$.

(b) By the inequality $\log x\le x-1$, we have
$s(r|m)\le r(r-m)/m + (1-r)(m-r)/(1-m) = (r-m)^2/[m(1-m)]$.  Integrating this inequality yields
\begin{equation*}
\ms F_m(\gamma)
\le \frac{1}{m(1-m)}\int_{\mathbb T^d}(\gamma-m)^2\,d\theta.
\end{equation*}

(c) Since the smallest positive eigenvalue of $-\Delta$ on $\bb T^d$ is $4\pi^2$,
Poincar\'e's inequality gives
\begin{equation*}
\int_{\mathbb T^d}(\gamma-m)^2\,d\theta
\le \frac{1}{4\pi^2} \int_{\mathbb T^d}|\nabla\gamma|^2\,d\theta.
\end{equation*}
Moreover, since $\chi(r)=r(1-r)\le1/4$ for $r\in(0,1)$, the definition of $\ms D$ yields
$\int_{\mathbb T^d}|\nabla\gamma|^2\,d\theta\le \frac14\ms D(\gamma).$
Consequently,
\begin{equation*}
\int_{\mathbb T^d}(\gamma-m)^2\,d\theta
\le \frac{\ms D(\gamma)}{16\pi^2}.
\end{equation*}
Combining this estimate with (b) proves (c).
\end{proof}

The next lemma states that a trajectory which runs for a long time
pays, up to a small error, the relative entropy of its final profile.
It relies on the free energy and the entropy dissipation inequalities.

\begin{lemma}
\label{s48}
Fix $0<m<1$, $T>0$, $\gamma\in\mc M_{\rm ac}$ such that
$m(\gamma) = m$, and a path $u$ such that
$I := I^{\rm ex}_{[0,T]}(u|\gamma)<\infty$. Then,
\begin{equation*}
\ms F_m(u_T) \,\le\, I \,+\, \frac{2\log2 + 4I}{16\pi^2\, m(1-m)\,
T}\,\cdot
\end{equation*}
\end{lemma}

\begin{proof}
We first assume that, for some $\delta\in(0,T)$, the path $u$ is smooth and bounded away from $0$ and $1$ on $[\delta,T]\times\mathbb T^d$.
By Proposition~\ref{s45}(b), $m(u_t) = m$ for all $t\in[\delta,T]$. Let
\begin{equation*}
\cb{\Phi_t} \,:=\, \log\frac{u_t}{1-u_t} - \log\frac{m}{1-m}\,, \qquad
\delta\le t\le T\,.
\end{equation*}
Then $\Phi$ is smooth on $[\delta,T]\times\mathbb T^d$. Since
$\partial_rs(r|m) = \log[r/(1-r)] - \log[m/(1-m)]$ and
$\nabla\Phi_t = \nabla u_t/\chi(u_t)$, we have
\begin{equation*}
\<\partial_tu_t,\Phi_t\> \,=\, \frac{d}{dt}\, \ms F_m(u_t)\,, \qquad
\<\nabla u_t,\nabla\Phi_t\> \,=\, \<\chi(u_t),|\nabla\Phi_t|^2\>
\,=\, \ms D(u_t)\,.
\end{equation*}
Consequently,
\begin{equation*}
\bb H(u_t,\lambda\Phi_t)=(\lambda^2-\lambda)\ms D(u_t), \qquad \lambda\in\bb R.
\end{equation*}
By Proposition~\ref{s45}(a) and \eqref{47} with $H = \lambda\Phi$, for all
$\delta\le s<t\le T$,
\begin{equation}
\label{48}
I \,\ge\, I^{\rm ex}_{[s,t]}(u) \,\ge\, \lambda\, \big\{\ms F_m(u_t) -
\ms F_m(u_s)\big\} \,+\, \lambda(1-\lambda)\int_s^t\ms D(u_r)\, dr\,.
\end{equation}
Taking $\lambda = 1/2$, $s = \delta$, $t = T$ in
\eqref{48}, and using Lemma~\ref{s47}(a), we obtain
\begin{equation*}
\int_\delta^T\ms D(u_r)\,dr
\le 4I+2\ms F_m(u_\delta)
\le 4I+2\log2.
\end{equation*}
Hence, there exists $s\in[\delta,T]$ such that
$\ms D(u_s)\le(4I+2\log2)/(T-\delta)$. Taking $\lambda=1$ in \eqref{48} yields the free energy inequality
$\ms F_m(u_T)\le\ms F_m(u_s) + I$. Since $u_s$ is smooth and takes values in $(0,1)$,
Lemma~\ref{s47}(c) gives
\begin{equation*}
\ms F_m(u_s)
\le\frac{\ms D(u_s)}{16\pi^2m(1-m)}.
\end{equation*}
Combining the preceding estimates, we obtain
\begin{equation*}
\ms F_m(u_T)\le I+\frac{2\log2+4I}{16\pi^2m(1-m)(T-\delta)}.
\end{equation*}

We now consider a general path $u$ with
$I^{\rm ex}_{[0,T]}(u|\gamma)<\infty$. By
Proposition~\ref{s45}(d), there exists a sequence $(u^j)_{j\ge1}$ converging to $u$ in
$D([0,T],\mc M_+)$ such that
$I^{\rm ex}_{[0,T]}(u^j|\gamma)\longrightarrow I^{\rm ex}_{[0,T]}(u|\gamma),$
and, for every $j\ge1$ and every $\delta\in(0,T)$, $u^j$ is smooth and bounded away from $0$ and $1$ on $[\delta,T]\times\mathbb T^d$.
Applying the preceding estimate to $u^j$, with
$\cb{I_j}:=I^{\rm ex}_{[0,T]}(u^j|\gamma)$, gives
\begin{equation*}
\ms F_m(u_T^j)
\le I_j+\frac{2\log2+4I_j}{16\pi^2m(1-m)(T-\delta)}.
\end{equation*}
Since this holds for every $\delta\in(0,T)$, letting $\delta\downarrow0$ yields
\begin{equation*}
\ms F_m(u_T^j)
\le I_j+
\frac{2\log2+4I_j}
{16\pi^2m(1-m)T}.
\end{equation*}
Finally, since $u^j\to u$ in the Skorohod topology and $u$ is continuous by Proposition~\ref{s45}(b),
we have $u_T^j\to u_T$. By the lower semicontinuity of $\ms F_m$ and the convergence $I_j\to I$, we conclude that
\begin{equation*}
\ms F_m(u_T)
\le \liminf_{j\to\infty}\ms F_m(u_T^j)
\le I+\frac{2\log2+4I}{16\pi^2m(1-m)T}.
\end{equation*}
This completes the proof.
\end{proof}

The next lemma provides, conversely, a trajectory which connects any
profile with mass $m$ to a given smooth profile at a cost close to its
relative entropy.

\begin{lemma}
\label{s49}
Fix $0<m<1$, $\epsilon>0$, $\delta_0>0$, and a smooth function $\cb{\gamma}\colon\bb T^d\to[\delta_0,1-\delta_0]$ such that $m(\gamma) = m$. There exists $T>0$ such that, for every $\gamma_0\in\mc M_{\rm ac}$ with $m(\gamma_0) = m$, there exists a path $u\in C([0,T],\mc M_{\rm ac})$ such that $u_0 = \gamma_0$,
$u_T = \gamma$, and $I^{\rm ex}_{[0,T]}(u|\gamma_0)\le\ms F_m(\gamma)+\epsilon$.
\end{lemma}

\begin{proof}
Let $(P_t:t\ge0)$ be the semigroup generated by the Laplacian on $\mathbb T^d$. For $f\in\bb L^2(\mathbb T^d)$, expanding $f$ in Fourier series and applying the Cauchy--Schwarz
inequality, we obtain, for every $t>0$,
\begin{equation*}
\|P_tf-m(f)\|_\infty+\|\nabla P_tf\|_\infty
\le \widehat{\kappa}_d(t)\|f\|_2,
\end{equation*}
where
$\cb{\widehat{\kappa}_d(t)^2}:=\sum_{k\in\bb Z^d\setminus\{0\}}(1+2\pi|k|)^2e^{-8\pi^2|k|^2t},$
and $\widehat{\kappa}_d(t)\to0$ as $t\to\infty$.
Set
\begin{equation*}
\cb{c_m}:=\min\left\{\chi(r):
\frac m2\le r\le\frac{1+m}{2}\right\}>0.
\end{equation*}
Choose
$0<\kappa\le\frac{\min\{m,1-m\}}2$ such that $\kappa^2\le\epsilon c_m.$
Let $T_1>0$ be such that $\widehat{\kappa}_d(T_1)\le\kappa$, and
set $\cb{T}:=2T_1+1$.
Fix $\gamma_0\in\mc M_{\rm ac}$ with $m(\gamma_0)=m$.
Define
$\cb{\varphi_1}:=P_{T_1}\gamma_0,\ \cb{\varphi_2}:=P_{T_1}\gamma,$
and consider the path
\begin{equation*}
\cb{u_t}:=
\begin{cases}
P_t\gamma_0,
&0\le t\le T_1,\\[1mm]
(T_1+1-t)\varphi_1+(t-T_1)\varphi_2,
&T_1\le t\le T_1+1,\\[1mm]
P_{T-t}\gamma,
&T_1+1\le t\le T.
\end{cases}
\end{equation*}
Then $u\in C([0,T],\mc M_{\rm ac})$, $u_0=\gamma_0$,
and $u_T=\gamma$. By Proposition~\ref{s45}(a), the action
is additive over the three time intervals. We estimate the
action of each piece separately.

\smallskip
\noindent\textit{First piece.}
On $[0,T_1]$, the path $u_t=P_t\gamma_0$ solves the heat
equation with initial condition $\gamma_0$. Therefore, by
Proposition~\ref{s45}(c),
$
I^{\rm ex}_{[0,T_1]}(u|\gamma_0)=0.
$

\smallskip
\noindent\textit{Second piece.}
The functions $\varphi_1$ and $\varphi_2$ are smooth and have
mass $m$. Since $\|\gamma_0\|_2,\|\gamma\|_2\le1$, the
definition of $\widehat{\kappa}_d$ gives
\begin{equation*}
\|\varphi_i-m\|_\infty+
\|\nabla\varphi_i\|_\infty\le\kappa,
\qquad i=1,2.
\end{equation*}
Write
$
\cb{w_r}:=u_{T_1+r}
=(1-r)\varphi_1+r\varphi_2,
\ 0\le r\le1.
$
Since $\kappa\le\min\{m,1-m\}/2$, we have
\begin{equation*}
m-\kappa\le w_r\le m+\kappa,
\ \
\chi(w_r)\ge c_m,\ \ \text{and}\ \
\|\nabla w_r\|_2\le\kappa.
\end{equation*}
Let $H\in C^{1,2}([0,1]\times\mathbb T^d)$. Since
$\varphi_2-\varphi_1$ has mean zero, the Cauchy--Schwarz and
Poincar\'e inequalities yield
\begin{align*}
\langle\partial_rw_r,H_r\rangle
&=\langle\varphi_2-\varphi_1,
H_r-m(H_r)\rangle\\
&\le
\|\varphi_2-\varphi_1\|_2
\|H_r-m(H_r)\|_2\\
&\le
\frac{1}{2\pi}
\|\varphi_2-\varphi_1\|_2
\|\nabla H_r\|_2\le
\frac{\kappa}{\pi}\|\nabla H_r\|_2\le \kappa\|\nabla H_r\|_2.
\end{align*}
Here we used $\|\varphi_2-\varphi_1\|_2\le2\kappa$ and $\pi>1$.
Moreover, by the definition of the Hamiltonian,
\begin{equation*}
-\bb H(w_r,H_r)
\le\|\nabla w_r\|_2\|\nabla H_r\|_2-c_m\|\nabla H_r\|_2^2.
\end{equation*}
Consequently,
\begin{align*}
\langle\partial_rw_r,H_r\rangle
-\bb H(w_r,H_r)
&\le
2\kappa\|\nabla H_r\|_2
-c_m\|\nabla H_r\|_2^2\le
\sup_{y\ge0}\{2\kappa y-c_my^2\}=\frac{\kappa^2}{c_m}
\le\epsilon.
\end{align*}
Since $H$ is arbitrary, the variational representation
\eqref{47} implies
$
I^{\rm ex}_{[T_1,T_1+1]}(u)\le\epsilon.
$

\smallskip
\noindent\textit{Third piece.}
Let $\cb{v_s}:=P_s\gamma$, $s\ge0$. Since $\gamma$ takes values
in $[\delta_0,1-\delta_0]$, the same is true of $v_s$.
The third piece of $u$ is the time-reversed heat flow
$r\mapsto v_{T_1-r}$, $0\le r\le T_1$.
For any smooth function $w$ taking values in
$[\delta_0,1-\delta_0]$ and any smooth test function $H$,
integration by parts gives
\begin{equation*}
\begin{aligned}
\langle-\Delta w,H\rangle-\bb H(w,H)
&=\langle2\nabla w,\nabla H\rangle
-\langle\chi(w),|\nabla H|^2\rangle\le\int_{\mathbb T^d}
\frac{|\nabla w|^2}{\chi(w)}\,d\theta=\ms D(w),
\end{aligned}
\end{equation*}
where we used
$2a\cdot b-\chi|b|^2\le\frac{|a|^2}{\chi},\ \chi>0.$
It follows from \eqref{47} that
\begin{equation*}
I^{\rm ex}_{[T_1+1,T]}(u)
\le\int_0^{T_1}\ms D(v_s)\,ds.
\end{equation*}
Define
$
\cb{\Phi(v)}:=\log\frac{v}{1-v}-\log\frac{m}{1-m}.
$
Since $v_s$ solves the heat equation and has mass $m$,
\begin{equation*}
\frac{d}{ds}\ms F_m(v_s)
=\langle\Delta v_s,\Phi(v_s)\rangle
=-\ms D(v_s).
\end{equation*}
Therefore,
\begin{equation*}
\begin{aligned}
\int_0^{T_1}\ms D(v_s)\,ds
&=\ms F_m(\gamma)-\ms F_m(v_{T_1})\le\ms F_m(\gamma),
\end{aligned}
\end{equation*}
where the last inequality follows from
$\ms F_m\ge0$.
Combining the estimates for the three pieces, we conclude
that
\begin{equation*}
\begin{aligned}
I^{\rm ex}_{[0,T]}(u|\gamma_0)
&\le 0+\epsilon+\ms F_m(\gamma)=\ms F_m(\gamma)+\epsilon.
\end{aligned}
\end{equation*}
This completes the proof.
\end{proof}

\subsection*{Proof of Theorem~\ref{s07}}
\label{ss08}

The next lemma is a uniform version of Theorem~\ref{s03}. Let
$\cb{p_n(k)} := \nu^n_{\rm ss}(\mf N = k)$.

\begin{lemma}
\label{s50}
\leavevmode
\begin{itemize}
\item[(a)] For every $\epsilon>0$, there exists $n_0$ such that
$p_n(k)\le e^{-N[\ms W(k/N)-\epsilon]}$ for all $n\ge n_0$ and
$0\le k\le N$.
\item[(b)] For every $0\le m\le1$, there exists a sequence
$\epsilon_n\to0$ such that
$\liminf_nN^{-1}\log\nu^n_{\rm ss}(|\mf N/N - m|<\epsilon_n)\ge -\ms
W(m)$.
\end{itemize}
\end{lemma}

\begin{proof}
(a) Since $\ms W$ is uniformly continuous on $[0,1]$, there exists $\delta'>0$ such that
\begin{equation*}
|\ms W(s)-\ms W(s')|\le\epsilon/2
\qquad\text{whenever }|s-s'|\le\delta'.
\end{equation*}
Cover $[0,1]$ by finitely many closed intervals
$J_1,\ldots,J_L$, each of length at most $\delta'$. By the upper bound of Theorem~\ref{s03}, there exists
$n_0$ such that, for all $n\ge n_0$ and $1\le i\le L$,
\begin{equation*}
\nu^n_{\rm ss}(\mf N/N\in J_i)
\le
e^{-N[\inf_{J_i}\ms W-\epsilon/2]}.
\end{equation*}
If $k/N\in J_i$, then
$
p_n(k)
\le\nu^n_{\rm ss}(\mf N/N\in J_i),
$
and uniform continuity gives
$
\inf_{J_i}\ms W
\ge\ms W(k/N)-\epsilon/2.
$
Consequently,
$p_n(k)\le e^{-N[\ms W(k/N)-\epsilon]},$
which proves (a).

(b) For each integer $j\ge1$, let
$
\cb{G_j}:=(m-1/j,m+1/j)\cap[0,1].
$
By the lower bound of Theorem~\ref{s03},
\begin{equation*}
\liminf_{n\to\infty}\frac1N
\log\nu^n_{\rm ss}(\mf N/N\in G_j)
\ge-\inf_{x\in G_j}\ms W(x)
\ge-\ms W(m),
\end{equation*}
where the last inequality follows from $m\in G_j$.
For each $j\ge1$, we can therefore choose an integer $n_j$, with $n_j$ strictly increasing, such that for all $n\ge n_j$,
\begin{equation*}
\frac{1}{N}\log\nu^n_{\rm ss}(\mf N/N\in G_j)
\ge-\ms W(m)-\frac1j.
\end{equation*}
Choose the sequence $(n_j)$ recursively so that $n_j\to\infty$, and define $\epsilon_n=1/j$ whenever $n_j\le n<n_{j+1}$. Define $\epsilon_n$ arbitrarily for the finitely many indices preceding $n_1$. Then $\epsilon_n\to0$, and for $n_j\le n<n_{j+1}$,
\begin{equation*}
\begin{aligned}
\frac1N\log\nu^n_{\rm ss}
\big(|\mf N/N-m|<\epsilon_n\big)
&\ge-\ms W(m)-\frac1j.
\end{aligned}
\end{equation*}
Letting $n\to\infty$ (and hence $j\to\infty$) yields
\begin{equation*}
\liminf_{n\to\infty}\frac1N
\log\nu^n_{\rm ss}
\big(|\mf N/N-m|<\epsilon_n\big)
\ge-\ms W(m).
\end{equation*}
This proves (b).
\end{proof}

\begin{proof}[Proof of Proposition~\ref{s06}]
Recall from Remark~\ref{s09} the definitions of $E$ and of
$G = \ms W - E$, a continuous function on $[0,1]$, and note that
$E(r) = s(r|1/2)$.
By \eqref{09}, and since $\ms F_{1/2}(\pi) = \ms S(\pi) = +\infty$
for $\pi\in\mc M_+\setminus\mc M_{\rm ac}$,
\begin{equation*}
\ms S(\pi) \,=\, \ms F_{1/2}(\pi) \,+\, G\big(\<\pi,1\>\big)\,, \qquad
\pi\in\mc M_+\,.
\end{equation*}
Since $\ms F_{1/2}$ is lower semicontinuous by Lemma~\ref{s47},
and the map $\pi\mapsto G(\<\pi,1\>)$ is continuous, $\ms S$ is lower
semicontinuous.
By Jensen's inequality,
$\int E(\gamma)\, d\theta\ge E(m(\gamma))$, with an equality if and only if $\gamma$ is constant, as $E$ is strictly convex. Hence,
$\ms S(\gamma)\ge\ms W(m(\gamma))$, with an equality if and only if $\gamma$ is constant. It follows that $\ms S(\gamma)=0$ if and only if $\gamma$ is a constant profile $m\in\ms M$, where $\ms M$ is the set of minimisers of $W$ introduced in Corollary~\ref{s04}.
\end{proof}

\subsection*{The lower bound}

We first reduce the proof to smooth profiles bounded away from $0$ and $1$.

\begin{lemma}
\label{s51}
For every $\gamma\in\mc M_{\rm ac}$, there exists a sequence of smooth profiles $(\gamma_j)_{j\ge1}$
taking values in $(0,1)$ such that
\begin{equation*}
\lim_{j\to\infty}\gamma_j=\gamma\quad\text{in }\mc M_+,
\qquad\lim_{j\to\infty}\ms S(\gamma_j)=\ms S(\gamma).
\end{equation*}
\end{lemma}

\begin{proof}
Set $\cb{m}:=m(\gamma)=\int_{\bb T^d}\gamma(\theta)\,d\theta.$
Suppose first that $0<m<1$. Let $(\phi_j)_{j\ge1}$ be a smooth approximation
of the identity, and define
\begin{equation*}
\cb{\gamma_j}:=(1-1/j)(\gamma*\phi_j)+m/j.
\end{equation*}
Then $\gamma_j$ is smooth, takes values in $[m/j,1-(1-m)/j]$, and has mass
$m$. Moreover, $\gamma_j\to\gamma$ in $\bb L^1(\bb T^d)$, hence in $\mc M_+$.
Since $s(\cdot|m)$ is bounded and continuous on $[0,1]$, we have
$\ms F_{m}(\gamma_j)\longrightarrow\ms F_{m}(\gamma).$ Consequently, $\ms S(\gamma_j)\to\ms S(\gamma)$.

If $m\in\{0,1\}$, then $\gamma=m$. Choose a sequence $(m_j)_{j\ge1}$ in $(0,1)$ such that
$m_j\to m$, and set $\gamma_j=m_j$. Then $\gamma_j$ is smooth, takes values in $(0,1)$, and converges to $\gamma$ in $\mc M_+$. Moreover,
\begin{equation*}
\ms S(\gamma_j)=\ms W(m_j)\longrightarrow\ms W(m)=\ms S(\gamma).
\end{equation*}
This completes the proof.
\end{proof}

\begin{proof}[Proof of Theorem~\ref{s07}: The lower bound]
Fix an open subset $\mc O$ of $\mc M_+$, and $\gamma\in\mc O\cap\mc M_{\rm ac}$. Let
$\cb{m} := m(\gamma)= \int_{\bb T^d}\gamma(\theta)\, d\theta$. We prove that
\begin{equation}
\label{49}
\liminf_{n\to\infty}\frac{1}{N}\log\nu^n_{\rm ss}(\pi^n\in\mc O)
\,\ge\, -\ms S(\gamma)\,.
\end{equation}
By Lemma~\ref{s51} and the openness
of $\mc O$, it suffices to establish
\eqref{49} for smooth profiles $\gamma$
taking values in $[\delta_0,1-\delta_0]$
for some $\delta_0>0$, with $0<m<1$.

Fix such a profile $\gamma$ and $\epsilon>0$. By
Lemma~\ref{s49}, there exists $T>0$ such that, for every $\gamma_0\in\mc M_{\rm ac}$ with $m(\gamma_0)=m$, there is a path $u\in C([0,T],\mc M_{\rm ac})$ satisfying $u_0=\gamma_0$, $u_T=\gamma$, and
\begin{equation*}
I^{\rm ex}_{[0,T]}(u|\gamma_0)
\le\ms F_m(\gamma)+\epsilon.
\end{equation*}
Let $(\epsilon_n)$ be the sequence given by
Lemma~\ref{s50}(b). By the stationarity of $\nu^n_{\rm ss}$ for $\xi^n$,
\begin{align*}
\nu^n_{\rm ss}(\pi^n\in\mc O)
&=\int\bb P^\xi_\eta\big[\pi^n(\xi^n(T))\in\mc O\big]\,\nu^n_{\rm ss}(d\eta)\\
&\ge\nu^n_{\rm ss}\big(|\mf N/N-m|<\epsilon_n
\big)\quad\times
\inf_{\eta:\,|\mf N(\eta)/N-m|<\epsilon_n}
\bb P^\xi_\eta\big[\pi^n(\xi^n(T))\in\mc O\big].
\end{align*}
For all sufficiently large $n$, the set over which the infimum is taken is nonempty, by Lemma~\ref{s50}(b).
Choose a minimising configuration $\eta^n$ for each such $n$. Consider a subsequence along which
$\frac1N\log\dsp\inf_{\eta:\,|\mf N(\eta)/N-m|<\epsilon_n}\bb P^\xi_\eta\big[\pi^n(\xi^n(T))\in\mc O\big]
$ converges to its limit inferior. Passing to a further subsequence if necessary, we may assume that $\pi^n(\eta^n)\to\gamma_0$ in $\mc M_+$.
Since the empirical measures have densities bounded by $1$ in the limiting sense, $\gamma_0\in\mc M_{\rm ac}$.
Moreover, because $\epsilon_n\to0$,
$m(\gamma_0)=m.$

By Corollary~\ref{s46}, applied to the sequence $(\eta^n)$, and by the choice of $T$ in
Lemma~\ref{s49}, we obtain
\begin{align*}
&\liminf_{n\to\infty}\frac1N
\log\inf_{\eta:\,|\mf N(\eta)/N-m|<\epsilon_n}
\bb P^\xi_\eta\big[\pi^n(\xi^n(T))\in\mc O\big]\ge
-\inf\big\{
I^{\rm ex}_{[0,T]}(u|\gamma_0):u_T\in\mc O
\big\}\ge-\ms F_m(\gamma)-\epsilon.
\end{align*}
Combining this estimate with Lemma~\ref{s50}(b),
we conclude that
\begin{equation*}
\begin{aligned}
\liminf_{n\to\infty}\frac1N
\log\nu^n_{\rm ss}(\pi^n\in\mc O)
&\ge-\ms W(m)-\ms F_m(\gamma)-\epsilon=-\ms S(\gamma)-\epsilon.
\end{aligned}
\end{equation*}
Since $\epsilon>0$ is arbitrary, \eqref{49}
follows. Taking the infimum of $\ms S(\gamma)$
over $\gamma\in\mc O\cap\mc M_{\rm ac}$
completes the proof of the lower bound.
\end{proof}

\subsection*{The upper bound}

We first reduce the problem to an estimate for the dynamical action functional.

\begin{lemma}
\label{s52}
Fix a closed subset $\mc K$ of $\mc M_+$, $T>0$ and $\epsilon>0$. Then there exist $m_0\in[0,1]$ and
$\gamma_0\in\mc M_{\rm ac}$ with $m(\gamma_0)=m_0$ such that
\begin{equation*}
\limsup_{n\to\infty}\frac{1}{N}\log\nu^n_{\rm ss}(\pi^n\in\mc K)\,\le\, -\ms W(m_0)-\psi+\epsilon\,,
\end{equation*}
where $\cb{\psi}\,:=\,\inf\big\{I^{\rm ex}_{[0,T]}(u|\gamma_0):u_T\in\mc K\big\}\,.$
\end{lemma}

\begin{proof}
If $\mc K=\varnothing$, the assertion is trivial. We therefore assume that
$\mc K\neq\varnothing$.
Let $\cb{\Omega_{n,k}}:=\{\eta\in\Omega_n:\mf N(\eta)=k\}$. Since $\nu^n_{\rm ss}$ is stationary
for $\xi^n$, we have
\begin{equation*}
\begin{aligned}
\nu^n_{\rm ss}(\pi^n\in\mc K)
&\leq\sum_{k=0}^N p_n(k)\max_{\eta\in\Omega_{n,k}}\bb P^\xi_\eta\big[\pi^n(\xi^n(T))\in\mc K\big]\\
&\leq(N+1)\max_{0\leq k\leq N}\max_{\eta\in\Omega_{n,k}}p_n(k)\,\bb P^\xi_\eta\big[\pi^n(\xi^n(T))\in\mc K\big].
\end{aligned}
\end{equation*}
Choose a maximising pair $(k_n,\eta^n)$ and consider a subsequence along which the normalised logarithm of the maximum converges to its limit superior. By compactness of $[0,1]$ and $\mc M_+$,
passing to a further subsequence if necessary, we may assume that
\begin{equation*}
\frac{k_n}{N}\longrightarrow m_0\in[0,1],
\qquad
\pi^n(\eta^n)\longrightarrow\gamma_0\in\mc M_{\rm ac}.
\end{equation*}
Here we use the fact established in Section~\ref{ss02} that all
limit points of sequences of empirical measures belong to $\mc M_{\rm ac}$.
Moreover, since $m(\pi^n(\eta^n))=k_n/N$, we have $m(\gamma_0)=m_0$.
By Lemma~\ref{s50}(a), the continuity of $\ms W$ and Corollary~\ref{s46},
we obtain
\begin{equation*}
\limsup_{n\to\infty}\frac{1}{N}\log\nu^n_{\rm ss}(\pi^n\in\mc K)
\,\le\, -\ms W(m_0)-\inf\big\{I^{\rm ex}_{[0,T]}(u|\gamma_0):u_T\in\mc K\big\}+\epsilon\,.
\end{equation*}
This completes the proof.
\end{proof}

Recall from Lemma \ref{s47} the definition of the function $\mf
b\colon [0,1]\to \bb R$.

\begin{lemma}
\label{s53}
Fix a closed subset $\mc K$ of $\mc M_+$, $T>0$, $q>0$ and $0<\kappa<1/2$.
Let $\gamma_0\in\mc M_{\rm ac}$ and set $m_0:=m(\gamma_0)$.
Set
$
\cb{\psi}\,:=\,\inf\big\{I^{\rm ex}_{[0,T]}(u|\gamma_0):u_T\in\mc K\big\}.
$
Then
\begin{equation*}
\begin{aligned}
-\ms W(m_0)-\psi\leq\max\Bigg\{&-\min\left\{q,\,\inf_{\pi\in\mc K}\ms S(\pi)-\epsilon_\kappa(T,q)\right\},-\inf_{\pi\in\mc K}\ms S(\pi)+\mf b(\kappa)\Bigg\},
\end{aligned}
\end{equation*}
where
\begin{equation*}
\cb{\epsilon_\kappa(T,q)}:=\frac{2\log 2+4q}{16\pi^2\kappa(1-\kappa)T}.
\end{equation*}
\end{lemma}

\begin{proof}
If $\psi=\infty$, the assertion is immediate. Assume that $\psi<\infty$.
By Proposition~\ref{s45}(b), every path $u$ with $I^{\rm ex}_{[0,T]}(u|\gamma_0)<\infty$
satisfies $u_T\in\mc M_{\rm ac}$ and $m(u_T)=m_0$. Consequently,
\begin{equation*}
\ms S(u_T)=\ms W(m_0)+\ms F_{m_0}(u_T).
\end{equation*}

Suppose first that $\kappa\leq m_0\leq1-\kappa$. By Lemma~\ref{s48}, every path $u$ satisfying $u_T\in\mc K$ and $I^{\rm ex}_{[0,T]}(u|\gamma_0)\leq q$ satisfies
$
I^{\rm ex}_{[0,T]}(u|\gamma_0)\geq\ms F_{m_0}(u_T)-\epsilon_\kappa(T,q).
$
Hence,
\begin{equation*}
\psi\geq\min\left\{q,\,\inf_{\substack{\pi\in\mc K\cap\mc M_{\rm ac}\\m(\pi)=m_0}}\ms F_{m_0}(\pi)-\epsilon_\kappa(T,q)\right\}.
\end{equation*}
Using $\ms W(m_0)\geq0$ and
$
\ms S(\pi)=\ms W(m_0)+\ms F_{m_0}(\pi)
$
for $\pi\in\mc M_{\rm ac}$ with $m(\pi)=m_0$, we obtain
\begin{equation*}
-\ms W(m_0)-\psi\leq-\min\left\{q,\,\inf_{\pi\in\mc K}\ms S(\pi)-\epsilon_\kappa(T,q)\right\}.
\end{equation*}

Suppose next that $m_0<\kappa$ or $m_0>1-\kappa$. Since $\psi<\infty$, there exists
a path of finite action whose endpoint $\pi$ belongs to $\mc K\cap\mc M_{\rm ac}$ and satisfies $m(\pi)=m_0$.

By Lemma~\ref{s47}(a), when $0<m_0<1$, and by $\ms F_{m_0}(m_0)=0$ when $m_0\in\{0,1\}$, we have
\begin{equation*}
\inf_{\pi\in\mc K}\ms S(\pi)\leq\ms S(\pi)\leq\ms W(m_0)+\mf b(m_0).
\end{equation*}
Since $\mf b(m_0)=\mf b(1-m_0)$ and $\mf b$ is increasing on $[0,1/2]$, it follows that $\mf b(m_0)\leq\mf b(\kappa)$. Consequently,
\begin{equation*}
\inf_{\pi\in\mc K}\ms S(\pi)\leq\ms W(m_0)+\mf b(\kappa).
\end{equation*}
Since $\psi\geq0$, this yields
\begin{equation*}
-\ms W(m_0)-\psi\leq-\inf_{\pi\in\mc K}\ms S(\pi)+\mf b(\kappa).
\end{equation*}
Combining the two cases completes the proof.
\end{proof}

\begin{proof}[Proof of Theorem~\ref{s07}: The upper bound]
Fix a closed subset $\cb{\mc K}$ of $\mc M_+$. If $\mc K=\varnothing$, the assertion is trivial.
We therefore assume that $\mc K\neq\varnothing$. Fix $\epsilon>0$, $T>0$, $q>0$ and
$0<\kappa<1/2$.

By Lemma~\ref{s52}, there exist $m_0\in[0,1]$ and
$\gamma_0\in\mc M_{\rm ac}$ with $m(\gamma_0)=m_0$ such that
\begin{equation*}
\limsup_{n\to\infty}\frac{1}{N}\log\nu^n_{\rm ss}(\pi^n\in\mc K)\leq -\ms W(m_0)-\psi+\epsilon,
\end{equation*}
where
\begin{equation*}
\cb{\psi}:=\inf\big\{I^{\rm ex}_{[0,T]}(u|\gamma_0):u_T\in\mc K\big\}.
\end{equation*}
By Lemma~\ref{s53}, we obtain
\begin{align*}
&\limsup_{n\to\infty}\frac{1}{N}
\log\nu^n_{\rm ss}(\pi^n\in\mc K)\leq\max\left\{-\min\left\{q,\,\inf_{\pi\in\mc K}\ms S(\pi)-\epsilon_\kappa(T,q)\right\},-\inf_{\pi\in\mc K}\ms S(\pi)+\mf b(\kappa)\right\}+\epsilon.
\end{align*}
Letting $T\to\infty$, then $q\to\infty$, and finally $\kappa\downarrow0$ and
$\epsilon\downarrow0$, we obtain
\begin{equation*}
\limsup_{n\to\infty}\frac{1}{N} \log\nu^n_{\rm ss}(\pi^n\in\mc K)
\leq -\inf_{\pi\in\mc K}\ms S(\pi).
\end{equation*}
This proves the upper bound.
\end{proof}

\begin{proof}[Proof of Corollary~\ref{s08}]
The set $\{m\, d\theta : m\in\ms M\}$ is compact, and, by Proposition~\ref{s06}, it is the set of zeros of the lower semicontinuous function $\ms S$. Hence, as $\mc M_+$ is compact, $\ms S$ is bounded below by a positive constant on the closed set $\{\pi : \mss d(\pi,\{m\, d\theta : m\in\ms M\})\ge\delta\}$, and the assertion follows from the upper bound of Theorem~\ref{s07}.
\end{proof}

\appendix

\section{Flows}

Let $G$ be a finite set. For probability measures $\mu$ and $\nu$ on
$G$, a function $\Phi \colon G\times G \to \bb R$ is called a
\emph{flow} connecting $\mu$ to $\nu$ if it is anti-symmetric,
$\Phi(x,y) = -\Phi(y,x)$ for all $x$, $y\in G$, and
$\sum_{z \in G} \Phi(x,z) = \mu(x) - \nu(x)$ for all $x \in G$.

For $1\le k\le n$, let $\cb{\Lambda_k} := \{0, \dots, k-1\}^d$ and
denote by $\cb{\mf u_{\Lambda_k}}$ the uniform probability measure on
$\Lambda_k$.  Identify $\bb T^d_n$ with
$\cb{\Lambda_n} := \{0, \dots, n-1\}^d$. An edge of $\Lambda_k$ is a
pair $\{y, y+e_j\}$ such that $y$ and $y+e_j$ (the sum being performed
in $\bb Z^d$) belong to $\Lambda_k$. The edges of $\Lambda_n$ are thus
all the edges of the torus, except the $d\, n^{d-1}$ ones which wrap
around it. For an edge $b=\{y, y+e_j\}$ of $\Lambda_n$ let
$\cb{r(b)} := \max_{1\le i\le d} (y+e_j)_i$, so that $b$ is an edge of
$\Lambda_k$ if and only if $r(b) \le k-1$.

Following Jara and Menezes \cite{jm18a, jm18b}, let
$(g_d(n) : n\ge 1)$ be the sequence given by \eqref{03}. The next
result is essentially \cite[Theorem 3.9]{jm18b}. We include a short
proof for completeness.

\begin{lemma}
\label{s54}
There exists a finite constant $c_d$, depending only on the dimension
$d$, with the following property. For every $n\ge 3$, there exists a
flow $\Psi$ on $\Lambda_n$ connecting the Dirac mass at the origin to
the uniform measure $\mf u_{\Lambda_n}$, which vanishes outside the
edges of $\Lambda_n$, and such that
\begin{itemize}
\item[(a)] $\displaystyle \sum_{j=1}^d \sum_{x: x, x+e_j \in
\Lambda_n}
\Psi(x, x+e_j)^2 \,\le\, c_d\, g_d(n)$;
\item[(b)] $|\Psi(b)| \le c_d\, \ell\, n^{-d}$ for every
$1\le \ell\le n/2$ and every edge $b$ of $\Lambda_n$ such that
$r(b)\ge n-\ell$.
\end{itemize}
In dimension $1$, $\Psi(j,j+1) = (n-1-j)/n$, $0\le j\le n-2$.
\end{lemma}

\begin{proof}
In dimension $1$, the edges of $\Lambda_n$ form a segment, and a flow
on a segment is determined by its divergence. Hence
$\Psi(j,j+1) = \mf u_{\Lambda_n} (\{j+1, \dots, n-1\}) = (n-1-j)/n$,
and (a), (b) follow.

Assume that $d\ge 2$. By \cite[Lemma~3.11]{jm18b}, for every
$2\le k\le n$, there exists a flow $\Phi_k$ connecting
$\mf u_{\Lambda_k}$ to $\mf u_{\Lambda_{k-1}}$, which vanishes outside
the edges of $\Lambda_k$, and such that $|\Phi_k(b)| \le d\, (2/k)^d$
for every edge $b$. Since the sum telescopes,
$\Psi := -\sum_{2\le k\le n} \Phi_k$ is a flow connecting
$\mf u_{\Lambda_1} = \delta_0$ to $\mf u_{\Lambda_n}$, which vanishes
outside the edges of $\Lambda_n$, and
\begin{equation*}
|\Psi(b)| \,\le\, d\, 2^d \sum_{k=r(b)+1}^{n} k^{-d}
\end{equation*}
for every edge $b$ of $\Lambda_n$. If $r(b)\ge n-\ell$ and
$\ell\le n/2$, the sum has at most $\ell$ terms, each bounded by
$(n/2)^{-d}$, which proves (b). On the other hand, $r(b)\ge 1$,
$\sum_{k>r} k^{-d} \le r^{1-d}/(d-1)$, and there are at most
$d^2\, (r+1)^{d-1}$ edges $b$ of $\Lambda_n$ such that $r(b)=r$.
Therefore,
\begin{equation*}
\sum_{j=1}^d \sum_{x \in \bb T_n^d} \Psi(x, x+e_j)^2 \,\le\,
\frac{d^4\, 4^d}{(d-1)^2} \sum_{r=1}^{n-1} (r+1)^{d-1}\, r^{2-2d}
\,\le\, \frac{d^4\, 8^d}{(d-1)^2} \sum_{r=1}^{n-1} r^{1-d}\,,
\end{equation*}
which is bounded by $c_d\, g_d(n)$.
\end{proof}

If $\Phi$ is a flow on $\bb T^d_n$ connecting $\mu$ to $\nu$ which
vanishes on pairs of sites which are not nearest neighbours, by the
antisymmetry and a change of
variables,
\begin{equation}
\label{50}
\sum_{x\in \bb T^d_n} \eta_x\, [\, \mu(x) - \nu(x)\,] \,=\,
\sum_{j=1}^d\sum_{x\in \bb T^d_n} \Phi(x,x+e_j)\, [\, \eta_x -
\eta_{x+e_j}\,] \qquad \text{for all } \eta\in\Omega_n\,.
\end{equation}

The order $g_d(n)$ of the energy in Lemma~\ref{s54}(a) is optimal,
and it is the order of the mean time a random walk on $\bb T^d_n$ needs
to visit a given site, divided by $N=n^d$. This is the content of the
next result.

Denote by $\cb{\Delta_n}$ the generator of the continuous-time random
walk on $\bb T^d_n$ which jumps to each of its $2d$ neighbours at rate
$1$:
\begin{equation*}
(\Delta_n f)(x) \,:=\, \sum_{j=1}^d \big\{\, f(x+e_j) \,+\, f(x-e_j)
\,-\, 2\, f(x)\,\big\}\,, \qquad f\colon \bb T^d_n\to\bb R\,.
\end{equation*}
This is the motion of a particle under the dynamics generated by
$L^{\rm ex}_n$ when it is the only particle in the system. Denote by
$\cb{\mtt X} = (\mtt X_t : t\ge 0)$ this random walk, by $\mtt P_x$,
$\mtt E_x$ its law and the corresponding expectation when it starts
from $x$, by $\cb{\mf p_t(x,y)} := \mtt P_x[\mtt X_t = y]$ its transition
probabilities, and by $\cb{\mtt H_0} := \inf\{t\ge 0 : \mtt X_t = 0\}$
the hitting time of the origin. Let
$\cb{\mtt E_{\mf u}} := N^{-1}\sum_{x\in\bb T^d_n}\mtt E_x$, and
\begin{equation*}
\cb{\ms G_n(x)} \,:=\, \int_0^\infty \Big\{\, \mf p_t(x,0) \,-\,
\frac{1}{N}\,\Big\}\, dt\,, \qquad x\in \bb T^d_n\,,
\end{equation*}
the integral being absolutely convergent because $\mf p_t(x,0)$
converges exponentially fast to $1/N$. Finally, let
\begin{equation*}
\cb{\mf e_n} \,:=\,
\inf \sum_{j=1}^d \sum_{x\in\bb T^d_n} \Phi(x,x+e_j)^2\,,
\end{equation*}
where the infimum is carried over all flows $\Phi$ on $\bb T^d_n$
connecting the Dirac mass at the origin to the uniform measure
$\mf u_{\Lambda_n}$, and which vanish on pairs of sites which are not
nearest neighbours.

The two identities of the next result are classical: the first one is
Thomson's principle, and the second one the formula for the mean
hitting time of a site, starting from the stationary state, of a
reversible Markov chain, see \cite[Chapter~9]{lp17} and
\cite[Chapter~2]{af}. We present the short argument for completeness.

\begin{lemma}
\label{s55}
For each $n\ge 1$,
\begin{equation}
\label{51}
\mf e_n \,=\, \ms G_n(0) \,=\, \frac{1}{N}\, \mtt E_{\mf u}[\, \mtt
H_0\,]\,.
\end{equation}
\end{lemma}

\begin{proof}
By the backward equation,
$\partial_t \mf p_t(\cdot,0) = \Delta_n \mf p_t(\cdot,0)$ and, by
symmetry of the random walk,
$\sum_x \mf p_t(x,0) = \sum_x \mf p_t(0,x) = 1$. Hence, as
$\mf p_0(\cdot,0) = \delta_0$ and $\mf p_t(\cdot,0)\to 1/N$,
\begin{equation}
\label{52}
-\,(\Delta_n \ms G_n)(x) \,=\, \delta_0(x) \,-\, \frac{1}{N}\,, \quad
x\in\bb T^d_n\,, \qquad \sum_{x\in\bb T^d_n} \ms G_n(x) \,=\, 0\,.
\end{equation}

Let $\cb{\Phi_*}(x,y) := \ms G_n(x) - \ms G_n(y)$ if $x$ and $y$ are
nearest neighbours, and $\Phi_*(x,y) := 0$ otherwise. By
\eqref{52},
$\sum_y \Phi_*(x,y) = -\,(\Delta_n\ms G_n)(x) = \delta_0(x) - N^{-1}$,
so that $\Phi_*$ is a flow connecting $\delta_0$ to
$\mf u_{\Lambda_n}$. The proof of \eqref{50} uses only the
anti-symmetry of $\Phi$ and the identity
$\sum_z\Phi(x,z) = \mu(x)-\nu(x)$. Therefore, for every anti-symmetric
function $\Phi$ on $\bb T^d_n\times \bb T^d_n$ which vanishes on pairs
of sites which are not nearest neighbours, and every function
$f\colon\bb T^d_n\to\bb R$,
\begin{equation*}
\sum_{x\in \bb T^d_n} f(x)\, \sum_{z\in \bb T^d_n} \Phi(x,z) \,=\,
\sum_{j=1}^d\sum_{x\in \bb T^d_n} \Phi(x,x+e_j)\, [\, f(x) -
f(x+e_j)\,]\,.
\end{equation*}
Let $\Phi$ be a flow connecting $\delta_0$ to $\mf u_{\Lambda_n}$ which
vanishes on pairs of sites which are not nearest neighbours, and let
$\Psi := \Phi-\Phi_*$, so that $\sum_z\Psi(x,z) = 0$ for all $x$.
Applying the previous identity to $\Psi$ and $f=\ms G_n$ yields that
$\sum_{j,x}\Psi(x,x+e_j)\, \Phi_*(x,x+e_j) = 0$. Hence,
\begin{equation*}
\sum_{j=1}^d\sum_{x\in \bb T^d_n} \Phi(x,x+e_j)^2 \,=\,
\sum_{j=1}^d\sum_{x\in \bb T^d_n} \Phi_*(x,x+e_j)^2 \,+\,
\sum_{j=1}^d\sum_{x\in \bb T^d_n} \Psi(x,x+e_j)^2 \,\ge\,
\sum_{j=1}^d\sum_{x\in \bb T^d_n} \Phi_*(x,x+e_j)^2\,.
\end{equation*}
Applying the same identity to $\Phi_*$ and $f = \ms G_n$, by
\eqref{52}, the right-hand side is equal to
$\sum_x \ms G_n(x)\, [\delta_0(x) - N^{-1}] = \ms G_n(0)$. This proves
the first identity in \eqref{51}, and shows that the infimum
is attained only at $\Phi_*$.

For the second identity, let
$\cb{h(x)} := N\, [\, \ms G_n(0) - \ms G_n(x)\,]$. By
\eqref{52}, $h(0) = 0$ and $(\Delta_n h)(x) = -1$ for
$x\neq 0$. By the Markov property, the function
$x\mapsto \mtt E_x[\mtt H_0]$ solves the same equation. As the
solution of this Dirichlet problem is unique, by the maximum
principle,
\begin{equation*}
\mtt E_x[\, \mtt H_0\,] \,=\, N\, \big[\, \ms G_n(0) \,-\, \ms
G_n(x)\,\big]\,, \qquad x\in\bb T^d_n\,.
\end{equation*}
Averaging over $x$ and recalling that $\sum_x \ms G_n(x) = 0$ yields
the second identity in \eqref{51}.
\end{proof}

The functions $x\mapsto e^{2\pi i\, k\cdot x/n}$, $k\in\bb T^d_n$, are
eigenfunctions of $\Delta_n$, with eigenvalues $-\lambda_k$, where
$\cb{\lambda_k} := 4\sum_{j=1}^d \sin^2(\pi k_j/n)$. Hence,
$\ms G_n(0) = N^{-1}\sum_{k\neq 0}\lambda_k^{-1}$. In dimension $1$,
as $\sum_{k=1}^{n-1}\sin^{-2}(\pi k/n) = (n^2-1)/3$ (see the Basel
problem for a proof of this identity),
\begin{equation*}
\mf e_n \,=\, \frac{n^2-1}{12\, n}\,, \qquad \mtt E_{\mf u}[\,\mtt
H_0\,] \,=\, \frac{n^2-1}{12}\,\cdot
\end{equation*}
In dimension $2$, $\mf e_n = (2\pi)^{-1}\log n + O(1)$, and, in
dimension $d\ge 3$, $\mf e_n$ converges to
$\int_0^\infty \mf p^{\bb Z^d}_t(0,0)\, dt <\infty$, where
$\mf p^{\bb Z^d}_t$ stands for the transition probability of the
random walk on $\bb Z^d$ which jumps to each of its $2d$ neighbours at
rate $1$. In particular, as $\mf e_n>0$ for every $n$, there exists a
positive constant $c'_d$, depending only on $d$, such that
\begin{equation}
\label{53}
c'_d\, g_d(n) \,\le\, \mf e_n \,=\, \frac{1}{N}\, \mtt E_{\mf u}[\,
\mtt H_0\,] \,\le\, c_d\, g_d(n) \qquad\text{for all } n\ge 3\,.
\end{equation}
The upper bound is Lemma~\ref{s54}(a), since the flow $\Psi$ of
this lemma vanishes on pairs of sites which are not nearest
neighbours. Thus, the order $g_d(n)$ in Lemma~\ref{s54}(a)
cannot be improved.

By definition, $\ms G_n(0)$ is the expected time spent at the origin
by the random walk started there, in excess of its equilibrium share
$t/N$. By the local central limit theorem, $\mf p_t(0,0)$ is of order
$(1+t)^{-d/2}$ for $t\le n^2$, while $\mf p_t(0,0) - N^{-1}$ decays
exponentially fast on the time scale $n^2$, the inverse of the
spectral gap of $\Delta_n$. Hence, $\ms G_n(0)$ is of the order of
$\int_0^{n^2}(1+t)^{-d/2}\, dt$, that is, of order $g_d(n)$. The
growth of $g_d(n)$ in dimensions $1$ and $2$ reflects the recurrence
of the random walk on $\bb Z^d$, and its boundedness in dimension
$d\ge 3$ its transience.

The minimising flow does not satisfy condition (b) of Lemma
\ref{s54}. The minimiser $\Phi_*$ is the gradient of $\ms G_n$. As
$\ms G_n(-x) = \ms G_n(x)$ and $\ms G_n$ is invariant under
permutations of the coordinates, $\Phi_*(-x,-y) = \Phi_*(x,y)$ and, by
\eqref{52}, $\Phi_*(0,e_j) = \Phi_*(0,-e_j) = (1-N^{-1})/(2d)$,
$1\le j\le d$: the minimising flow leaves the origin evenly through
its $2d$ edges.  In contrast, the flow $\Psi$ of Lemma~\ref{s54}
vanishes on the edges $\{-e_j,0\}$, which wrap around the torus, and,
by Lemma~\ref{s54}(b), it is of order $N^{-1}$ on the edges of
$\Lambda_n$ at bounded distance behind the origin. This one-sidedness
is used in the proof of Lemma~\ref{s24}, to control the edges which
contain a site of $A'$. It is obtained at the cost of a constant
factor in the energy. In dimension $1$, for instance, the energy of
$\Psi$ is $\sum_{k=1}^{n-1}(k/n)^2 = (n-1)(2n-1)/(6n)$, about four
times $\mf e_n$.

\begin{remark}
\label{s56}
The uniform measure in Lemma~\ref{s54} cannot be replaced by
another measure, spread over the torus at the macroscopic scale, to
obtain a flow whose energy is of smaller order than $g_d(n)$. For a
probability measure $\mu$ on $\bb T^d_n$, let $\cb{\mf e_n(\mu)}$ be
the infimum of $\sum_{j=1}^d \sum_{x\in\bb T^d_n} \Phi(x,x+e_j)^2$ over
all flows $\Phi$ on $\bb T^d_n$ connecting the Dirac mass at the origin
to $\mu$, and which vanish on pairs of sites which are not nearest
neighbours. Thus, $\mf e_n = \mf e_n(\mf u_{\Lambda_n})$ in the
notation of Lemma~\ref{s55}. Flows on $\Lambda_n$ which vanish
outside the edges of $\Lambda_n$, as the one of Lemma~\ref{s54},
are admissible in this definition.

Let $h\colon[0,1]^d\to[0,\infty)$ be a probability density, and let
$\mu_n$, $n\ge 1$, be a probability measure on $\Lambda_n$,
identified with $\bb T^d_n$, such that
\begin{equation}
\label{54}
\lim_{n\to\infty} \sum_{x\in\Lambda_n} f(x/n)\, \mu_n(x) \,=\,
\int_{[0,1]^d} f(\theta)\, h(\theta)\, d\theta \qquad\text{for all }
f\in C([0,1]^d)\,.
\end{equation}
Then, there exist a positive constant $c''$, which depends only on $d$
if $d\ge 2$ and only on $h$ if $d=1$, and $n_0\ge 1$ such that
\begin{equation}
\label{55}
\mf e_n(\mu_n) \,\ge\, c''\, g_d(n) \qquad\text{for all } n\ge
n_0\,.
\end{equation}

\smallskip\noindent{\it Proof of \eqref{55}.} The argument is
the one of the Nash-Williams inequality, see \cite[Chapter~9]{lp17}.
For $x\in\Lambda_n$, let
$\cb{|x|_\infty} := \max_{1\le j\le d}\min\{x_j, n-x_j\}$ be the
distance on the torus, in the sup-norm, from $x$ to the origin, and,
for $1\le k\le n/2$, let
\begin{equation*}
\cb{\mf B_k} \,:=\, \big\{\, x\in\Lambda_n : |x|_\infty < k \,\big\}
\,=\, \big\{\, x\in\Lambda_n : x_j < k \text{ or } x_j>n-k\,,\;
1\le j\le d\,\big\}\,.
\end{equation*}
On the torus, $\mf B_k$ is a cube of side $2k-1\le n-1$ centred at the
origin. Denote by $\cb{\partial\mf B_k}$ the set of pairs $\{x,y\}$ of
nearest neighbours such that $x\in\mf B_k$ and $y\notin\mf B_k$. As
$|\cdot|_\infty$ changes by at most one between nearest neighbours,
$|x|_\infty = k-1$ and $|y|_\infty = k$ for such a pair. Hence, the
sets $\partial\mf B_k$, $1\le k\le n/2$, are pairwise disjoint.
Moreover, $|\partial\mf B_k| \le 2d\, (2k-1)^{d-1}$.

Let $\Phi$ be a flow connecting $\delta_0$ to $\mu_n$ which vanishes on
pairs of sites which are not nearest neighbours. Sum the identities
$\sum_z\Phi(x,z) = \delta_0(x) - \mu_n(x)$ over $x\in\mf B_k$. By
anti-symmetry, the contributions of the pairs of sites in $\mf B_k$
cancel, so that
\begin{equation*}
\sum_{x\in\mf B_k}\, \sum_{y\notin \mf B_k} \Phi(x,y) \,=\, 1 \,-\,
\mu_n(\mf B_k)\,.
\end{equation*}
By the Cauchy--Schwarz inequality,
$(1-\mu_n(\mf B_k))^2 \le |\partial\mf B_k| \sum_{\{x,y\}\in\partial\mf
B_k} \Phi(x,y)^2$. As the sets $\partial\mf B_k$ are pairwise disjoint
and their elements are of the form $\{x,x+e_j\}$,
\begin{equation}
\label{56}
\sum_{j=1}^d\sum_{x\in\bb T^d_n} \Phi(x,x+e_j)^2 \,\ge\,
\sum_{k=1}^{\lfloor n/2\rfloor} \frac{\big(\, 1-\mu_n(\mf
B_k)\,\big)^2}{2d\, (2k-1)^{d-1}}\,\cdot
\end{equation}

For $0<\epsilon\le 1/2$, let $\cb{\mtt C_\epsilon} :=
\{\theta\in[0,1]^d : \theta_j\in[0,\epsilon]\cup [1-\epsilon,1]\,,\;
1\le j\le d\}$, a closed subset of $[0,1]^d$ whose Lebesgue measure is
$(2\epsilon)^d$. As $h$ is integrable, there exists
$\epsilon = \epsilon(h)$ such that
$\int_{\mtt C_\epsilon} h(\theta)\, d\theta \le 1/4$. If
$k\le \epsilon n$ and $x\in\mf B_k$, then $x/n\in\mtt C_\epsilon$. By
\eqref{54}, the image of $\mu_n$ under the map $x\mapsto x/n$
converges weakly to the measure $h(\theta)\, d\theta$. Hence, by the
portmanteau theorem,
\begin{equation*}
\limsup_{n\to\infty} \mu_n\big(\mf B_{\lfloor \epsilon n\rfloor}\big)
\,\le\, \limsup_{n\to\infty} \mu_n\big(\{x\in\Lambda_n :
x/n\in\mtt C_\epsilon\}\big) \,\le\,
\int_{\mtt C_\epsilon} h(\theta)\, d\theta \,\le\, \frac{1}{4}\,\cdot
\end{equation*}
As $\mf B_k\subset \mf B_{k+1}$, there exists $n_0\ge \epsilon^{-2}$
such that $\mu_n(\mf B_k)\le 1/3$ for all $n\ge n_0$ and
$1\le k\le \epsilon n$. Therefore, by \eqref{56}, as $2k-1\le 2k$,
\begin{equation*}
\mf e_n(\mu_n) \,\ge\, \frac{2^{2-d}}{9\, d}\,
\sum_{k=1}^{\lfloor \epsilon n\rfloor} k^{1-d}
\qquad\text{for all } n\ge n_0\,.
\end{equation*}
The sum on the right-hand side is equal to
$\lfloor \epsilon n\rfloor\ge \epsilon n/2$ in dimension $1$, it is
bounded below by $\log (\epsilon n) \ge (1/2) \log n$ in dimension
$2$, and by $1$ in dimension $d\ge 3$. This proves \eqref{55}.
\end{remark}

\subsection*{Declaration of Generative AI and AI-assisted technologies in the writing process}

During the preparation of this work, the authors used ChatGPT (OpenAI) and Claude (Anthropic) to improve the language and readability of the manuscript and to assist with discussing, organizing, and checking steps in mathematical arguments and proofs. The authors carefully reviewed, independently verified, and edited all mathematical arguments and proofs, and take full responsibility for the correctness of the mathematical results and the final content of the manuscript.

\subsection*{Acknowledgments}

C. L. has been partially supported by FAPERJ CNE E-26/201.117/2021, by
CNPq, Brazil Bolsa de Produtividade em Pesquisa PQ 305779/2022-2, and
by the French National Research Agency (ANR) via Project
ANR-25-CE40-6875-01 (ANR DySLoS).

\end{document}